\documentclass[11pt]{amsart}
\usepackage[letterpaper,margin=1.1in]{geometry}
\usepackage{amsmath,amssymb,amsthm,mathtools,microtype}
\usepackage{mathrsfs}
\usepackage{xcolor,tikz}
\usepackage[colorlinks=true,allcolors=black]{hyperref}

\newtheorem{theorem}{Theorem}[section]
\newtheorem{lemma}[theorem]{Lemma}
\newtheorem*{boundarylemma}{Boundary lemma}
\newtheorem{proposition}[theorem]{Proposition}
\newtheorem{corollary}[theorem]{Corollary}
\theoremstyle{remark}
\newtheorem{remark}[theorem]{Remark}

\numberwithin{equation}{section}

\newcommand{\R}{\mathbb R}
\newcommand{\Z}{\mathbb Z}
\newcommand{\TTT}{\mathbb T}
\newcommand{\supp}{\operatorname{supp}}
\newcommand{\D}{\mathscr D}
\newcommand{\dx}{\,dx}
\newcommand{\eps}{\varepsilon}

\allowdisplaybreaks
\begin{document}

\title[On the bilinear ball multiplier]
{On the bilinear ball multiplier}

\author{Loukas Grafakos}
\address{Department of Mathematics, University of Missouri, 810 East Rollins Street, Columbia, MO 65211}
\email{grafakosl@umsystem.edu}
\author{Xiaochun Li}
\address{Department of Mathematics, University of Illinois at Urbana-Champaign, 1409 W. Green Street, Urbana, IL 61801}
\email{xcli@illinois.edu}


\date{Draft 39, December 23, 2026}

\begin{abstract}
Let $1\le p_1,p_2\le\infty$, $1/p=1/p_1+1/p_2$, and let
$\TTT^n$ be the $n$-torus. Given $f\in L^{p_1}(\TTT^n)$ and
$g\in L^{p_2}(\TTT^n)$, we study the $L^p(\TTT^n)$ convergence
of the spherical partial sums of the bilinear Fourier series
\[
 S_R(f, g)(x)=\sum_{\substack{k,l\in\Z^n\\|k|^2+|l|^2<R^2}}\widehat f(k)\,\widehat g(l)
 e^{2\pi i(k+l)\cdot x}, \qquad x\in\TTT^n,
\]
in terms of the boundedness of the corresponding bilinear multiplier on $\R^n$
whose symbol is the characteristic function of the unit ball of $\R^{2n}$.
We prove that in dimension $n=1$ the disc
multiplier is bounded from $L^{p_1}(\R^n)\times L^{p_2}(\R^n)$ to $L^p(\R^n)$  precisely when
$1<p_1,p_2<\infty$ and $p>1$.
In dimensions $n\ge2$ we show that the ball multiplier is unbounded for every
pair of exponents $1\le p_1,p_2\le\infty$.
Consequently, the means   $S_R(f, g)$ converge to $fg$ in
$L^p(\TTT^n)$ for every $f\in L^{p_1}(\TTT^n)$ and
$g\in L^{p_2}(\TTT^n)$ if and only if $n=1$ and
$1<p_1,p_2,p<\infty$.
Both weak-type and restricted weak-type bounds fail in every dimension
when $p<1$ or at least one of $p_1,p_2$ is infinite, and in dimensions $n\ge2$
for every   $(p_1,p_2)\ne(2,2)$. We obtain analogous
counterexamples for domains admitting suitable families of  
tangent half-spaces, including convex domains with reflection symmetries,
and also obtain quantitative lower bounds for $S_R$ and for multipliers that approximate the characteristic function of the Euclidean ball.
\end{abstract}

\maketitle
\enlargethispage{4pt}

\section{Introduction}\label{sec:intro}

\subsection{Norm convergence of Fourier series}
For an integrable function $f$ on the circle $\TTT=\R/\Z$ with Fourier
coefficients $\widehat f(m)=\int_{\TTT}f(x)e^{-2\pi i mx}\,dx$, the
partial sums of its Fourier series are
\[
 S_N(f)(x)=\sum_{m=-N}^N\widehat f(m)e^{2\pi i mx}.
\]
Since trigonometric polynomials are dense in $L^p(\TTT)$ for
$1\le p<\infty$, the uniform boundedness principle shows that
$S_N(f)\to f$ in $L^p(\TTT)$ for every $f\in L^p(\TTT)$ if and only if the
operators $S_N$ are bounded on $L^p(\TTT)$ uniformly in $N$. Writing
$S_N$ in terms of modulated Riesz projections, one sees that this uniform
boundedness is equivalent to the boundedness of the conjugate function
operator, which was established by M.~Riesz~\cite{Ri} for $1<p<\infty$.
Thus the Fourier series of every $f\in L^p(\TTT)$, $1<p<\infty$, converges
to $f$ in norm, while this fails for $p=1$ and $p=\infty$.

On the $n$-torus $\TTT^n$ the answer depends on the shape of the
summation region. The square partial sums
\[
 \sum_{\substack{m\in\Z^n\\ \max_{1\le j\le n}|m_j|\le N}}\widehat f(m)e^{2\pi i m\cdot x}
\]
are compositions of one-dimensional partial sums in each variable, and
they converge in
$L^p(\TTT^n)$ as $N\to \infty$ for $1<p<\infty$. The spherical partial sums
\[
 \sum_{\substack{m\in\Z^n\\ |m|<R}}\widehat f(m)e^{2\pi i m\cdot x}
\]
behave very differently. By the transference principle of de~Leeuw
\cite{dL}, their uniform boundedness on $L^p(\TTT^n)$ is equivalent to the
boundedness on $L^p(\R^n)$ of the Fourier multiplier whose symbol is the
characteristic function of the unit ball. C.~Fefferman's celebrated
theorem~\cite{F} asserts that this multiplier is bounded only for $p=2$
when $n\ge2$. Consequently, for $n\ge2$ and $p\ne2$ there exist functions
in $L^p(\TTT^n)$ whose spherical partial sums do not converge in norm.
The failure of norm convergence for the spherical partial sums is one motivation for the study of the smoother Bochner--Riesz means, for which positive results are available; the sharp strong-type range in the plane was established by
Carleson and Sj\"olin~\cite{CS}.

\subsection{Bilinear Fourier series}
Let $f\in L^{p_1}(\TTT^n)$ and $g\in L^{p_2}(\TTT^n)$, where
$1\le p_1,p_2\le\infty$, and let $1/p=1/p_1+1/p_2$. By H\"older's inequality
$fg\in L^p(\TTT^n)$. When $f$ and $g$ are trigonometric polynomials, the
Fourier coefficients of $fg$ are given by
\[
 \widehat{fg}(j)=\sum_{ k \in\Z^n }\widehat f(k)\,\widehat g(j-k),\qquad j\in\Z^n .
\] 
Thus the product $fg$ has the formal expansion
\[
 f(x)g(x)=\sum_{k\in\Z^n}\sum_{l\in\Z^n}\widehat f(k)\,\widehat g(l)\,
 e^{2\pi i(k+l)\cdot x},
\]
which we call the bilinear Fourier series of the pair $(f,g)$. As in the
linear case, the convergence of this double series depends on the way it
is summed. If we sum over the cubes $\max(|k|_\infty,|l|_\infty)\le N$,
the partial sums are $S_N(f)\cdot S_N(g)$, and when $1<p_1,p_2<\infty$ they converge to $fg$ in
$L^p(\TTT^n)$ by H\"older's inequality and the linear theory. The most
natural rotation invariant summation in the variables $(k,l)\in\Z^{2n}$
leads to the spherical partial sums
\begin{equation}\label{eq:circular}
 S_R(f,g)(x)=\sum_{\substack{(k,l)\in\Z^n\times\Z^n\\ |k|^2+|l|^2<R^2}}
 \widehat f(k)\,\widehat g(l)\,e^{2\pi i(k+l)\cdot x},\qquad R>0 .
\end{equation}
We are concerned with the following question.

\smallskip
\noindent{\bf For which exponents $p_1,p_2$ does $S_R(f,g)$ converge to
$fg$ in $L^p(\TTT^n)$, as $R\to\infty$, for all $f\in L^{p_1}(\TTT^n)$ and
$g\in L^{p_2}(\TTT^n)$?}
\smallskip

For finite exponents $p_1,p_2$, this is equivalent to the uniform boundedness of the
bilinear operators $S_R$ from $L^{p_1}(\TTT^n)\times L^{p_2}(\TTT^n)$ to
$L^p(\TTT^n)$; see Proposition~\ref{prop:transference}. Multilinear
analogues of de~Leeuw's theorem were obtained by Fan and Sato~\cite{FS},
and Grafakos and Honz\'ik~\cite{GH} used transference to study the
summability of multilinear Fourier series. For $p_1,p_2<\infty$ and $p>1$, Section~\ref{sec:transfer-torus}
shows that the uniform boundedness of the $S_R$ is equivalent to the
boundedness of the bilinear multiplier operator on $\R^n$ whose symbol is
the characteristic function of the unit ball in $\R^{2n}$. The
implication from the torus to the Euclidean a priori bound holds also
at the remaining exponents. This operator is
\begin{equation}\label{eq:ballop}
 \mathcal B(f,g)(x)=\iint_{\substack{(\xi,\eta)\in\R^{2n}\\|\xi|^2+|\eta|^2<1}}\widehat f(\xi)\,
 \widehat g(\eta)\,e^{2\pi i x\cdot(\xi+\eta)}\,d\xi\,d\eta ,
\end{equation}
where  here
$\widehat f(\xi)=\int_{\R^n}f(x)e^{-2\pi i x\cdot\xi}\,dx  $ is the   
 Fourier transform of $f$ on $\R^n$; its inverse Fourier transform is   defined by 
$\check f(\xi)=\widehat{f}(-\xi)$, $\xi\in \R^n$.

\subsection{Bilinear multipliers with rough symbols}
For a bounded function $m$ on $\R^n\times\R^n$, the bilinear multiplier
operator with symbol $m$ is given by
\[
 T_m(f,g)(x)=\int_{\R^n }\int_{\R^n }  m(\xi,\eta)\,\widehat f(\xi)\,
 \widehat g(\eta)\,e^{2\pi i x\cdot(\xi+\eta)}\,d\xi\,d\eta .
\]
When $m$ is smooth away from the origin and satisfies Mikhlin type
conditions, $T_m$ is a bilinear Calder\'on--Zygmund operator, and
Coifman and Meyer~\cite{CM} proved that it is bounded from
$L^{p_1}\times L^{p_2}$ to $L^p$ when $1<p_1,p_2,p<\infty$; the extension
to $1/2<p\le1$ is due to Kenig and Stein~\cite{KS} and to Grafakos and
Torres~\cite{GT}. Rough symbols are
much more delicate. In dimension one, the characteristic function of a
half-plane $\{a\xi+b\eta>0\}$ in nondegenerate position gives rise to a
bilinear Hilbert transform. Boundedness of these operators, a question
of A.~Calder\'on, was proved by Lacey and Thiele~\cite{LT1,LT2} when
$p>2/3$. The disc $D=\{\xi^2+\eta^2<1\}$ has tangent lines in all
directions, including the three degenerate ones. For the disc problem it
is therefore natural to seek bounds for the bilinear Hilbert transforms
that are uniform in the direction. Such bounds were proved by Thiele~\cite{Th}, 
Grafakos and Li~\cite{GL04}, and Li~\cite{Li06}. Building on them,
Grafakos and Li~\cite{GL} proved that the disc is a bounded bilinear
multiplier from $L^{p_1}(\R)\times L^{p_2}(\R)$ to $L^p(\R)$ when
$2\le p_1,p_2,p'<\infty$, that is, in the local $L^2$ range. Uraltsev and
Warchalski~\cite{UW} obtained uniform bounds for the normalized family
$H_{1,-b}$, $0<b\le1$, for $p>2/3$. In the Banach triangle one can
pass to the other nondegenerate directions by permuting the three functions in the trilinear form;
uniformity of strong-type bounds over all directions is impossible when $p\le1$, by the
diagonal degeneration discussed below. A limiting argument with discs of
increasing radius tangent to a fixed line shows that bounds for the disc
imply bounds for the half-plane multipliers that are uniform in the
direction. No direct converse transference argument is known. In particular,
Theorem~\ref{th:main} below implies uniform bounds for the bilinear
Hilbert transforms in the open Banach triangle; see
Corollary~\ref{cor:bht}. Bilinear multipliers whose symbols are
characteristic functions of epigraphs of convex curves were recently
studied in the local $L^2$ range by Ciccone~\cite{Ci},
who also obtains bounds outside the local $L^2$ range for certain
convex polygonal curves.

In higher dimensions, Diestel and Grafakos~\cite{DiG} proved that the
characteristic function of the unit ball in $\R^{2n}$, $n\ge2$, is not a
bounded bilinear multiplier from $L^{p_1}(\R^n)\times L^{p_2}(\R^n)$ to
$L^p(\R^n)$ in the Banach range when exactly one of $p_1,p_2,p'$ is less than two. Grafakos
and Reguera~\cite{GR} extended this to strictly convex compact sets, and
Gautam~\cite{G} gave curvature conditions on the boundary of a domain that
yield unboundedness outside the local $L^2$ range. The bilinear
Bochner--Riesz problem was studied by Bernicot, Grafakos, Song and
Yan~\cite{BGSY}; see also \cite{JLV,LW,JS}. The behavior of the ball multiplier in the local
$L^2$ range in dimensions $n\ge2$, and the boundedness of the disc
multiplier outside the local $L^2$ range in dimension one, have remained
open.

\subsection{Main results}
We first give the complete strong-type classification for the disc
multiplier in dimension one. Throughout this subsection we use the
convention $1/\infty=0$ and write $1/p=1/p_1+1/p_2$.

\begin{theorem}\label{th:main}
Let $1\le p_1,p_2\le\infty$ and $1/p=1/p_1+1/p_2$. In dimension $n=1$
the disc multiplier $\mathcal B$ in \eqref{eq:ballop} extends to a
bounded operator from $L^{p_1}(\R)\times L^{p_2}(\R)$ to $L^p(\R)$,
satisfying
\begin{equation}\label{boundless-disc}
 \|\mathcal B(f,g)\|_{L^p(\R)}\le C\,
 \|f\|_{L^{p_1}(\R)}\,\|g\|_{L^{p_2}(\R)},
 \qquad f\in L^{p_1}(\R),\quad g\in L^{p_2}(\R),
\end{equation}
for a constant $C=C(p_1,p_2)$, if and only if
\[
 1<p_1,p_2<\infty\qquad\text{and}\qquad p>1.
\]
In all other cases ($\{p_1,p_2\}\cap \{1,\infty\}\neq \emptyset$ or $p\le1$) there is no constant $C>0$ such that
\eqref{boundless-disc} holds  for  all
 $f,g\in C_c^\infty(\R)$.
\end{theorem}


Our second result shows that the situation is completely different in
higher dimensions.

\begin{theorem}\label{th:ball}
Let $n\ge2$, $1\le p_1,p_2\le\infty$, and $1/p=1/p_1+1/p_2$.
The ball multiplier $\mathcal B$ in \eqref{eq:ballop} is not bounded from
$L^{p_1}(\R^n)\times L^{p_2}(\R^n)$ to $L^p(\R^n)$ for any such pair
of exponents: the strong estimate fails even for compactly supported
smooth functions.
\end{theorem}

For exponents outside the open Banach triangle the argument for the negative assertion of Theorem~\ref{th:main} applies in every dimension; see
Section~\ref{sec:endpoints}. In particular, the diagonal tangent
obstruction at $L^2\times L^2\to L^1$ was already used
in~\cite[Theorem~4.7]{BGSY}. The remaining cases of
Theorem~\ref{th:ball} are proved in Section~\ref{sec:ball}.

If the ball of radius $R$ is translated so that its boundary point
$(Ru,0)$, $u\in\R^n$, $|u|=1$, is moved to the origin, then as
$R\to\infty$ the corresponding operators converge to the tangent
operator $(f,g)\mapsto P_u(f)\,g$, where $P_u$ is the Riesz projection in
the direction $u$; see Lemma~\ref{lem:tangent}. The second frequency variable and the second component of the
normal vector vanish along the sphere
$\{(u,0):u\in\R^n,\ |u|=1\}$. Thus the same function $g$, without modulation or projection, can be used for every direction $u$. Randomization and a
variant of Fefferman's overlapping-strip construction~\cite{F} yield
counterexamples when $p_1>2$; reversing the overlapping and disjoint
strips gives counterexamples when $p_1<2$. Both constructions give
restricted weak-type failure. The geometry is related to the vector-valued
inequality of Y.~Meyer for directional projections, but we do not need
to invoke that inequality or duality. In \cite{DiG} the tangent multipliers
were taken at diagonal boundary points, which are multiples of $(v,v)$
with $|v|=1$ and at which both frequency variables are shifted; the
resulting vector-valued inequality involves two sequences of functions,
and this led to the restriction that exactly one of $p_1,p_2,p'$ be less
than two. See also \cite{GR,G,BGSY} for related tangent arguments.
In particular, the square-function argument with one function fixed appears
in Gautam~\cite[Lemma~3.1(b)]{G}. The axial degeneration here allows us
to use one directional projection and the same unprojected function $g$. Each
tangent operator $(f,g)\mapsto P_u(f)\,g$ is bounded from
$L^{p_1}\times L^{p_2}$ to $L^p$, uniformly in $u$, when
$1<p_1,p_2<\infty$, by H\"older's inequality and the boundedness of the
directional Hilbert transform; the obstruction arises only when a
whole family of them must be controlled simultaneously with the same function $g$. In dimension one there are only two axial boundary
points of the form $(u,0)$, namely $(\pm1,0)$, and for $1<p_1<\infty$ no such obstruction occurs.

Combining Theorems~\ref{th:main} and~\ref{th:ball} with the transference
principle of Section~\ref{sec:transfer-torus}, we obtain the following
answer to the norm convergence question.

\begin{corollary}\label{cor:torus}
Let $n\ge1$, $1\le p_1,p_2\le\infty$, and $1/p=1/p_1+1/p_2$.
\begin{enumerate}
\item[(a)] If $n=1$, $1<p_1,p_2<\infty$ and $p>1$, then for all
$f\in L^{p_1}(\TTT)$ and $g\in L^{p_2}(\TTT)$ the circular partial sums
$S_R(f,g)$ in \eqref{eq:circular} converge to $fg$ in $L^p(\TTT)$ as
$R\to\infty$.
\item[(b)] In all other cases (in particular, for every pair of exponents
when $n\ge2$), the operators $S_R$ are not uniformly bounded from
$L^{p_1}(\TTT^n)\times L^{p_2}(\TTT^n)$ to $L^p(\TTT^n)$.
There exist $f\in L^{p_1}(\TTT^n)$ and $g\in L^{p_2}(\TTT^n)$ such that
$S_R(f,g)$ does not converge in $L^p(\TTT^n)$.
\end{enumerate}
\end{corollary}

\begin{remark}\label{rem:dependence}
In the local $L^2$ range $2\le p_1,p_2,p'<\infty$, part (a) of
Corollary~\ref{cor:torus} follows from the theorem of Grafakos and
Li~\cite{GL} and Proposition~\ref{prop:transference}, and does not depend
on the new positive argument. Outside the local $L^2$ range, part (a)
rests on the positive assertion of Theorem~\ref{th:main}, whose proof is
presented in Sections~\ref{sec:model}--\ref{sec:sum}. 
Part (b) rests only on the negative results and transference.
\end{remark}

We next record the failures of weak-type and restricted weak-type
bounds, which are stronger than the corresponding failures of
strong-type bounds in Theorems~\ref{th:main} and~\ref{th:ball}.

\begin{theorem}\label{th:weak}
Let $n\ge1$, $1\le p_1,p_2\le\infty$, and $1/p=1/p_1+1/p_2$.
\begin{enumerate}
\item[(a)] If $p<1$, the operator $\mathcal B$ is not bounded from
$L^{p_1}(\R^n)\times L^{p_2}(\R^n)$ to $L^{p,\infty}(\R^n)$.
\item[(b)] If $p\ge1$ and either $\infty\in\{p_1,p_2\}$ or
$\big(n\ge2\ \text{and}\ (p_1,p_2)\ne(2,2)\big)$, then $\mathcal B$ is not bounded from
$L^{p_1}(\R^n)\times L^{p_2}(\R^n)$ to $L^{p,\infty}(\R^n)$.
\item[(c)] In every case covered by (a) or (b),
$\mathcal B$ is not of restricted weak type $(p_1,p_2,p)$; that is,
there is no constant $C$ such that
\[
 \|\mathcal B(\chi_E,\chi_F)\|_{L^{p,\infty}(\R^n)}\le
 C\,|E|^{1/p_1}|F|^{1/p_2}
\]
for all measurable sets $E,F\subseteq\R^n$ of positive finite measure.
\end{enumerate}
Here $L^{\infty,\infty}=L^\infty$. All failures of weak type in (a) and
(b) already hold on $C_c^\infty\times C_c^\infty$.
In each of the cases (a) and (b), the operators $S_R$ are not uniformly
bounded from $L^{p_1}(\TTT^n)\times L^{p_2}(\TTT^n)$ to
$L^{p,\infty}(\TTT^n)$, even when tested only on pairs of
characteristic functions with the corresponding restricted weak-type
estimate.
\end{theorem}

The diagonal tangent operator gives part (a), and the axial tangent
operator gives (b) when one of $p_1,p_2$ is infinite; see
Section~\ref{sec:endpoints}. The remaining cases of (b) follow from
the disjoint-to-overlapping strip construction of Section~\ref{sec:ball}.
A characteristic-function approximation for bounded integrable symbols
passes restricted weak-type estimates to bounded functions $f,g$ of finite support measure, even when $p\le1$,
and gives (c). The reversed-strip construction yields further
counterexamples for domains admitting suitable families of axial
tangent half-spaces; see Theorem~\ref{th:convex}. The assertions on the torus follow from the
Riemann sum argument in Section~\ref{sec:transfer-torus}.
The case $(p_1,p_2,p)=(2,2,1)$ is not decided here for weak-type
boundedness; in dimension one we make no assertion at $p=1$ with
$p_1,p_2<\infty$.

On the torus we give quantitative lower bounds throughout $p\le1$.
For $p_1=p_2=2$ and $p=1$ we obtain matching upper and lower bounds.

\begin{theorem}\label{th:log}
Let $n\ge1$, $R>0$, $1\le p_1,p_2\le\infty$, and
$1/p=1/p_1+1/p_2$.
\begin{enumerate}
\item[(a)] If $p=1$, then
\[
 \|S_R\|_{L^{p_1}(\TTT^n)\times L^{p_2}(\TTT^n)\to L^1(\TTT^n)}
 \ge c\,\log(2+R).
\]
For $p_1=p_2=2$ this norm is also at most $C\log(2+R)$.
\item[(b)] If $p<1$, the restricted weak-type constant of $S_R$ satisfies
\[
 \sup_{|E|,|F|>0}
 \frac{\|S_R(\chi_E,\chi_F)\|_{L^{p,\infty}(\TTT^n)}}
 {|E|^{1/p_1}|F|^{1/p_2}} \ge c_p(1+R)^{(1/p-1)/2} .
\]
 The full weak-type and
strong-type norms satisfy the same lower bound.
\end{enumerate}
The constants are independent of $n$ and $R$; in (a) they can
also be chosen independently of the conjugate exponents.
\end{theorem}

For positive orders of smoothing, the bilinear Bochner--Riesz means are
bounded from $L^2\times L^2$ to $L^1$; see~\cite{BGSY}. This also follows
in every dimension from the Fourier representation in the proof of
Theorem~\ref{th:rateendpoint}: a compactly supported extension of
$s\mapsto(1-s)_+^\delta$ from $s\ge0$ has integrable Fourier transform
for $\delta>0$. Indeed, choose the extension smooth away from $s=1$ and
decompose it near $1$ into smooth dyadic pieces at distance and width
$2^{-k}$ from $1$. Rescaling each such piece to unit width and integrating
by parts twice bounds the $L^1$ norm of its Fourier transform by
$C_\delta 2^{-k\delta}$, which is summable. The same argument on the torus
uses the unitary Schr\"odinger group. Theorem~\ref{th:log} quantifies the failure for the unsmoothed sums.

Thus, as in the linear theory,
dimension one and dimensions $n\ge2$ behave differently. In contrast
with the linear theory, however, in dimensions $n\ge2$ there is no
exceptional exponent at all: by Theorem~\ref{th:ball} the operator
$\mathcal B$ is unbounded for every
pair $1\le p_1,p_2\le\infty$, and the operators $S_R$ are not uniformly
bounded. In dimension one, the circular partial sums
converge in the open Banach triangle by Corollary~\ref{cor:torus}(a) and
fail to converge for some functions $f,g$ in every other case with
$1\le p_1,p_2\le\infty$. Thus the strong boundedness and norm convergence
ranges are completely determined. Theorems~\ref{th:rate}
and~\ref{th:rateendpoint} quantify the failure for multipliers that
coincide with the characteristic function of the ball outside a thin
neighborhood of the sphere.

Since a half-plane is a limit of discs of increasing radius,
the positive assertion of Theorem~\ref{th:main} has the following consequence, whose proof is given
in Section~\ref{sec:halfplane}.

\begin{corollary}\label{cor:bht}
Let $1<p_1,p_2<\infty$, let $1/p=1/p_1+1/p_2<1$, and let
$C$ be the constant in \eqref{boundless-disc}. For every unit vector $(\theta_1,\theta_2)\in\R^2$ the
bilinear multiplier operator with symbol
$\chi_{\{\theta_1\xi_1+\theta_2\xi_2<0\}}$ is bounded from
$L^{p_1}(\R)\times L^{p_2}(\R)$ to $L^p(\R)$ with norm at most $C$.
Consequently the bilinear Hilbert transforms
\[
 H_{\alpha,\beta}(f,g)(x)=\mathrm{p.v.}\frac{1}{\pi} \int_{\R}f(x-\alpha t)\,
 g(x-\beta t)\,\frac{dt}t ,\qquad (\alpha,\beta)\ne(0,0),
\]
are bounded from $L^{p_1}(\R)\times L^{p_2}(\R)$ to $L^p(\R)$ with norms
at most $ 1+2C $, uniformly in $(\alpha,\beta)$.
\end{corollary}

These uniform bounds are known: uniform weak-type bounds were obtained in \cite{Th} and uniform strong-type bounds in \cite{GL04,Li06} in various ranges of exponents; \cite{UW} establishes the full range
$p>2/3$ for $H_{1,-b}$, $0<b\le1$, which yields uniform bounds over all
directions in the open Banach triangle by permuting the three functions in the associated trilinear form and including
the degenerate operators separately. The point of Corollary~\ref{cor:bht} is that the proof of
the positive assertion of Theorem~\ref{th:main}, specialized to a half-plane, gives an argument for
them in the open Banach triangle by applying Lemma~\ref{lem:transfer} separately to $f_1,f_2,f_3$. The specialization is described in
Section~\ref{sec:halfplane}, where the argument is also compared with
those of \cite{DT,UW}.

\begin{remark}\label{rem:scope}
The local $L^2$ case of the positive bound in Theorem~\ref{th:main} is the theorem
of~\cite{GL}. To allow exponents below two we interpolate an $L^2$ estimate
for a sum over trees with bounds for its higher moments. The resulting
Carleson estimate is local on every dyadic interval. We select the
families of trees separately for $f_1,f_2,f_3$. Section~\ref{sec:paths}
allows us to use these families together without imposing any conditions
on their relative positions. Our argument is formulated for
the naturally associated trilinear form  and ends with H\"older's inequality for
three maximal functions, so it is confined to the Banach triangle.
The negative assertion of Theorem~\ref{th:main} shows that this restriction is necessary for
the disc multiplier.
\end{remark}

\subsection{\texorpdfstring{Outline of the proof of the positive assertion of Theorem~\ref{th:main}}{Outline of the proof of the disc bound}}
For the positive assertion we put $p_3=p'$, so that
$1/p_1+1/p_2+1/p_3=1$. After the reductions in Section~\ref{sec:model},
the form is localized
near one of the six points of the circle at which the boundary is tangent
to a degenerate direction, or on a compact arc away from these points,
and is decomposed into wave packets at two
different spatial scales. As in the theory of uniform bounds for the
bilinear Hilbert transforms~\cite{MTT,UW}, the wave packets of $f_1$ have spatial scale $T$, while those of $f_2,f_3$ have the shorter scale $S=\beta T$. A family of arcs of the circle is treated simultaneously,
using the fact that their projections to each coordinate axis are
disjoint, in the spirit of Demeter and Gautam~\cite{DG}.

We select trees in each of the three frequency coordinates
(Section~\ref{sec:transfer}). We do this separately on the two sides
of the top frequency, as in the work of Lacey and Thiele~\cite{LT1,LT2}. On either side, the order of selection separates
the spatial intervals of wave packets at widely different scales whenever their
Fourier supports intersect. This yields a square estimate for their sum. Interpolation
with higher moment estimates, applied on an interval maximizing the
local Carleson ratio, gives the required range for the exponents $q_j$ in the Carleson estimates.
At a fixed level of each of the three selections the form is covered by any one of
three families of trees, one for each coordinate. We choose the family of
smallest Carleson bound. The spatial density is accounted for separately
by the measure of the union of the initial intervals for the second and third coordinates. On the trees of the chosen family, the wave packets and partial sums associated with all three functions are estimated by functions on the line which are independent of
the top frequency of the tree (Section~\ref{sec:paths}). The bounds for their high moments contain only an arbitrarily small power of the
normalized total length of the tops in their \emph{own} covers. The exponents $q_j$ in the Carleson estimates can be chosen with reciprocals adding up to strictly more
than one. More precisely, the summation over the three nonnegative integer levels
$m_1,m_2,m_3$ reduces to the convergence of
\begin{equation}\label{eq:intro-sum}
 \sum_{(m_1,m_2,m_3)\in\mathbb N_0^3}
  \Big(\min_{1\le i\le3}2^{q_i m_i}\Big)
  \prod_{j=1}^3 2^{-m_j+q_jm_j/v},
\end{equation}
where $v$ may be taken arbitrarily large and $1/q_j$ arbitrarily close to
$\min(1/2,1-1/p_j)$ from below; see \eqref{eq:finallevel}. Since
$\sum_{j=1}^{3}\min(1/2,1-1/p_j)>1$ in the open Banach triangle, this sum is
finite. Indeed, if $p_1,p_2,p_3\ge2$, then $\sum_{j=1}^{3}\min(1/2,1-1/p_j)=3/2$; and if one exponent, say $p_1$, is smaller than two, then
$p_2,p_3>2$, the other two terms contribute exactly one, and the
remaining term $1-1/p_1$ is positive. The summation over the spatial
densities in Section~\ref{sec:sum} is needed because the two spatial scales $T$ and $S$ are different.

The term in which both wave packets at the shorter scale are low frequency
cutoffs cannot be estimated by absolute values; it is treated by the
summation by parts in Lemma~\ref{lem:canonical}, which uses only maximal
partial sums over scales of the first factor (Lemma~\ref{lem:primitive}).
Figures~\ref{fig:circle}--\ref{fig:tree} illustrate the main steps: the
exceptional points and the arcs, the wave packet decomposition near the
curved boundary, the structure of the sets of scales $T$ with $x\in E_T$, and the splitting of
a tree into exterior, intermediate and central regions.

\subsection*{Notation}
We write $\mathbb N_0=\{0,1,2,\ldots\}$ for the set of nonnegative integers.
We write $A\lesssim B$ if $A\le CB$ for a constant $C$ which may depend
on the exponents and on the fixed auxiliary parameters chosen below, but
not on the functions, the number of scales, or the arc; we write
$A\lesssim_v B$ to indicate dependence on an additional parameter $v$.
The constant $C$ may change from line to line. In
Sections~\ref{sec:model}--\ref{sec:sum} all dyadic intervals are half
open and belong to one fixed dyadic grid $\D$. For an interval $J$ we
denote by $|J|$ its length and by $c(J)$ its center. We denote by $M$ the
uncentered Hardy--Littlewood maximal operator and set
$M_r(f)=(M(|f|^r))^{1/r}$ for $r\ge 1$. For a set $E$ we write $\chi_E$ for
its characteristic function.

\section{Transference to the torus}\label{sec:transfer-torus}

For $R>0$ let $\mathcal B_R$ be the bilinear multiplier operator on $\R^n$
with symbol $\chi_{\{|\xi|^2+|\eta|^2<R^2\}}$. With
$\delta^R(f)(x)=f(Rx)$ we have
\begin{equation}\label{eq:dilation}
 \mathcal B_R(\delta^R(f),\delta^R(g))=\delta^R(\mathcal B_1(f,g)),
\end{equation}
as one sees by the change of variables $(\xi,\eta)\mapsto(R\xi,R\eta)$.
Since $\|\delta^R(h)\|_{L^{s}}=R^{-n/s}\|h\|_{L^s}$ for every $s$, and
$1/p=1/p_1+1/p_2$, the norms of $\mathcal B_R$ from
$L^{p_1}\times L^{p_2}$ to $L^p$ (or to $L^{p,\infty}$) are independent
of $R$.

\begin{proposition}\label{prop:transference}
Let $n\ge1$, $1\le p_1,p_2\le\infty$ and $1/p=1/p_1+1/p_2$, and let $S_R$ be
the spherical partial sums \eqref{eq:circular} on $\TTT^n$.
\begin{enumerate}
\item[(i)] If $S_R(f,g)$ converges in $L^p(\TTT^n)$ for all
$f\in L^{p_1}(\TTT^n)$ and $g\in L^{p_2}(\TTT^n)$, the operators $S_R$,
$R>0$, are uniformly bounded from $L^{p_1}(\TTT^n)\times L^{p_2}(\TTT^n)$
to $L^p(\TTT^n)$. If $p_1,p_2<\infty$, the converse holds,
and the limit is $fg$.
\item[(ii)] If $1<p_1,p_2<\infty$, $p>1$, and $\mathcal B$ is bounded from $L^{p_1}(\R^n)\times
L^{p_2}(\R^n)$ to $L^p(\R^n)$ with norm $C$, then the operators $S_R$
are bounded from $L^{p_1}(\TTT^n)\times L^{p_2}(\TTT^n)$ to
$L^p(\TTT^n)$ with norms at most $C$.
\item[(iii)] If the operators $S_R$, $R>0$, are bounded from
$L^{p_1}(\TTT^n)\times L^{p_2}(\TTT^n)$ to $L^{p,\infty}(\TTT^n)$ with
norms at most $C$, then for all $f,g\in C_c^\infty(\R^n)$,
\[
 \|\mathcal B(f,g)\|_{L^{p,\infty}(\R^n)}
 \le C\,\|f\|_{L^{p_1}(\R^n)}\,\|g\|_{L^{p_2}(\R^n)}.
\]
If $p_1,p_2<\infty$ this gives a unique bounded extension.
The same assertions hold with $L^p$ in place of $L^{p,\infty}$.
If instead the $S_R$ obey a uniform restricted weak-type estimate,
then $\mathcal B$ obeys the same restricted weak-type estimate.
\end{enumerate}
\end{proposition}

\begin{proof}
(i) Suppose first that $S_R(f,g)$ converges in $L^p$ for all $f,g$.
Then the norms are bounded for all $R>0$, since on each bounded range
of $R$ only finitely many distinct partial sum operators occur.
The uniform boundedness principle applies to continuous linear maps
from a Banach space to $L^p$ also when $p<1$: the Baire category argument
uses only the quasi-triangle inequality and homogeneity.
Apply it first to $g\mapsto S_R(f,g)$ for fixed $f$, and then to
$f\mapsto S_R(f,g)$ for $R>0$ and $\|g\|_{L^{p_2}}\le1$.
This gives the uniform bound for the $S_R$.

Conversely, suppose that $p_1,p_2<\infty$ and the $S_R$ are uniformly
bounded. Given $f,g$ and $\eps>0$, choose trigonometric polynomials
$P,Q$ with $\|f-P\|_{L^{p_1}}<\eps$ and $\|g-Q\|_{L^{p_2}}<\eps$.
For sufficiently large $R$, $S_R(P,Q)=PQ$, and
\[
 S_R(f,g)-fg=S_R(f-P,g)+S_R(P,g-Q)+(PQ-fg).
\]
The uniform bound, H\"older's inequality and the triangle inequality
(or the quasi-triangle inequality if $p<1$) give
\[
 \limsup_{R\to\infty}\|S_R(f,g)-fg\|_{L^p}
 \lesssim\eps\big(\|f\|_{L^{p_1}}+\|g\|_{L^{p_2}}+\eps\big).
\]
Letting $\eps\to0$ proves the assertion.

(ii) This is a bilinear version of de~Leeuw's theorem~\cite{dL}; general
transference results of this type are contained in \cite{FS} and
\cite{GH}. A small change of radius makes the symbol locally constant near
every lattice point, so we include the short argument. The set
$\{(k,l)\in\Z^{2n}:|k|^2+|l|^2<R^2\}$ is unchanged if $R^2$
is replaced, when integral, by a sufficiently close smaller non-integer, so we may assume that
$R^2\notin\Z$. Then no lattice point lies on the sphere of radius $R$,
and the symbol $m_R=\chi_{\{|\xi|^2+|\eta|^2<R^2\}}$ is constant in a
neighborhood of every point of $\Z^{2n}$. By \eqref{eq:dilation} the
operator $\mathcal B_R$ has norm $C$. Let $P,Q$ be trigonometric
polynomials, and let $\phi$ be a Schwartz function on $\R^n$ whose
Fourier transform has compact support. Set $\phi_\eps(x)=\phi(\eps x)$.
For sufficiently small $\eps>0$, $m_R$ is constant on the product of
the Fourier supports of $\mathcal M^k(\phi_\eps)$ and
$\mathcal M^l(\phi_\eps)$ for every pair of frequencies $k,l$ occurring
in $P,Q$, with value $m_R(k,l)$. (Here
$\mathcal M^k(h)(x)=e^{2\pi i k\cdot x}h(x)$.)
By expanding the two polynomials and using Fourier inversion we obtain
\[
 \mathcal B_R(P\phi_\eps,Q\phi_\eps)
   =S_R(P,Q)\phi_\eps^2.
\]
It follows that
\[
 \|S_R(P,Q)\phi_\eps^2\|_{L^p(\R^n)}
 \le C\|P\phi_\eps\|_{L^{p_1}(\R^n)}
       \|Q\phi_\eps\|_{L^{p_2}(\R^n)}.
\]
For any continuous periodic $F$ and $h\in L^1(\R^n)$,
\[
 \lim_{\eps\to0}\eps^n\int_{\R^n}F(x)h(\eps x)\,dx
 =\int_{\TTT^n}F(x)\,dx\int_{\R^n}h(x)\,dx.
\]
This follows from the Riemann--Lebesgue lemma for characters, and
then by uniform approximation for $F$. Multiply the preceding norm
inequality by $\eps^{n/p}$ and apply this identity to each norm,
using $1/p=1/p_1+1/p_2$. We obtain
\[
 \|S_R(P,Q)\|_{L^p(\TTT^n)}\,\|\phi^2\|_{L^p(\R^n)}
 \le C\|P\|_{L^{p_1}(\TTT^n)}\|Q\|_{L^{p_2}(\TTT^n)}
       \|\phi\|_{L^{p_1}(\R^n)}\|\phi\|_{L^{p_2}(\R^n)}.
\]
Take $\phi=\chi_{[0,1]^n}*\rho_\delta$, where
$\rho_\delta(x)=\delta^{-n}\rho(x/\delta)$ and $\rho$ is a nonnegative
Schwartz function of integral one with compact Fourier support
(such a function is obtained by normalizing the squared modulus of
a nonzero Schwartz function with compact Fourier support).
Then $\phi$ is Schwartz with compact Fourier support and converges
to $\chi_{[0,1]^n}$ in $L^{p_1}$, $L^{p_2}$ and $L^{2p}$ as
$\delta\to0$. Thus the three norms of $\phi,\phi^2$ tend to one,
giving $\|S_R(P,Q)\|_p\le C\|P\|_{p_1}\|Q\|_{p_2}$. Density proves
the assertion.
(iii) Let $f,g\in C_c^\infty(\R^n)$ be supported in the ball of radius
$\varrho$, and let $\lambda>4\varrho$. Consider the $\lambda$-periodic
functions $f_\lambda(x)=\sum_{k\in\Z^n}f(x+\lambda k)$ and $g_\lambda$,
defined in the same way, on the cube $Q_\lambda=[-\lambda/2,\lambda/2)^n$.
Direct integration over $Q_\lambda$ gives the Fourier coefficients of $f_\lambda$
with respect to the characters $e^{2\pi i k\cdot x/\lambda}$ as
$\lambda^{-n}\widehat f(k/\lambda)$. Let $F(y)=f_\lambda(\lambda y)$ and
$G(y)=g_\lambda(\lambda y)$, which are functions on $\TTT^n$ with
$\widehat F(k)=\lambda^{-n}\widehat f(k/\lambda)$. Then for
$x\in Q_\lambda$,
\begin{equation}\label{eq:riemann}
 S_{\lambda R}(F,G)(x/\lambda)=\sum_{\substack{(k,l)\in\Z^{2n}\\
 |k/\lambda|^2+|l/\lambda|^2<R^2}}\lambda^{-2n}\,\widehat f(k/\lambda)\,
 \widehat g(l/\lambda)\,e^{2\pi i x\cdot(k+l)/\lambda}.
\end{equation}
The right side is a Riemann sum, with mesh $1/\lambda$, for the
integral defining $\mathcal B_R(f,g)(x)$ over the bounded set
$\{|\xi|^2+|\eta|^2<R^2\}$. The integrand is continuous, and the boundary
of the ball has measure zero; hence \eqref{eq:riemann} converges to
$\mathcal B_R(f,g)(x)$ as $\lambda\to\infty$, uniformly for $x$ in compact
sets. On the other hand, for $\lambda>4\varrho$ the functions $f_\lambda$
and $f$ coincide on $Q_\lambda$, so that
\[
 \|F\|_{L^{p_1}(\TTT^n)}=\lambda^{-n/p_1}\|f\|_{L^{p_1}(\R^n)},\qquad
 \|G\|_{L^{p_2}(\TTT^n)}=\lambda^{-n/p_2}\|g\|_{L^{p_2}(\R^n)} .
\]
Changing variables $y=x/\lambda$ and using the hypothesis and
$1/p=1/p_1+1/p_2$, we obtain
\begin{align*}
 \|S_{\lambda R}(F,G)(\cdot/\lambda)\|_{L^{p,\infty}(Q_\lambda)}
 &=\lambda^{n/p}\|S_{\lambda R}(F,G)\|_{L^{p,\infty}(\TTT^n)}\\
 &\le C\lambda^{n/p}\|F\|_{L^{p_1}(\TTT^n)}\|G\|_{L^{p_2}(\TTT^n)}\\
 &=C\|f\|_{L^{p_1}}\|g\|_{L^{p_2}} .
\end{align*}
Let $K$ be a compact set. Since the weak $L^p$ quasi-norm is lower
semicontinuous under pointwise convergence, letting $\lambda\to\infty$ we
obtain
\[
 \|\chi_K\,\mathcal B_R(f,g)\|_{L^{p,\infty}}\le
 C\|f\|_{L^{p_1}}\|g\|_{L^{p_2}},
\]
and letting $K$ increase to $\R^n$ gives the same bound for
$\mathcal B_R(f,g)$. Taking $R=1$ proves the claimed a priori estimate,
including when $p_1=\infty$ or $p_2=\infty$ (where weak $L^\infty$ means
$L^\infty$). Smooth spatial truncation gives the same estimate on Schwartz
functions, since the Fourier transforms converge in $L^1$. When $p_1,p_2<\infty$, density and completeness of the target quasi-normed space
give the unique bounded extension. The same argument, with Fatou's lemma,
applies to $L^p$.
For the restricted weak-type assertion, take $f=\chi_E$ and
$g=\chi_F$ for bounded measurable sets of positive measure.
The periodizations are characteristic functions on the torus, and their
Fourier transforms before periodization are continuous, as required
in the Riemann sum argument. The same computation now uses the
restricted weak-type hypothesis. For arbitrary finite-measure sets
truncate them to bounded sets; convergence in $L^1$ gives uniform
convergence of their Fourier transforms and hence of the corresponding multiplier values, since
the symbol is bounded and compactly supported. Lower semicontinuity
completes the argument.
\end{proof}

\begin{proof}[Proof of Corollary~\ref{cor:torus}]
(a) By the positive assertion of Theorem~\ref{th:main}, $\mathcal B$ is bounded from
$L^{p_1}(\R)\times L^{p_2}(\R)$ to $L^p(\R)$, so the conclusion follows
from parts (ii) and (i) of Proposition~\ref{prop:transference}.

(b) By the negative assertion of Theorem~\ref{th:main} and by Theorem~\ref{th:ball}, the strong
Euclidean estimate fails in every remaining case. By Proposition~\ref{prop:transference}(iii), a uniform strong bound for
$S_R$ would imply the Euclidean estimate on compactly supported smooth
functions, a contradiction. The first implication of part~(i) of that
proposition, valid also when $p_1=\infty$ or $p_2=\infty$, shows that for some
pair of functions $f,g$ the sequence $S_R(f,g)$ cannot converge in $L^p(\TTT^n)$.
\end{proof}

\subsection{Endpoint exponents}\label{sec:endpoints}
In this subsection $n\ge1$ and $1\le p_1,p_2\le\infty$. For $a\in\R^n$
let $\mathcal M^a(f)(x)=e^{2\pi ia\cdot x}f(x)$, and for a unit vector
$u\in\R^n$ let $P_u$ and $H_u$ be the directional Riesz projection and
the directional Hilbert transform,
\[
 \widehat{P_u(f)}(\xi)=\chi_{\{u\cdot\xi<0\}}\widehat f(\xi),\qquad
 \widehat{H_u(f)}(\xi)=-i\operatorname{sgn}(u\cdot\xi)\widehat f(\xi),
 \qquad P_u=\tfrac12(I-iH_u).
\]
If $f$ is real-valued, then $|P_u(f)|\ge\frac12|H_u(f)|$. We denote by $H$
the Hilbert transform on the line, so that
$H(\chi_{[0,1]})(x)=\frac1\pi\log|x/(x-1)|$.
For $f$ smooth with compact support we have
\[
 H_u(f)(x)=\frac1\pi\,\mathrm{p.v.}\int_{\R}f(x-su)\,\frac{ds}s ,
\]
and $P_u$ and $H_u$ are bounded on $L^s(\R^n)$ for $1<s<\infty$, uniformly
in $u$. The next two lemmas identify the limits of $\mathcal B_R$ at the
boundary points $(Ru,0)$ and $R(u,u)/\sqrt2$ of the ball of radius $R$.

\begin{lemma}[Tangent half-spaces]\label{lem:tangent}
Let $\Omega\subset\R^n\times\R^n$ be open, with $C^1$ boundary near
$z=(a,b)\in\partial\Omega$, and let $(v,w)$ be its outward unit normal
there. Write $T_\Omega$ for the bilinear multiplier with symbol
$\chi_\Omega$. For Schwartz functions $f,g$,
\begin{equation}\label{eq:lim}
 \mathcal M^{-R(a+b)}(T_{R\Omega}(\mathcal M^{Ra}(f),\mathcal M^{Rb}(g)))
 \longrightarrow T_{\{v\cdot\xi+w\cdot\eta<0\}}(f,g)
 \qquad(R\to\infty)
\end{equation}
uniformly on $\R^n$.
\end{lemma}

\begin{proof}
The function on the left of \eqref{eq:lim}, obtained after modulation by $-R(a+b)$, is
\[
 \int_{\R^n} \int_{\R^n} \chi_\Omega\Big(z+\frac{(\xi,\eta)}R\Big)
 \widehat f(\xi)\,\widehat g(\eta)\,
 e^{2\pi i x\cdot(\xi+\eta)}\,d\xi\,d\eta .
\]
At a point $(\xi,\eta)$ with $v\cdot\xi+w\cdot\eta\ne0$, a local
$C^1$ defining function, expanded to first order at $z$, shows that
the symbol tends to $\chi_{\{v\cdot\xi+w\cdot\eta<0\}}$.
The hyperplane on which the limiting linear functional is zero has
measure zero. The integral of the absolute difference of the symbols
against $|\widehat f(\xi)|\,|\widehat g(\eta)|$ bounds the error
independently of $x$ and tends to zero by dominated convergence.
\end{proof}

\begin{lemma}\label{lem:tangent2}
Let $f,g$ be Schwartz functions on $\R^n$ and let $u\in\R^n$ be a unit
vector. Then, uniformly on $\R^n$ as $R\to\infty$,
\begin{align*}
 \mathcal M^{-Ru}(\mathcal B_R(\mathcal M^{Ru}(f),g))&\longrightarrow
 P_u(f)\,g,\\
 \mathcal M^{-\sqrt2Ru}\big(\mathcal B_R(\mathcal M^{Ru/\sqrt2}(f),
 \mathcal M^{Ru/\sqrt2}(g))\big)&\longrightarrow P_u(fg).
\end{align*}
Consequently, if
$\|\mathcal B(f,g)\|_{L^p}\le C\|f\|_{L^{p_1}}\|g\|_{L^{p_2}}$ for all
$f,g\in C_c^\infty(\R^n)$, then for all such $f,g$
\begin{equation}\label{eq:tangentbounds}
 \|P_u(f)\,g\|_{L^p}\le C\|f\|_{L^{p_1}}\|g\|_{L^{p_2}},\qquad
 \|P_u(fg)\|_{L^p}\le C\|f\|_{L^{p_1}}\|g\|_{L^{p_2}} .
\end{equation}
\end{lemma}

\begin{proof}
For the unit ball, apply \eqref{eq:lim} at the points
$(u,0)$ and $(u,u)/\sqrt2$, whose outward normals are the same
unit vectors. The two half-space symbols are respectively
$\chi_{\{u\cdot\xi<0\}}$ and $\chi_{\{u\cdot(\xi+\eta)<0\}}$,
giving the two asserted limits. By \eqref{eq:dilation} the assumed
estimate holds for every $\mathcal B_R$ with the same constant;
modulations preserve compact support, smoothness, and the norms $\|f\|_{p_1},\|g\|_{p_2}$.
Fatou's lemma (or the essential supremum when $p=\infty$) yields
\eqref{eq:tangentbounds}.
\end{proof}

We record a passage from characteristic functions to bounded functions
which is valid for all $p>0$, including the quasi-Banach range.
Suppose that $T_m$ has symbol $m\in L^1\cap L^\infty$ and obeys
the restricted weak-type estimate with constant $C$ at $(p_1,p_2,p)$.
Throughout, support measures of measurable functions
mean the measures of their nonzero sets (or any measurable sets
outside of which they vanish almost everywhere).
Let $f$ be compactly supported and $0\le f\le1$. Partition $\R^n$ into
cubes of side length $\delta$, and denote this partition by $\mathcal Q_\delta$. By nonatomicity choose a measurable
set $E_{\delta,Q}\subseteq Q\cap\{f>0\}$ with measure $\int_Q f(x)\,dx$.
Writing $E_\delta=\bigcup_{Q\in\mathcal Q_\delta} E_{\delta,Q}$, cancellation on each cube gives
\[
 |\widehat{\chi_{E_\delta}}(\xi)-\widehat f(\xi)|
 \le C_n\delta|\xi|\,\|f\|_1 .
\]
Indeed, subtract the value of the character at the center of each
cube before estimating the integral there, and sum over the cubes.
Apply the same construction to $0\le g\le1$, obtaining $F_\delta$.
The two Fourier transforms converge uniformly on bounded frequency
sets, and are uniformly bounded by the $L^1$ norms of $f$ and $g$.
Dominated convergence against $|m|$ now implies uniform convergence
of $T_m(\chi_{E_\delta},\chi_{F_\delta})$ to $T_m(f,g)$: the integral
of the absolute difference of the products of the Fourier transforms
against $|m|$ bounds the error independently of the spatial variable $x$.
Since $|E_\delta|=\|f\|_1$ and $|F_\delta|=\|g\|_1$ for the nonnegative functions $f,g$, lower semicontinuity gives the bound
$C\|f\|_1^{1/p_1}\|g\|_1^{1/p_2}$. Scaling by the supremum norms,
writing each of $f,g$ as a linear combination of four nonnegative functions, and
using the quasi-triangle inequality for the sixteen terms, we obtain
\[
 \|T_m(f,g)\|_{L^{p,\infty}}
 \lesssim_p C\,
 \|f\|_\infty^{1-1/p_1}\|f\|_1^{1/p_1}
 \|g\|_\infty^{1-1/p_2}\|g\|_1^{1/p_2}.
\]
For bounded functions $f,g$ with supports of finite measure the same estimate
follows by an $L^1$ truncation, since $m\in L^1$. In particular,
\begin{equation}\label{eq:restricted-support}
 \|T_m(f,g)\|_{L^{p,\infty}}
 \lesssim_p C\|f\|_\infty\|g\|_\infty
 |\supp f|^{1/p_1}|\supp g|^{1/p_2}.
\end{equation}
The implicit constant is independent of the symbol and its frequency
support. The estimate includes $p=\infty$ and its right side is invariant under separate modulations of $f$ and $g$.
By dilation, if $T_\Omega$ has the restricted weak-type bound,
\eqref{eq:restricted-support} holds with $T_{R\Omega}$ uniformly in $R$.

More generally, let $p_1<v<\infty$. For $f$ of finite support
measure in $L^v$ and bounded $g$ of finite support measure, we have
\begin{equation}\label{eq:restricted-L2}
 \|T_m(f,g)\|_{L^{p,\infty}}
 \lesssim_{p,p_1,v} C
 |\supp f|^{1/p_1-1/v}\|f\|_v
 \|g\|_\infty|\supp g|^{1/p_2}.
\end{equation}
To see this, let $f_j=f\chi_{\{2^j<|f|\le2^{j+1}\}}$ and put
$M=|\supp f|$, $L=\|f\|_v$. We may assume $M,L>0$. Then
$|\supp f_j|\le\min(M,2^{-jv}L^v)$. Fix $0<s<\min(1,p)$.
Since $p/s>1$, the equivalent norm
\[
 \|H\|^*=\sup_{0<|E|<\infty}|E|^{-1/(p/s)'}\int_E |H(x)|\,dx
\]
on $L^{p/s,\infty}$ is between its usual quasi-norm and
$(p/s)'$ times that quasi-norm. Fix a finite set $F\subset\Z$. Applied to $|\sum_{j\in F} H_j|^s\le\sum_{j\in F}
|H_j|^s$, it gives
\[
 \Big\|\sum_{j\in F} H_j\Big\|_{L^{p,\infty}}^s
 \lesssim_{p,s}\sum_{j\in F}\|H_j\|_{L^{p,\infty}}^s
\]
Here $p$ is finite since $p_1<v<\infty$.
Applying this to $H_j=T_m(f_j,g)$ and using
\eqref{eq:restricted-support}, the remaining sum satisfies
\[
 \sum_{j\in\Z} 2^{js}\min(M,2^{-jv}L^v)^{s/p_1}
 \lesssim_{s,p_1,v} L^sM^{s(1/p_1-1/v)},
\]
by splitting at $2^j\asymp L/M^{1/v}$; the series above this scale
converges because $v>p_1$. The partial sums of $f_j$ converge in $L^1$
by H\"older's inequality and dominated convergence, so the corresponding multiplier functions converge uniformly. Lower semicontinuity proves
\eqref{eq:restricted-L2}. We use the case $v=2$ below.

\begin{proof}[Proof of the endpoint counterexamples]
We prove the negative assertion of Theorem~\ref{th:main}, the endpoint
cases of Theorem~\ref{th:ball}, and Theorem~\ref{th:weak}(a), together with
the cases of (b) and (c) in which $p_1=\infty$ or $p_2=\infty$
and the restricted weak-type assertion when $p<1$.
By the symmetry $\mathcal B(f,g)=\mathcal B(g,f)$ it suffices to
consider the cases $p_1=\infty$ and $p\le1$, since $p_1=1$ implies $p\le1$. We write
$x=(x_1,x')$ with $x'\in\R^{n-1}$ and take $u=e_1$, so that $H_u$ is the
Hilbert transform in the variable $x_1$; when $n=1$ the factors
depending on $x'$ are omitted. Let $\rho$ be a nonnegative even smooth
function on $\R$ supported in $[-1,1]$ with $\int_{\R}\rho(s)\,ds=1$, let
$\rho_\eps(s)=\eps^{-1}\rho(s/\eps)$, and let $\chi_0$ be a smooth
function on $\R^{n-1}$ with $0\le\chi_0\le1$, equal to one on the unit
ball and supported in the ball of radius two. For every nonnegative
integrable function $\phi$ supported in $[-1,1]$ and every $|s|\ge2$,
\begin{equation}\label{eq:Htail}
 |H(\phi)(s)|=\frac1\pi\int_{\R}\frac{\phi(y)}{|s-y|}\,dy
 \ge\frac{2}{3\pi|s|}\int_{\R}\phi(y)\,dy .
\end{equation}
Let $0<\eps<1/8$. For the strong-type counterexamples we argue under the hypothesis
\eqref{eq:tangentbounds}; the weak-type counterexamples will use its weak
analogue, derived from the tangent limits under the corresponding
weak-type hypothesis.

\emph{The case $p_1=\infty$.} Then $p=p_2$. Let
$f(x)=(\chi_{[0,1]}*\rho_\eps)(x_1)\,\chi_0(x')$, so that
$\|f\|_{L^\infty}\le1$ and
$H_u(f)(x)=(H(\chi_{[0,1]})*\rho_\eps)(x_1)\,\chi_0(x')$. For $|x_1|\le\eps$
the function $\frac1\pi\log|y/(y-1)|$ is at most
$-\frac1\pi\log\frac1{4\eps}$ on the interval
$[x_1-\eps,x_1+\eps]$, and therefore
$|P_u(f)(x)|\ge\frac1{2\pi}\log\frac1{4\eps}$ when $|x_1|\le\eps$ and
$|x'|\le1$. Choose a nonnegative smooth
$g_\eps$, bounded by one and supported where $|x_1|\le\eps$ and $|x'|\le1$,
equal to one where $|x_1|\le\eps/2$ and $|x'|\le1/2$. For $p=p_2$ we have
\[
 \|P_u(f)\,g_\eps\|_{L^{p,\infty}}
 \gtrsim_n \log(1/\eps)\,\eps^{1/p},\qquad
 \|g_\eps\|_{L^p}\lesssim_n\eps^{1/p},\qquad
 |\supp g_\eps|\lesssim_n\eps .
\]
These estimates include $p=\infty$, with $\eps^{1/p}=1$ and the essential
supremum in place of the weak quasi-norm. A weak-type bound for $\mathcal B$
would give the same bound for the axial tangent operator by the first
limit in Lemma~\ref{lem:tangent2}, dilation, and lower semicontinuity under
pointwise convergence. The displayed inequalities contradict this bound.
For every $p\ge1$, a restricted weak-type bound would similarly give
\eqref{eq:restricted-support} for the axial tangent operator applied to
$f,g_\eps$ (modulating $f$ does not change its support or absolute value).
Since $|f|\le1$ and $0<|\supp f|\lesssim_n 1$, its right side is
$O(\eps^{1/p})$, again a contradiction. By symmetry, this proves the
weak-type and restricted weak-type assertions for $p_1=\infty$ or $p_2=\infty$. The strong-type assertion follows as well.

\emph{The case $p\le1$.} Take the fixed functions
$f(x)=g(x)=\rho(x_1)\,\chi_0(x')$. By \eqref{eq:Htail} applied to
$\rho^2$ and by the reality of $fg$,
\[
 |P_u(fg)(x)|\ge\frac{\int_{\R}\rho^2(s)\,ds}{3\pi |x_1|}
 \qquad (|x_1|\ge2,\ |x'|\le1).
\]
The $p$th power of this lower bound has infinite integral for every
$p\le1$, whereas the norms of $f$ and $g$ are finite. This contradicts
\eqref{eq:tangentbounds}.

\emph{Weak-type failure when $p<1$.} The diagonal tangent limit, together with lower semicontinuity
of the weak $L^p$ quasi-norm under pointwise convergence, gives the
weak-type analogue of the second inequality in \eqref{eq:tangentbounds}.
For the functions $f,g$ just chosen, the distribution function of $P_u(fg)$
is bounded from below by $c/\lambda$ for all sufficiently small
$\lambda>0$. Hence its weak $L^p$ quasi-norm is infinite when $p<1$.
If a restricted weak-type estimate held, \eqref{eq:restricted-support}
applied to the modulations of these fixed functions $f,g$ for the diagonal tangent limit
would give a finite uniform bound, contradicting the same infinite weak
quasi-norm.
Proposition~\ref{prop:transference}(iii) gives the assertions on the torus when $p<1$ or at least one of $p_1,p_2$ is infinite, including the restricted weak-type assertions.
\end{proof}

\subsection{\texorpdfstring{Growth at and below $p=1$ on the torus}{Growth at and below p=1 on the torus}}\label{sec:log}

\begin{proof}[Proof of Theorem~\ref{th:log}]
\emph{Upper bound.} Let $N=\lceil R^2\rceil-1\ge0$, so that for integers
$m$ the conditions $m<R^2$ and $m\le N$ are equivalent. For
trigonometric polynomials $f$ and for $t\in\R$ let
\[
 U_t(f)(x)=\sum_{k\in\Z^n}\widehat f(k)\,e^{2\pi i(k\cdot x+t|k|^2)},
 \qquad D_N(t)=\sum_{m=0}^Ne^{-2\pi imt}.
\]
Since $|k|^2+|l|^2$ is a nonnegative integer, orthogonality on $[0,1]$
gives
\[
 S_R(f,g)(x)=\int_0^1D_N(t)\,U_t(f)(x)\,U_t(g)(x)\,dt .
\]
By Plancherel's theorem $U_t$ is an isometry on $L^2(\TTT^n)$, so
Minkowski's inequality and the Cauchy--Schwarz inequality yield
$\|S_R(f,g)\|_{L^1}\le\|D_N\|_{L^1([0,1])}\|f\|_{L^2}\|g\|_{L^2}$. Since
$|D_N(t)|\le\min\{N+1,(2\operatorname{dist}(t,\Z))^{-1}\}$, we have
$\|D_N\|_{L^1([0,1])}\le C\log(N+2)\le C\log(2+R)$, and the estimate
extends to all of $L^2(\TTT^n)$ by density.

\emph{Lower bounds.} For functions of the first coordinate alone the
operator on $\TTT^n$ coincides with that on $\TTT$, and all relevant
norms and measures are unchanged. Thus we may assume $n=1$.
Since $S_R(1,1)=1$, it suffices to consider large $R$. Let
\[
 a=\Big\lceil\frac R{\sqrt2}\Big\rceil,\qquad
 M=\Big\lfloor\frac{\sqrt a}{2}\Big\rfloor,
\]
and fix a nonzero nonnegative $\varphi\in C_c^\infty((0,1))$. Set
\[
 f_M(x)=\sum_{j\in\Z}\varphi(j/M)e^{2\pi i(a+j)x},\qquad
 g_M(x)=\sum_{l\in\Z}\varphi(l/M)e^{2\pi i(a-l)x}.
\]
Two discrete summations by parts, together with the trivial bound
$CM$, yield the pointwise bound
$CM(1+M\operatorname{dist}(x,\Z))^{-2}$ for both functions:
indeed, the sum of the absolute second differences of the
coefficients is $O(M^{-1})$. In particular
\[
 \|f_M\|_\infty,\|g_M\|_\infty\lesssim M,\qquad
 \|f_M\|_1,\|g_M\|_1\lesssim1 .
\]
Consequently the product of the $L^{p_1}$ and $L^{p_2}$ norms
is $O(M^{2-1/p})$, including infinite exponents.

For indices with nonzero coefficients, $0\le j,l<M$, and
\[
 (a+j)^2+(a-l)^2=2a^2+2a(j-l)+j^2+l^2 .
\]
If $j-l\ge1$, this exceeds $R^2$; if $j-l\le-3$, it is at
most $2a^2-6a+2M^2<2(a-1)^2<R^2$ for large $R$.
Thus, with $z=e^{-2\pi ix}$,
\[
 e^{-4\pi iax}S_R(f_M,g_M)(x)=M\sum_{d=0}^{\infty}c_dz^d,
 \qquad a_d=\frac1M\sum_{j\in\Z}\varphi(j/M)\varphi((j+d)/M),
\]
where $0\le c_d\le a_d$ and $c_d=a_d$ for $d\ge3$. Both $a_d$ and $c_d$ vanish for $d\ge M$. Since
$\varphi$ is nonnegative and not identically zero, $a_0\gtrsim1$
for large $M$. The smoothness of $\varphi$ gives
\[
 |a_1-a_0|+\sum_{d=2}^{\infty}|a_d-2a_{d-1}+a_{d-2}|\lesssim M^{-1}:
\]
the first difference is $O(M^{-1})$, each second difference is
$O(M^{-2})$, and at most $O(M)$ are nonzero. Multiplying the polynomial
$\sum_{d=0}^{\infty}a_dz^d$ by $(1-z)^2$ and using the fact that changing its
first three coefficients contributes only $O(1)$, we obtain
\[
 \sum_{d=0}^{\infty}c_dz^d
 =\frac{a_0}{1-z}+O\Big(1+\frac1{M|1-z|^2}\Big)
 \qquad(|z|=1,\ z\ne1).
\]
For $z=e^{-2\pi ix}$ and $A/M\le x\le\delta_0$, with $A$ sufficiently
large and $\delta_0>0$ sufficiently small, the errors are bounded
by half the absolute value of the first term, since
$|1-z|\asymp x$. Hence
\[
 |S_R(f_M,g_M)(x)|\gtrsim \frac Mx
 \qquad(A/M\le x\le\delta_0).
\]
For $p=1$ integration gives $\|S_R(f_M,g_M)\|_1\gtrsim M\log M$.
Division by the product of the norms proves (a), with constants
independent of the conjugate exponents. For $p<1$ the same pointwise
estimate on $[\delta_0/2,\delta_0]$ gives
$\|S_R(f_M,g_M)\|_{L^{p,\infty}}\gtrsim_p M$.

To obtain the restricted weak-type lower bound, denote the constant
in (b) by $C_R$. The characteristic-function approximation preceding
\eqref{eq:restricted-support} works on the torus too: partition the
unit cube into small cubes, replace each function with values in $[0,1]$ by an indicator of the same mass on each cube, and pass to
the limit in the finitely many Fourier coefficients used by $S_R$.
Applying the same scaling and decomposition into nonnegative functions to $f_M,g_M$ yields
\[
 \|S_R(f_M,g_M)\|_{L^{p,\infty}}
 \lesssim_p C_R\,
 \|f_M\|_\infty^{1-1/p_1}\|f_M\|_1^{1/p_1}
 \|g_M\|_\infty^{1-1/p_2}\|g_M\|_1^{1/p_2}
 \lesssim_p C_R M^{2-1/p}.
\]
Hence $C_R\gtrsim_p M^{1/p-1}$. Since $M\asymp R^{1/2}$,
this proves (b); the full weak and strong norms dominate the
restricted weak-type constant. Taking $E=F=\TTT^n$ treats
the remaining bounded range of $R$.

\end{proof}

\section{\texorpdfstring{Counterexamples and quantitative lower bounds}{Counterexamples and quantitative lower bounds}}
\label{sec:ball}

In this section we prove the remaining cases of Theorem~\ref{th:ball}
and the remaining cases of (b) and (c) of Theorem~\ref{th:weak}.
In the strip constructions and convex-domain result we assume $n\ge2$;
the quantitative results below specify their own dimensional ranges. The
Fourier transform is taken on $\R^n$, and $\mathcal B_R$ denotes the
bilinear multiplier operator with symbol
$\chi_{\{|\xi|^2+|\eta|^2<R^2\}}$, as in Section~\ref{sec:transfer-torus}.
The modulations $\mathcal M^a$, the directional Riesz projections $P_u$ and
the directional Hilbert transforms $H_u$ are those of
Section~\ref{sec:endpoints}, and we use the tangent limit of
Lemma~\ref{lem:tangent}.

We use the same family of strips in two ways: first as disjoint supports of the functions $f_b$, with the corresponding projections large on overlapping strips, and then with the roles of the strips reversed. The first construction suffices for the ball when $p\ge1$
and $(p_1,p_2)\ne(2,2)$, and also for quantitative approximations.
The second strengthens the convex-domain conclusion when $p_1<2$.
Neither construction requires a vector-valued duality argument.

\subsection{A planar family of strips}
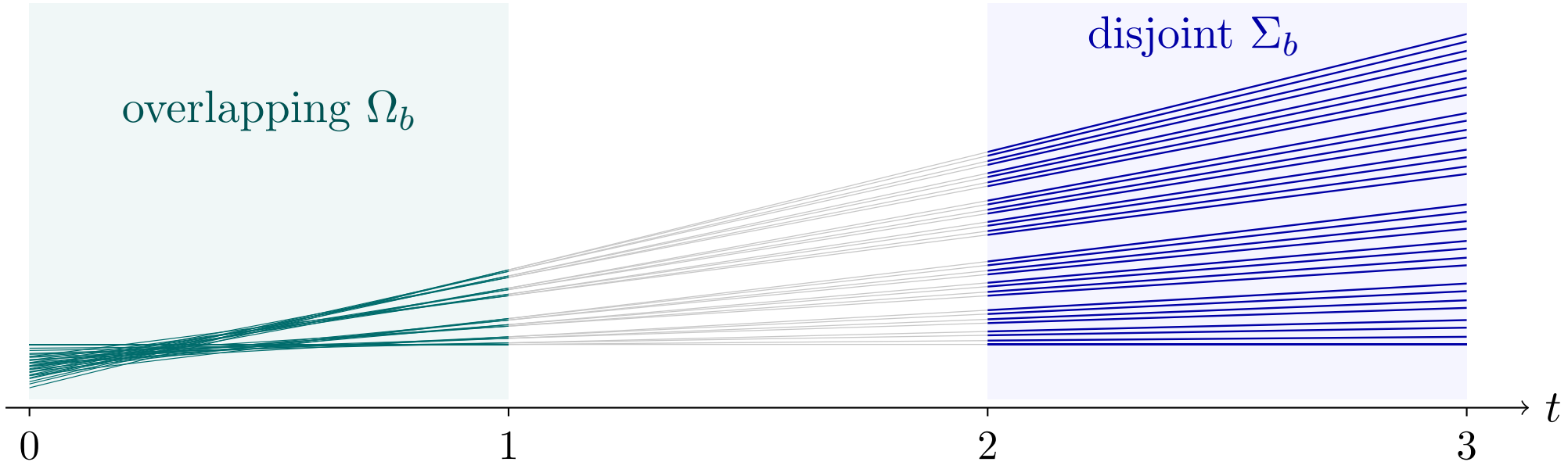
\begin{figure}[t]
\centering
\begin{tikzpicture}[x=4.05cm,y=1.03cm]
\fill[teal!6] (0,-.45) rectangle (1,2.8);
\fill[blue!4] (2,-.45) rectangle (3,2.8);
\foreach \j in {0,...,31}{
 \pgfmathsetmacro{\sslope}{\j/32}
 \pgfmathsetmacro{\bb}{-(mod(floor(\j/16),2)/2+2*mod(floor(\j/8),2)/4+3*mod(floor(\j/4),2)/8+4*mod(floor(\j/2),2)/16+5*mod(\j,2)/32)/5}
 \draw[black!22,line width=.24pt] (1,{\sslope+\bb})--(2,{2*\sslope+\bb});
 \fill[teal!85!black] (0,{\bb-.00390625})--(1,{\sslope+\bb-.00390625})--(1,{\sslope+\bb+.00390625})--(0,{\bb+.00390625})--cycle;
 \fill[blue!65!black] (2,{2*\sslope+\bb-.0078125})--(3,{3*\sslope+\bb-.0078125})--(3,{3*\sslope+\bb+.0078125})--(2,{2*\sslope+\bb+.0078125})--cycle;
}
\draw[->] (-.05,-.52)--(3.13,-.52) node[right] {$t$};
\foreach \z in {0,1,2,3}{\draw (\z,-.52)--(\z,-.59) node[below,font=\small] {$\z$};}
\node[teal!65!black] at (.5,1.92) {overlapping $\Omega_b$};
\node[blue!65!black] at (2.43,2.53) {disjoint $\Sigma_b$};
\end{tikzpicture}

\caption{The $32$ strips for $k=5$. The grey segments indicate the
directions $u_b$ of the projections.}
\label{fig:strips}
\end{figure}

Fix an integer $k\ge2$, set $r=2^{-k-2}$, and index a family of
strips by $b=(b_1,\dots,b_k)\in\{0,1\}^k$. Let
\[
 s_b=\sum_{i=1}^k b_i2^{-i},\qquad
 \ell_b(t)=\sum_{i=1}^k b_i2^{-i}\Big(t-\frac ik\Big),\qquad
 u_b=\frac{(1,s_b)}{\sqrt{1+s_b^2}} .
\]
Thus $\ell_b$ is an affine function of slope $s_b$, the slopes
$\{s_b\}$ are exactly the numbers $j2^{-k}$, $0\le j<2^k$, and $u_b$ is the unit
vector in the direction of the line $y=\ell_b(t)$. In the $(t,y)$ plane we
consider the regions
\[
 \Sigma_b=\{(t,y):\,2<t<3,\ |y-\ell_b(t)|<r\},\qquad
 \Omega_b=\{(t,y):\,0<t<1,\ |y-\ell_b(t)|<r/2\}.
\]
This is a variant of the classical construction of Besicovitch type sets
used by Fefferman: the strips are disjoint for $2<t<3$, while for
$0<t<1$ they have large overlaps; see Figure~\ref{fig:strips}.

\begin{lemma}\label{lem:geom}
The sets $\Sigma_b$ are pairwise disjoint. Let
$\Omega=\bigcup_{b\in\{0,1\}^k}\Omega_b$ and $\mu=\sum_{b\in\{0,1\}^k}\chi_{\Omega_b}$. Then
\[
 |\Omega|\lesssim k^{-1},\qquad \int_{\R^2}\mu\,dt\,dy=\frac14,\qquad
 \int_{\R^2}\mu^2\,dt\,dy\lesssim k .
\]
Consequently there is an absolute constant $c>0$ such that
$|\{\mu\ge ck\}|\gtrsim k^{-1}$. The estimate for $|\Omega|$ remains true,
with a different constant, if the width of the strips $\Omega_b$ is
multiplied by a fixed factor.
\end{lemma}

\begin{proof}
Let $b\ne b'$ and let $i$ be the first index with $b_i\ne b_i'$. For
$2<t<3$ we have $t-j/k\ge1$ for all $j\le k$, and $t-j/k\le t-i/k$ for
$j>i$. Hence
\[
 |\ell_b(t)-\ell_{b'}(t)|\ge2^{-i}\Big(t-\frac ik\Big)-\sum_{j=i+1}^k
 2^{-j}\Big(t-\frac jk\Big)
 \ge\Big(t-\frac ik\Big)\Big(2^{-i}-\sum_{j=i+1}^k 2^{-j}\Big)
 \ge2^{-k}>2r ,
\]
which proves that the $\Sigma_b$ are disjoint.

Now let $0<t<1$ and $a=\lfloor kt\rfloor$. For $i\le a$ the numbers
$t-i/k$ are nonnegative, and for $i>a$ we have $|t-i/k|\le(i-a)/k$. Once
the first $a$ digits of $b$ are fixed, the remaining part of $\ell_b(t)$
satisfies
\[
 \Big|\sum_{a<i\le k}b_i2^{-i}\Big(t-\frac ik\Big)\Big|
 \le\sum_{a<i\le k}2^{-i}\,\frac{i-a}k\le\frac{2^{-a}}k\sum_{j=1}^{\infty}j2^{-j}
 =\frac{2^{1-a}}k .
\]
Since there are $2^a$ choices of the first $a$ digits, the vertical slice
of $\Omega$ at $t$ is contained in $2^a$ intervals of length at most
$2^{2-a}/k+r$, and so it has length at most $4/k+2^ar$. Integrating in
$t$,
\[
 |\Omega|\le\frac4k+\frac1k\sum_{a=0}^{k-1}2^ar\le\frac4k+\frac{2^kr}k
 =\frac{17}{4k} .
\]
The same argument applies when the width is multiplied by a fixed
factor.

Each $\Omega_b$ has area $r$, so $\int_{\R^2}\mu\,dt\,dy=2^kr=1/4$. For $b\ne b'$, the
difference $\ell_b-\ell_{b'}$ is affine with slope $s_b-s_{b'}$, and the
vertical slices of $\Omega_b$ and $\Omega_{b'}$ at $t$ meet only if
$|\ell_b(t)-\ell_{b'}(t)|<r$; this happens for $t$ in a set of measure at
most $2r/|s_b-s_{b'}|$, and the intersection of the slices has length at
most $r$. Hence $|\Omega_b\cap\Omega_{b'}|\le2r^2/|s_b-s_{b'}|$. Since
the slopes are the numbers $j2^{-k}$, $0\le j<2^k$, we obtain
\begin{align*}
 \int_{\R^2}\mu^2\,dt\,dy
 &=\int_{\R^2}\mu\,dt\,dy+\sum_{\substack{b,b'\in\{0,1\}^k\\b\ne b'}}|\Omega_b\cap\Omega_{b'}|\\
 &\le\frac14+2r^2\sum_{\substack{j,j'\in\Z\\0\le j,j'<2^k\\j\ne j'}}\frac{2^k}{|j-j'|}
 \le\frac14+4\cdot2^{2k}r^2\sum_{d=1}^{2^k-1}\frac1d\lesssim k .
\end{align*}
Finally, choose $c>0$ so small that $ck|\Omega|\le1/8$. Then
$\int_{\{(t,y)\in\Omega:\mu(t,y)<ck\}}\mu\,dt\,dy\le ck|\Omega|\le1/8$, so
$\int_{\{(t,y)\in\Omega:\mu(t,y)\ge ck\}}\mu\,dt\,dy\ge1/8$, and the Cauchy--Schwarz inequality gives
$1/64\le|\{\mu\ge ck\}|\int_{\R^2}\mu^2\,dt\,dy$, which proves the claimed lower bound for the measure of the level set.
\end{proof}

\subsection{Smooth functions on the strips}
Choose nonnegative smooth functions $\psi_1$ and $\psi_2$ on $\R$, bounded
by one, such that $\psi_1$ is not identically zero and is supported in
$(2,3)$, while $\psi_2$ is supported in $(-1,1)$ and equals one on
$[-1/2,1/2]$. For $b\in\{0,1\}^k$ let
\[
 f_b(t,y)=\psi_1(t)\,\psi_2\Big(\frac{y-\ell_b(t)}r\Big).
\]
Then $f_b$ is supported in $\Sigma_b$ and $0\le f_b\le1$.

\begin{lemma}\label{lem:lower}
Let $c_\psi=\frac1{6\pi}\int_2^3\psi_1(v)\,dv>0$. Then
$|P_{u_b}(f_b)|\ge c_\psi$ on $\Omega_b$ for every $b$.
\end{lemma}

\begin{proof}
Lines in the direction $u_b$ are the lines $y-\ell_b(t)=\text{const}$,
since $\ell_b$ has slope $s_b$. Hence, in the coordinates
$(t,y-\ell_b(t))$, the operators $P_{u_b}$ and $H_{u_b}$ act in the first
variable alone. Let $(t,y)\in\Omega_b$. Then $\psi_1(t)=0$, so
$P_{u_b}(f_b)(t,y)=-\frac i2H_{u_b}(f_b)(t,y)$, and the second factor of
$f_b$ equals one on the line through $(t,y)$ in the direction $u_b$,
since $|y-\ell_b(t)|<r/2$. Substituting $v=t-s/\sqrt{1+s_b^2}$ in the
definition of $H_{u_b}$, we obtain
\[
 |P_{u_b}(f_b)(t,y)|=\frac1{2\pi}\Big|\int_2^3\frac{\psi_1(v)}{t-v}\,dv\Big|
 =\frac1{2\pi}\int_2^3\frac{\psi_1(v)}{v-t}\,dv\ge c_\psi,
\]
since $1<v-t<3$ for $0<t<1<2<v<3$.
\end{proof}

\subsection{Counterexamples from disjoint strips}
Let $\rho_a$ denote a nonnegative smooth mollifier of integral one
supported in the ball of radius $a$, obtained by rescaling a fixed mollifier, and let
\[
 g=\chi_{\Omega+B(0,r)}*\rho_{r/2}.
\]
Then $0\le g\le1$, $g=1$ on $\Omega$, and $\supp g\subseteq
\overline{\Omega+B(0,3r/2)}\subseteq\Omega+B(0,2r)$. We claim that
$|\supp g|\lesssim1/k$. Indeed, a point within distance $2r$ of
$\Omega_b$ with first coordinate in $(0,1)$ lies within vertical distance
$r/2+2r+2rs_b\le5r$ of the graph of $\ell_b$, since $0\le s_b<1$; by the
last assertion of Lemma~\ref{lem:geom} these points form a set of measure
$O(1/k)$. The points of $\Omega+B(0,2r)$ with first coordinate outside
$(0,1)$ lie in a set of the form
$(-2r,0]\times J\cup[1,1+2r)\times J$ with $|J|=O(1)$, which has measure
$O(r)=O(2^{-k})$.

If $n>2$, we write $x=(t,y,z)$ with $z\in\R^{n-2}$, append $n-2$ zeros
to each $u_b$, and multiply $f_b$ and $g$ by a fixed smooth function of
$z$, with values in $[0,1]$, equal to one on the unit cube $[0,1]^{n-2}$
and supported in its double. The projections $P_{u_b}$ act only in the
variables $(t,y)$, so all the preceding estimates persist with
dimensional constants; in particular the supports of the functions
$f_b$ remain pairwise disjoint, and their union has measure at most
$2^{n-2}\sum_{b\in\{0,1\}^k}|\Sigma_b|\le2^{n-2}$. Let $V=\{\mu\ge ck\}$ if $n=2$, and
$V=\{\mu\ge ck\}\times[0,1]^{n-2}$ if $n>2$. By Lemma~\ref{lem:geom},
$|V|\gtrsim1/k$.

\begin{lemma}[Disjoint strips]\label{lem:forward}
Let $T$ be a bilinear multiplier with bounded integrable symbol.
Suppose there are frequencies $d_b,e\in\R^n$, with $e$ independent of $b$,
such that
\begin{equation}\label{eq:lowerR}
 |T(\mathcal M^{d_b}(f_b),\mathcal M^e(g))|\ge c_\psi/2
 \quad\text{on }\Omega_b\ (\text{times }[0,1]^{n-2})
\end{equation}
for every $b$. Then for a choice of signs, $F=\sum_{b\in\{0,1\}^k}\eps_b\mathcal M^{d_b}(f_b)$
and $G=\mathcal M^e(g)$ satisfy $|F|,|G|\le1$ and
\begin{equation}\label{eq:ratio}
 \frac{\|T(F,G)\|_{L^{p,\infty}}}
 {|\supp F|^{1/p_1}|\supp G|^{1/p_2}}
 \gtrsim k^{1/2-1/p_1}
 \qquad(1/p=1/p_1+1/p_2).
\end{equation}
\end{lemma}

\begin{proof}
Let $(\eps_b)$ be independent random signs. Since the $f_b$ have disjoint
supports, $|F|\le1$ and $|\supp F|\lesssim1$ for every choice of signs,
while $|G|\le1$ and $|\supp G|\lesssim1/k$.
For $x\in V$, let $X_b=T(\mathcal M^{d_b}(f_b),G)(x)$. Then
\[
 \mathbb E\,|T(F,G)(x)|^2=\sum_{b\in\{0,1\}^k}|X_b|^2\ge (c_\psi^2/4)ck=:c_1k .
\]
For complex $X_b$, expansion of the fourth moment gives
$\mathbb E|\sum_{b\in\{0,1\}^k}\eps_b X_b|^4\le3(\sum_{b\in\{0,1\}^k}|X_b|^2)^2$.
The Paley--Zygmund inequality with parameter $1/2$ therefore gives,
whenever $\sum_{b\in\{0,1\}^k}|X_b|^2>0$,
\begin{equation}\label{eq:rad}
 \mathbb P\Big(\Big|\sum_{b\in\{0,1\}^k}\eps_b X_b\Big|^2
   \ge\tfrac12\sum_{b\in\{0,1\}^k}|X_b|^2\Big)\ge\tfrac1{12}.
\end{equation}
By integration over $V$, some choice of signs gives
\begin{equation}\label{eq:level}
 |\{x\in V:|T(F,G)(x)|\ge(c_1k/2)^{1/2}\}|\ge |V|/12\gtrsim k^{-1}.
\end{equation}
By \eqref{eq:level}, the quotient in \eqref{eq:ratio} is bounded below by a constant times
$\sqrt{k}\,k^{-1/p}\,k^{1/p_2}=k^{1/2-1/p_1}$.
The reasoning includes $p=\infty$.
\end{proof}

For the ball take $T=\mathcal B_R$, $d_b=Ru_b$, and $e=0$.
By Lemmas~\ref{lem:tangent} and~\ref{lem:lower}, for each fixed $k$ a
sufficiently large $R$ makes \eqref{eq:lowerR} hold.
It follows from \eqref{eq:ratio}, dilation invariance and
\eqref{eq:restricted-support} (and $|F|,|G|\le1$ for weak type)
that $\mathcal B$ fails both weak and restricted weak type when $p_1>2$. By symmetry the same is true
when $p_2>2$. In particular, if $p\ge1$ and $(p_1,p_2)\ne(2,2)$,
then $\max(p_1,p_2)>2$. The endpoint
arguments of Section~\ref{sec:endpoints} give strong-type failure also
at $(2,2,1)$. This completes the proof of Theorems~\ref{th:ball}
and~\ref{th:weak}; the torus assertions follow from
Proposition~\ref{prop:transference}(iii).

\subsection{Counterexamples from overlapping strips}
To treat $p_1<2$ without interchanging $f$ and $g$, reverse the
strip construction. Choose a nonzero smooth function $0\le\phi\le1$
supported in $(0,1)$ and use $\psi_2$ as above. Set
\[
 h_b(t,y)=\phi(t)\,\psi_2\Big(\frac{y-\ell_b(t)}r\Big),\qquad
 \Sigma_b'=\{(t,y):2<t<3,\ |y-\ell_b(t)|<r/2\}.
\]
The union of the supports of $h_b$ has measure $O(1/k)$ by
Lemma~\ref{lem:geom}, whereas $\sum_{b\in\{0,1\}^k}\|h_b\|_2^2\lesssim 2^kr\lesssim1$.
The sets $\Sigma_b'$ are disjoint and their union has measure $1/4$.
On each $\Sigma_b'$, the computation of Lemma~\ref{lem:lower}, with
integration over $(0,1)$, yields
\[
 |P_{u_b}(h_b)(t,y)|=\frac1{2\pi}\int_0^1
        \frac{\phi(v)}{t-v}\,dv\ge
        \frac1{6\pi}\int_0^1\phi(v)\,dv=:c_\phi>0.
\]
Choose a nonnegative fixed smooth compactly supported function $g_0$,
bounded by one and equal to one on the union of the $\Sigma_b'$
for every $k$; these sets are contained in one bounded rectangle.
For $n>2$ extend $h_b,g_0$ by fixed transverse cutoffs as before,
with $g_0=1$ on the product of this rectangle with the unit transverse
cube. In this case use $\Sigma_b'\times[0,1]^{n-2}$ as the regions on which the projections are large.
All the displayed measure and norm estimates persist.

\begin{lemma}[Overlapping strips]\label{lem:reverse}
Let $T$ be a bilinear multiplier with bounded integrable symbol.
Suppose there are frequencies $d_b,e\in\R^n$, with $e$ independent of $b$,
such that $|T(\mathcal M^{d_b}(h_b),\mathcal M^e(g_0))|\ge c_\phi/2$
on the corresponding strip $\Sigma_b'$ (times $[0,1]^{n-2}$).
Then some choice of signs gives
$F=\sum_{b\in\{0,1\}^k}\eps_b\mathcal M^{d_b}(h_b)$ and $G=\mathcal M^e(g_0)$ satisfying
\begin{equation}\label{eq:reverse}
 |\supp F|\lesssim k^{-1},\qquad
 \|F\|_2\lesssim1,\qquad
 \|T(F,G)\|_{L^{p,\infty}}\gtrsim_p 1.
\end{equation}
In particular for $p_1<2$, the restricted weak-type constant of $T$
is $\gtrsim k^{1/p_1-1/2}$.
\end{lemma}

\begin{proof}
With random signs, $\mathbb E\|F\|_2^2=\sum_{b\in\{0,1\}^k}\|h_b\|_2^2\le C_0$.
Let $V'$ be the union of the disjoint strips. By the hypothesis,
for each $x\in V'$ the sum of squares of the corresponding multiplier values is at least
$c_\phi^2/4$. By \eqref{eq:rad}, the random measure
\[
 Y=|\{x\in V': |T(F,G)(x)|\ge c_\phi/(2\sqrt2)\}|
\]
has expectation at least $|V'|/12$. By Markov's inequality
$\mathbb P(\|F\|_2^2>24C_0)\le1/24$. Since $Y\le|V'|$,
the expectation of $Y$ on the event $\|F\|_2^2\le24C_0$
is at least $|V'|/24$. There is therefore a choice of signs on that
event with $Y\ge|V'|/24$. This proves \eqref{eq:reverse}.
If $C$ is a restricted weak-type constant, \eqref{eq:restricted-L2}
gives $1\lesssim C k^{1/2-1/p_1}$, as asserted. Notice that
$\|F\|_{p_1}\le|\supp F|^{1/p_1-1/2}\|F\|_2
\lesssim k^{1/2-1/p_1}$ as well.
\end{proof}

\subsection{\texorpdfstring{Domains with families of axial tangent half-spaces}{Domains with families of axial tangent half-spaces}}
The general tangent principle in Lemma~\ref{lem:tangent} allows us
to extend the negative results to domains which need not be convex.

\begin{theorem}\label{th:convex}
Let $n\ge2$ and $1\le p_1,p_2\le\infty$
with $1/p=1/p_1+1/p_2$. Let $\Omega\subset\R^n\times\R^n$ be a nonempty
open set of finite measure,
and suppose there is a fixed point $b_0\in\R^n$ such that the
closure of the set of directions $u\in S^{n-1}$ for which there exists
$(a_u,b_0)\in\partial\Omega$ where the boundary is $C^1$ and the
outward unit normal is $(u,0)$ contains a nontrivial open arc
$\mathcal U$ of a great circle.
Then $T_\Omega$ fails to be of restricted weak type if $p_1\ne2$.

In particular, this hypothesis holds when $\Omega$ is bounded and convex,
has $C^1$ boundary and is invariant under $(\xi,\eta)\mapsto(\xi,-\eta)$.
If in addition such a convex domain is invariant under
$(\xi,\eta)\mapsto(-\xi,\eta)$, then $T_\Omega$ fails to be of
restricted weak type for every pair $(p_1,p_2)\ne(2,2)$ and of strong
type for every pair $(p_1,p_2)$, including $(2,2)$.
More generally the same conclusions hold for any bounded open
$C^1$ domain satisfying the arc hypotheses in both frequency variables (with
possibly different great circles and fixed frequencies).
\end{theorem}

Examples of the convex domains in the theorem are the ellipsoids
$\{|A\xi|^2+|B\eta|^2<1\}$ with invertible matrices $A,B$, and
$\{\sum_{i=1}^{n}|\xi_i|^s+\sum_{i=1}^{n}|\eta_i|^s<1\}$ with $1<s<\infty$.

\begin{proof}
Choose orthonormal coordinates in the plane of the great circle
so that $\mathcal U$ contains all the directions of $(1,\alpha+\varepsilon s)$,
$0\le s\le1$, with fixed $\alpha\in\R$ and $\varepsilon>0$.
The invertible spatial map $A(t,y,z)=(t,\alpha t+\varepsilon y,z)$,
with the transverse coordinates omitted if $n=2$, sends all the
strip directions $u_b$ into $\mathcal U$ after normalization.
For any unit $u$ and $f_A=f\circ A^{-1}$,
\[
 P_{Au/|Au|}(f_A)(Ax)=P_u(f)(x),
\]
as is seen by changing variables in the Fourier transform. Thus
we may use the images under $A$ of the strips and test functions
in Lemmas~\ref{lem:geom}--\ref{lem:reverse}. Their measures acquire
the common factor $|\det A|$, and $L^s$ norms acquire
$|\det A|^{1/s}$; in the norm ratios these factors cancel by
$1/p=1/p_1+1/p_2$. The strip projection lower bounds are unchanged.

For every fixed Schwartz function $f$, the map $u\mapsto P_u(f)$
is continuous in the uniform norm: the integral of the difference
of the two half-space symbols times $|\widehat f|$ tends to zero
by dominated convergence. For each fixed $k$ choose an available
direction $v_b$ arbitrarily close to each of the finitely many
transformed strip directions $u$ in $\mathcal U$. The projection
lower bounds persist, with an error less than $c_\psi/4$ in the
forward construction and $c_\phi/4$ in the reversed one.
For each such $v_b$, Lemma~\ref{lem:tangent} gives
\[
 \mathcal M^{-R(a_{v_b}+b_0)}
 (T_{R\Omega}(\mathcal M^{Ra_{v_b}}(f),\mathcal M^{Rb_0}(g)))
 \longrightarrow P_{v_b}(f)\,g
\]
uniformly on $\R^n$. Figure~\ref{fig:tangent-limit} illustrates the convergence of the translated dilates $R(\Omega-z)$ underlying this limit, with $z=(a_{v_b},b_0)$.

\begin{figure}[htbp]
\centering
\begin{tikzpicture}[x=1.03cm,y=1.03cm,font=\small]
 \foreach \r/\shift in {2/0,6/3.65,20/7.3}{
   \begin{scope}[xshift=\shift cm]
     \fill[blue!10] (-2.35,-1.48)--plot[domain=-1.48:1.48,samples=85]
       ({-\r+sqrt(\r*\r-\x*\x)},\x)--(-2.35,1.48)--cycle;
     \draw[black!55] (-2.35,-1.48) rectangle (0.75,1.48);
     \draw[dashed,red!70!black] (0,-1.48)--(0,1.48);
     \draw[thick,blue!65!black] plot[domain=-1.48:1.48,samples=85]
       ({-\r+sqrt(\r*\r-\x*\x)},\x);
     \draw[->] (-2.35,0)--(0.88,0) node[right,inner sep=1pt] {$s$};
     \fill (0,0) circle (1.25pt);
     \node[above right,inner sep=1pt] at (0,0) {$0$};
     \node[anchor=south] at (-0.8,1.58) {$R=\r$};
     \node at (-1.55,0.64) {$R(\Omega-z)$};
   \end{scope}
 }
 \begin{scope}[xshift=10.95cm]
   \fill[blue!10] (-2.35,-1.48) rectangle (0,1.48);
   \draw[black!55] (-2.35,-1.48) rectangle (0.75,1.48);
   \draw[thick,red!70!black] (0,-1.48)--(0,1.48);
   \draw[->] (-2.35,0)--(0.88,0) node[right,inner sep=1pt] {$s$};
   \fill (0,0) circle (1.25pt);
   \node[above right,inner sep=1pt] at (0,0) {$0$};
   \node[anchor=south] at (-0.8,1.58) {$R\to\infty$};
   \node at (-1.2,0.64) {$s<0$};
 \end{scope}
\end{tikzpicture}
\caption{The domains $R(\Omega-z)=R\Omega-Rz$ in a fixed window in a
two-dimensional normal section, illustrated for the unit ball with
$z$ on its boundary. The horizontal coordinate $s=(v,w)\cdot(\xi,\eta)$
is measured in the direction of the outward normal $(v,w)$; the vertical
coordinate is tangential. The curved boundary through the origin approaches
the dashed tangent line $s=0$. For a general $C^1$ boundary the domains
need not be nested, but their characteristic functions converge at every
point off the tangent hyperplane to $\chi_{\{s<0\}}$.}
\label{fig:tangent-limit}
\end{figure}
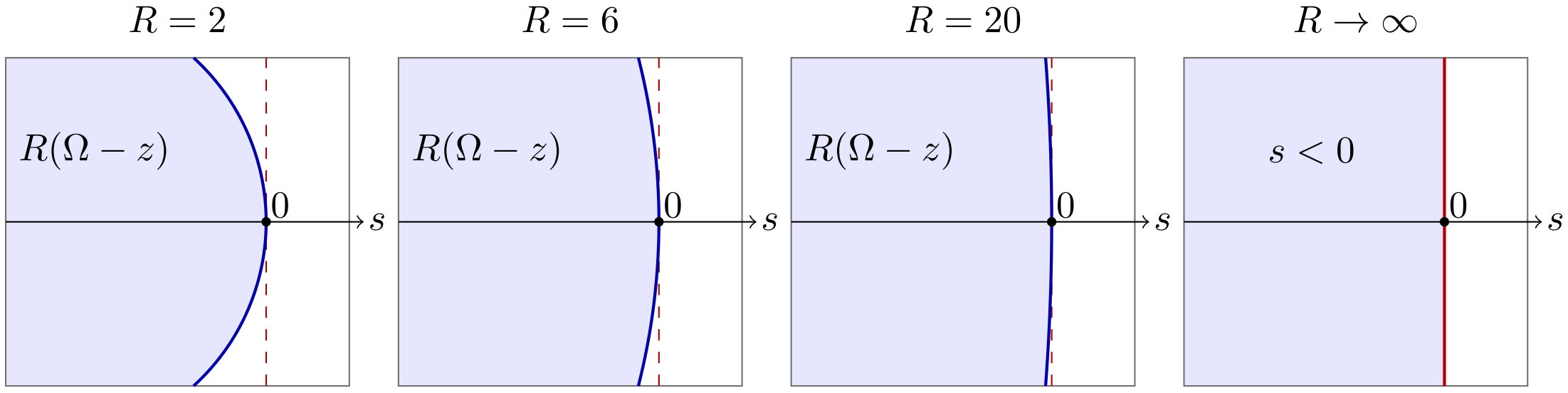

Choose $R$ sufficiently large that the
remaining errors are less than $c_\psi/4$ or $c_\phi/4$ respectively,
simultaneously for all the finitely many directions. Since
$|\Omega|<\infty$, the symbols of $T_{R\Omega}$ are bounded and
integrable, as required for the restricted weak-type argument.
Thus the argument of Lemma~\ref{lem:forward} applies when $p_1>2$,
and that of Lemma~\ref{lem:reverse} when $p_1<2$, using the transformed
test functions and the same modulation by $Rb_0$ of the second function.
Dilation preserves the restricted weak-type constant. This
contradicts the assumed bound as $k\to\infty$ in either case.

For the convex case, maximize $(\xi,\eta)\mapsto u\cdot\xi$ over
$\overline\Omega$. If $(a_u,\eta_u)$ is a maximizer, reflection
in the second variable and convexity imply that $(a_u,0)$ is a
maximizer as well. It lies on the boundary with outward normal
$(u,0)$, by the supporting hyperplane property and the $C^1$
hypothesis. Hence the required condition holds for every direction,
with $b_0=0$. The other reflection gives the analogous statement
for normals of the form $(0,u)$; in the general case its arc hypothesis
suffices instead. Apply the first assertion to the transposed domain
$\{(\eta,\xi):(\xi,\eta)\in\Omega\}$. Since its operator applied to
$(g,f)$ equals $T_\Omega(f,g)$, we obtain restricted weak-type failure
whenever $p_2\ne2$.

At $(2,2)$, maximize $u\cdot(\xi+\eta)$ for any unit $u$ over
$\overline\Omega$. A maximum lies on the boundary, and its
outward normal is $(u,u)/\sqrt2$: the derivative in every tangent
direction vanishes, and the whole domain is in the corresponding
supporting half-space. This argument needs the $C^1$ boundary
but not convexity. The resulting tangent multiplier is $P_u(fg)$.
The fixed diagonal example in Section~\ref{sec:endpoints} rules out
the strong estimate at $p=1$ by dilation, modulation and Fatou's
lemma.
\end{proof}

In fact, for any nonempty bounded open set with $C^1$ boundary
(no convexity or reflection is required), maximizing
$u\cdot(\xi+\eta)$, $u\cdot\xi$, or $u\cdot\eta$ gives tangent
multipliers $P_u(fg)$, $P_u(f)\,g$, or $f\,P_u(g)$, respectively,
after modulating $f$ and $g$. By the examples of
Section~\ref{sec:endpoints} and \eqref{eq:restricted-support}, the
diagonal example rules out strong type for $p\le1$ and restricted
weak type for $p<1$, and the axial examples rule out restricted
weak type when at least one of $p_1,p_2$ is infinite. These endpoint
conclusions are valid also for $n=1$.

\subsection{Quantitative failure for approximations of the ball}
Write $Q(\xi,\eta)=|\xi|^2+|\eta|^2$, so that the ball has symbol $\chi_{\{Q<1\}}$.
In the linear theory one can approximate the characteristic function
of the disc by smooth radial cutoffs with a fixed transition profile
at width $\tau$. C\'ordoba's estimates for annular multipliers~\cite{Co}
give an upper bound for their $L^4(\R^2)$ operator norms by a power of
$\log(1/\tau)$. The next theorem gives a lower bound of this type in the
bilinear setting, for every symbol that coincides with the
characteristic function of the ball outside a neighborhood of the sphere of thickness comparable to $\tau$. In dimensions $n\ge2$, in the open Banach triangle
we do not know a matching upper bound for suitable smooth
approximations or whether the exponent in \eqref{eq:rate} is sharp.
In dimension one the situation is different: if $m_\tau$ is a smooth
nonincreasing radial profile on $[0,\infty)$, equal to one near zero
and zero beyond the transition, then
\[
 m_\tau(Q)=\int_0^\infty \chi_{\{Q<s\}}(-m_\tau'(s))\,ds .
\]
The positive bound in Theorem~\ref{th:main}, dilation invariance
and Minkowski's inequality give a uniform bound in the open
Banach triangle, since $\int_0^\infty -m_\tau'(s)\,ds=1$. The theorem also applies outside that triangle;
additional bounds for $p\le1$ are given in
Theorem~\ref{th:rateendpoint}. Positive results for the smoother bilinear Bochner--Riesz
multipliers can be found in \cite{BGSY,JLV,LW,JS}.

For a bounded integrable symbol $m$ denote its restricted
weak-type constant by
\[
 \mathcal R_{p_1,p_2}(m)=
 \sup_{0<|E|,|F|<\infty}
 \frac{\|T_m(\chi_E,\chi_F)\|_{L^{p,\infty}}}
 {|E|^{1/p_1}|F|^{1/p_2}} .
\]
By \eqref{eq:restricted-support}, for any nonzero bounded smooth
functions $f,g$ of finite support measure we have
\[
 \mathcal R_{p_1,p_2}(m)\gtrsim_p
 \frac{\|T_m(f,g)\|_{L^{p,\infty}}}
 {\|f\|_\infty\,\|g\|_\infty\,|\supp f|^{1/p_1}|\supp g|^{1/p_2}} .
\]

\begin{theorem}\label{th:rate}
Let $n\ge1$, $1\le p_1,p_2\le\infty$, and $1/p=1/p_1+1/p_2$.
Let $M_0\ge1$, $0<\tau<1/2$, and let $a_\tau$ be a measurable function
on $\R^{2n}$ with $|a_\tau|\le M_0$ and
$a_\tau=\chi_{\{Q<1\}}$ wherever $|1-Q|>M_0\tau$.
For all sufficiently small $\tau$ the following conclusions hold.
\begin{enumerate}
\item[(a)] If $n\ge2$, then
\begin{equation}\label{eq:rate}
 \mathcal R_{p_1,p_2}(a_\tau)
 \gtrsim\big(\log(1/\tau)\big)^{\max(|1/2-1/p_1|, |1/2-1/p_2|)}.
\end{equation}
\item[(b)] In every dimension $n\ge1$,
\begin{equation}\label{eq:rateinfty}
 \mathcal R_{\infty,p_2}(a_\tau)\gtrsim\log(1/\tau),
 \qquad 1\le p_2\le\infty ,
\end{equation}
and the analogous estimate holds when the second exponent is infinite.
\end{enumerate}
The implicit constants depend only on $n,p_1,p_2,M_0$.
The same lower bounds hold for the full weak-type operator norms,
even when $f,g\in C_c^\infty(\R^n)$.
\end{theorem}

\emph{Quantitative tangent estimate.}
We give a common estimate for this theorem and the next one.
For $0<r\le1$ put
\[
 D_r(f)=\max_{|\alpha|\le n+3}r^{|\alpha|}\|\partial^\alpha f\|_1,
 \qquad R=\tau^{-1/2}.
\]
For any unit vector $z=(a,b)\in\R^{2n}$, set
$m_{R,z}(\xi,\eta)=a_\tau(z+(\xi,\eta)/R)$ and
$H_z=\{(\xi,\eta):a\cdot\xi+b\cdot\eta<0\}$.
For Schwartz functions $f,g$,
\begin{equation}\label{eq:quant-tangent}
 \|T_{m_{R,z}}(f,g)-T_{H_z}(f,g)\|_\infty
 \lesssim_{n,M_0}\frac{D_r(f)D_r(g)}{Rr^{2n+1}} .
\end{equation}
Indeed, writing $w=(\xi,\eta)$, we have
$R^2(Q(z+w/R)-1)=2Rz\cdot w+|w|^2$.
The symbol difference, bounded by $M_0+1$, vanishes outside the slab
\[
 |z\cdot w|\le\frac{|w|^2+M_0}{2R},
\]
since outside it the sign of $Q(z+w/R)-1$ agrees with that of
$z\cdot w$ and $|Q(z+w/R)-1|>M_0\tau$.
Integration by parts gives the separate bounds
\[
 |\widehat f(\xi)|\lesssim_n D_r(f)(1+r|\xi|)^{-n-3},
 \qquad
 |\widehat g(\eta)|\lesssim_n D_r(g)(1+r|\eta|)^{-n-3}.
\]
Rescale the frequency variables by $X=r\xi$ and $Y=r\eta$.
The region where the symbols can differ is now contained in
\[
 |a\cdot X+b\cdot Y|\le
 \frac{|X|^2+|Y|^2+M_0r^2}{2Rr}.
\]
By interchanging the two frequency variables if necessary, assume
$|a|\ge1/\sqrt2$. On the region
$2^i\le1+|X|<2^{i+1}$, $2^j\le1+|Y|<2^{j+1}$,
its measure in the $(X,Y)$ variables is at most
\[
 \frac{C_{n,M_0}}{Rr}\,2^{(n-1)i+nj}(2^{2i}+2^{2j}),
\]
by integrating first in the direction of $a$ (using $r\le1$).
The preceding Fourier decay bounds and the Jacobian $r^{-2n}$
therefore give the error bound
\[
 \frac{C_{n,M_0}D_r(f)D_r(g)}{Rr^{2n+1}}
 \sum_{(i,j)\in\mathbb N_0^2}2^{-4i-3j}(2^{2i}+2^{2j}).
\]
Both series converge, including when $n=1$. This proves
\eqref{eq:quant-tangent} uniformly in the direction $z$ with just
$n+3$ derivatives.

\begin{proof}[Proof of Theorem~\ref{th:rate}]
Write $T_R$ for the multiplier with symbol $a_\tau(\xi/R,\eta/R)$.
It has the same weak- and restricted weak-type constants as $T_{a_\tau}$.

For (a), suppose $p_1\ge2$. Use the functions $f_b,g$ of Lemma~\ref{lem:forward}, with the $f_b$ supported on disjoint strips. For $r=2^{-k-2}$, their defining formulas give
$D_r(f_b)\lesssim_n r$ and $D_r(g)\lesssim_n k^{-1}$.
The first follows by differentiating the two fixed cutoffs at the
indicated scales, from $|s_b|\le1$ and the support measure $O(r)$.
For the second, the set $\Omega+B(0,r)$ in the convolution defining $g$ has measure
$O(k^{-1})$ and the $L^1$ norms of the derivatives of the mollifier
of order $j$ are $O(r^{-j})$. Fixed transverse cutoffs preserve these
bounds. Apply \eqref{eq:quant-tangent} with $z=(u_b,0)$.
The function $\mathcal M^{-Ru_b}(T_R(\mathcal M^{Ru_b}(f_b),g))$
differs from $P_{u_b}(f_b)\,g$ by at most $C/(Rkr^{2n})$.
Taking $k=\lfloor(\log_2 R)/(4n)\rfloor$ gives an error
$O(R^{-1/2}/k)$. For large $R$, \eqref{eq:lowerR} holds, and
\eqref{eq:ratio} with $T=T_R$, $d_b=Ru_b$, $e=0$ gives (a)
with exponent $1/2-1/p_1$, since $k\asymp\log(1/\tau)$.
Applying the argument to the symbol $(\xi,\eta)\mapsto a_\tau(\eta,\xi)$ gives the lower bound with exponent $1/2-1/p_2$ when $p_2\ge2$. No symmetry of $a_\tau$ is needed.
For the restricted constants use \eqref{eq:restricted-support};
for the full weak-type constants note that $|F|,|G|\le1$.

For $p_1<2$ use instead the functions $h_b,g_0$ of Lemma~\ref{lem:reverse}, with the $h_b$ supported on overlapping strips. We have
$D_r(h_b)\lesssim_n r$ and $D_r(g_0)\lesssim_n1$, by differentiation
of the same cutoffs. The tangent error is therefore
$O(1/(Rr^{2n}))$, which is $O(R^{-1/2})$ with the same choice of $k$.
For large $R$ the hypotheses of Lemma~\ref{lem:reverse} hold,
giving the restricted weak-type lower bound
$\gtrsim k^{1/p_1-1/2}$. The full weak-type lower bound follows
from \eqref{eq:reverse} and H\"older's inequality on the support of $F$.
The same interchange of frequency variables gives the corresponding bound when $p_2<2$. For $(p_1,p_2)=(2,2)$ the disjoint-strip
test gives the constant lower bound corresponding to the zero exponent.
Taking the largest of the four exponents proves \eqref{eq:rate}.

For (b), take the smoothed characteristic function
$f_\eps(x)=(\chi_{[0,1]}*\rho_\eps)(x_1)\chi_0(x')$ and the function
$g_\eps$ from Section~\ref{sec:endpoints}, choosing $g_\eps$
as the product of a fixed smooth cutoff rescaled in $x_1$ by $\eps$
and a fixed transverse cutoff. Then $|f_\eps|,|g_\eps|\le1$,
$|\supp f_\eps|\lesssim1$, $|\supp g_\eps|\lesssim\eps$,
$D_\eps(f_\eps)\lesssim1$, and $D_\eps(g_\eps)\lesssim\eps$.
The latter estimates follow by differentiating the mollifier or the
rescaled cutoff; for $n=1$ the transverse factors are omitted.
For $z=(u,0)$, $u=e_1$, the function $P_u(f_\eps)\,g_\eps$ has absolute value at least
$c\log(1/\eps)$ on $\{|x_1|\le\eps/2,\ |x'|\le1/2\}$.
By \eqref{eq:quant-tangent}, the error for
$\mathcal M^{-Ru}(T_R(\mathcal M^{Ru}(f_\eps),g_\eps))$ is
$O(R^{-1}\eps^{-2n})$. Take $\eps=R^{-1/(4n)}$, so the error is
$O(R^{-1/2})$ while $\log(1/\eps)=\log(1/\tau)/(8n)$.
This yields weak $L^{p_2}$ quasi-norm at least
$c\log(1/\tau)\eps^{1/p_2}$, and dividing by the support factor
$\eps^{1/p_2}$ proves \eqref{eq:rateinfty} by
\eqref{eq:restricted-support}. The same tests give the lower bound
for the weak-type norm. The case $p_2=\infty$ uses the essential
supremum, with $\eps^{1/p_2}=1$. Interchanging $\xi,\eta$ in the symbol gives the corresponding estimate when $p_2=\infty$.
\end{proof}

\subsection{\texorpdfstring{Growth at and below the Euclidean endpoint $p=1$}{Growth at and below the Euclidean endpoint p=1}}
\begin{theorem}\label{th:rateendpoint}
Let $n\ge1$, $M_0\ge1$ and $0<\tau<1/2$. Let $a_\tau$ be a measurable
function on $\R^{2n}$ with $|a_\tau|\le M_0$ and
$a_\tau=\chi_{\{Q<1\}}$ wherever
$|1-Q|>M_0\tau$. Let $1\le p_1,p_2\le\infty$ and
$1/p=1/p_1+1/p_2$. For all sufficiently small $\tau$ the following
estimates hold, with constants depending only on $n,p_1,p_2,M_0$.
The full operator norms are interpreted as suprema of norm ratios on
nonzero functions $f,g\in C_c^\infty(\R^n)$.
\begin{enumerate}
\item[(a)] If $p=1$, then
\[
 \|T_{a_\tau}\|_{L^{p_1}\times L^{p_2}\to L^1}
 \gtrsim\log(1/\tau).
\]
\item[(b)] If $p<1$, then
\[
 \mathcal R_{p_1,p_2}(a_\tau)
 \gtrsim\tau^{-\frac12(1/p-1)}.
\]
The same lower bound holds for the full weak-type and hence the strong
$L^p$ operator norms, even for $f,g\in C_c^\infty(\R^n)$.
\item[(c)] For $(p_1,p_2,p)=(2,2,1)$ there are smooth radial symbols
satisfying the hypotheses with $M_0=1$ for which the reverse estimate
in (a) holds with an absolute constant.
\end{enumerate}
\end{theorem}

\begin{proof}
For the lower bounds let $R=\tau^{-1/2}$, $u=e_1$, and write $T_R$ for the operator with symbol $a_\tau(\xi/R,\eta/R)$. For fixed Schwartz functions $f,g$, put $F_R=\mathcal M^{Ru/\sqrt2}(f)$ and $G_R=\mathcal M^{Ru/\sqrt2}(g)$. By \eqref{eq:quant-tangent} with $r=1$ and $z=(u,u)/\sqrt2$,
\[
 \|\mathcal M^{-\sqrt2Ru}(T_R(F_R,G_R))-P_u(fg)\|_\infty
 \lesssim_{f,g,n,M_0} R^{-1}.
\]

Take $f(x)=g(x)=\rho(x_1)\chi_0(x')$ as in the proof of
the negative assertion of Theorem~\ref{th:main} (in arbitrary dimension).
When $n=1$ we omit the transverse factor and condition. For $|x'|\le1$
and $x_1\ge2$,
$|P_u(fg)(x)|\ge c_{\rho}/x_1$ with a fixed $c_{\rho}>0$. The error is at
most $c_{\rho}/(2x_1)$ for $2\le x_1\le cR$, with $c>0$ sufficiently
small. Thus
\[
 |T_R(F_R,G_R)(x)|\ge \frac{c_{\rho}}{2x_1}
 \qquad (2\le x_1\le cR,\ |x'|\le1).
\]
For $p=1$, integration over this region gives the lower bound
$\gtrsim\log R$. For $p<1$, restrict to $cR/2\le x_1\le cR$ and $|x'|\le1$.
There $|T_R(F_R,G_R)|$ is bounded below by a constant times $R^{-1}$ on a set
of measure comparable to $R$, giving a weak $L^p$ lower bound
$\gtrsim R^{1/p-1}$. The norms $\|F_R\|_{p_1}$ and $\|G_R\|_{p_2}$ are fixed
independently of $R$, and dilation preserves the multiplier norm.
The modulations preserve their $L^\infty$ norms and compact supports,
so \eqref{eq:restricted-support} gives the same lower bound for the
restricted weak-type constant in (b). Since $R=\tau^{-1/2}$, this
proves (a) and (b). The weak quasi-norm is bounded by
the strong quasi-norm, also when $p<1$.

For (c), we need only prove the upper estimate at $(2,2,1)$. Fix a smooth compactly supported function $m_\tau$
on $\R$, with values in $[0,1]$, equal to one on $[0,1-\tau]$ and
zero on $[1+\tau,\infty)$. It may be chosen as the product of a fixed smooth cutoff equal to
one on $[0,2]$ and a fixed smooth transition rescaled to
$[1-\tau,1+\tau]$, the first cutoff ensuring compact support on
the negative half-line. Thus
$\|m_\tau\|_1+\|m_\tau'\|_1\lesssim1$ and
$\|m_\tau''\|_1\lesssim\tau^{-1}$. Integration by parts gives
\[
 |\widehat m_\tau(t)|\lesssim
 \min\{1,|t|^{-1},\tau^{-1}|t|^{-2}\},\qquad
 \|\widehat m_\tau\|_1\lesssim\log(2/\tau).
\]
Set $a_\tau(\xi,\eta)=m_\tau(Q(\xi,\eta))$ and let $U_t$ denote
the Fourier multiplier with symbol $e^{2\pi it|\xi|^2}$. Fourier
inversion gives
\[
 T_{a_\tau}(f,g)(x)=\int_{\R}\widehat m_\tau(t)\,
 U_t(f)(x)\,U_t(g)(x)\,dt .
\]
Plancherel's theorem and H\"older's inequality imply the desired upper
bound by integration in $t$, independently of the dimension.
\end{proof}

\begin{remark}\label{cor:tangent}
Theorem~\ref{th:rate} applies in particular to symbols obtained by joining
smooth cutoffs to tangent half-spaces on caps of diameter
$\tau^{1/2}$, which is a natural way to approximate the ball. Let
$z=(\xi,\eta)\in\R^{2n}$, let $\{\theta_a\}_{a\in\mathcal C}$ be a locally finite smooth
nonnegative partition of unity indexed by a set of centers $\mathcal C\subseteq\R^{2n}$, with
$\supp\theta_a\subseteq B(a,C\tau^{1/2})$, let $\Phi$ be a smooth
nondecreasing function equal to zero on $(-\infty,-1]$ and to one on
$[1,\infty)$, and set
\[
 m_\tau(z)=\sum_{a\in\mathcal C}\theta_a(z)\,
 \Phi\Big(\frac{1-2a\cdot z+|a|^2}{\tau}\Big).
\]
On the support of $\theta_a$ the numerator equals $1-Q(z)+|z-a|^2$,
which differs from $1-Q(z)$ by at most $C^2\tau$. Hence $m_\tau(z)=1$
when $1-Q(z)>(C^2+1)\tau$, and $m_\tau(z)=0$ when
$1-Q(z)<-(C^2+1)\tau$, so Theorem~\ref{th:rate} applies with
$M_0=C^2+1$. For instance, if $n\ge2$, for $p_1=p_2=3$ and $p=3/2$ we obtain
$\|T_{m_\tau}\|_{L^3\times L^3\to L^{3/2,\infty}}\gtrsim
(\log(1/\tau))^{1/6}$.
\end{remark}


\section{Frequency coordinates and reduction to a model form}
\label{sec:model}

We now begin the proof of the positive assertion of
Theorem~\ref{th:main}. Assume $1<p_1,p_2<\infty$ and
$1/p=1/p_1+1/p_2<1$, and set $p_3=p'=p/(p-1)$, so that
$1/p_1+1/p_2+1/p_3=1$. Let $D=\{(\xi_1,\xi_2)\in\R^2:
\xi_1^2+\xi_2^2<1\}$. For Schwartz functions $f_1,f_2,f_3$ on the
line define the associated trilinear form
\begin{equation}\label{eq:form}
 \Lambda_D(f_1,f_2,f_3)=\iint_D\widehat f_1(\xi_1)\,
 \widehat f_2(\xi_2)\,\widehat f_3(-\xi_1-\xi_2)\,d\xi_1\,d\xi_2 .
\end{equation}
By Fourier inversion and Fubini's theorem,
\[
 \Lambda_D(f_1,f_2,f_3)
 =\int_{\R}\mathcal B(f_1,f_2)(x)\,f_3(x)\,dx .
\]
Consequently, by duality in $L^p$ and density in $L^{p_1}$ and $L^{p_2}$,
\eqref{boundless-disc} is equivalent to the estimate
\begin{equation}\label{eq:form-bound}
 |\Lambda_D(f_1,f_2,f_3)|
 \le C(p_1,p_2,p_3)\prod_{j=1}^3\|f_j\|_{L^{p_j}(\R)} .
\end{equation}
We prove \eqref{eq:form-bound} by reducing the form to a two-scale
model and estimating that model in the following sections.

\subsection{Coordinates near the circle}\label{nearrthecircle}
We work on the plane $\Gamma=\{\xi_1+\xi_2+\xi_3=0\}$ and permute the three frequency coordinates freely; the third frequency variable is
$\xi_3=-\xi_1-\xi_2$. Every such permutation induces a linear change of the two
frequency coordinates with determinant of absolute value one, so it
preserves the measure $d\xi_1\,d\xi_2$ in \eqref{eq:form}. Translations in $\Gamma$ correspond to modulations
of the three functions and do not affect the estimates.

On the circle $\xi_1^2+\xi_2^2=1$ each of the coordinate functions
$\xi_1,\xi_2,\xi_3$ attains its maximum and its minimum exactly once.
The extrema of $\xi_1$ occur at $(\pm1,0)$, where $\xi_2=0$; those of
$\xi_2$ at $(0,\pm1)$, where $\xi_1=0$; and those of $\xi_3$ at
$\pm(2^{-1/2},2^{-1/2})$, where $\xi_1=\xi_2$. We call these six points
exceptional. Each of these extrema is nondegenerate: on the circle
$(\xi_1,\xi_2)=(\cos s,\sin s)$ the three coordinates
are $\cos s$, $\sin s$ and
$-\sqrt2\cos(s-\pi/4)$, and the second derivative of a cosine
does not vanish at its extrema.

Fix an exceptional point, translate it to the origin, and call the
extremal coordinate $\xi_1$. Near the origin the circle is given by an
equation $\xi_1=h(\xi_2)$ with $h(0)=h'(0)=0$ and $h''(0)\neq0$. On each
side of the origin, that is, for $\xi_2>0$ and for $\xi_2<0$, the map
$\xi_2\mapsto h(\xi_2)$ is strictly monotone, and we may write the arc
in the form
\[
 (\xi_1,\xi_2,\xi_3)=(\gamma_1(u),\gamma_2(u),\gamma_3(u)),\qquad
 \gamma_1(u)=u,\quad \gamma_3(u)=-u-\gamma_2(u),
\]
where $\gamma_2$ is the inverse of $h$ on that side. Interchanging the
second and third coordinates if necessary, we may assume that $\gamma_2$ is
increasing. To see this explicitly, write $s$ for the second coordinate before the
interchange and take the neighborhood of the origin so small that
$|h'(s)|<1/2$. The boundary has coordinates $(h(s),s,-s-h(s))$. On the
branch where $h'(s)>0$ we retain the second coordinate, and on the branch
where $h'(s)<0$ we use $y=-s-h(s)$ as the second coordinate. In the latter
case the graph function $\widetilde h$ is determined by
\[
 \widetilde h(-s-h(s))=h(s),\qquad
 \widetilde h'(-s-h(s))=\frac{-h'(s)}{1+h'(s)}>0.
\]
Since the change of variable has derivative $-1$ at zero, differentiating
a second time gives $\widetilde h(0)=\widetilde h'(0)=0$ and
$\widetilde h''(0)=h''(0)\ne0$. We treat the two branches separately and
continue to denote the graph function in either case by $h$. On the annulus $|\xi_2|\asymp b$, with $b$ small, we have
\[
 |u|\asymp b^2,\qquad \gamma_2'(u)=\frac1{h'(\xi_2)}\asymp b^{-1},\qquad
 |\gamma_3(u)|\asymp b,\qquad \gamma_3'(u)=-1-\gamma_2'(u),\qquad -\gamma_3'(u)\asymp b^{-1}.
\]
To justify the higher derivative bounds, write $h(s)=s^2 a(s)$, where
$a$ is smooth and $a(0)\ne0$. Near zero, the map
$s\mapsto s\sqrt{|a(s)|}$ is a smooth local diffeomorphism. Its inverse
$\Phi$ is smooth, and on each side of zero the inverse branch of $h$
has the form $\gamma_2(u)=\Phi(\pm\sqrt{|u|})$, with the fixed sign
corresponding to that branch. Differentiating $k$ times by the chain rule
gives, for $k\ge1$,
\[
 |\gamma_2^{(k)}(u)|\lesssim_k |u|^{1/2-k}\asymp b^{1-2k} .
\]

We use a smooth dyadic partition of unity in $|\xi_2|$ and subdivide each
annulus a bounded number of times. We denote one of the resulting short arcs of the circle by $\nu$ and its length in the parameter $u$ by $l_\nu\asymp b^2$.
More precisely, we cover the support of the cutoff at $|\xi_2|\asymp b$
by a bounded number of overlapping intervals of length comparable to $b$,
whose fixed enlargements still lie on the same branch. The cutoffs
$\eta_\nu$ in this partition, including the original dyadic cutoff, can
be chosen in the variable $\xi_2/b$. Thus $|\eta_\nu^{(k)}|\lesssim_k b^{-k}$,
and the support of each cutoff has distance comparable to $b$ from the
endpoints of the interval on which the arc is parametrized. Since
$h'(\xi_2)\asymp b$, the image of this support under $h$ lies at distance
comparable to $l_\nu$ from the endpoints of the corresponding parameter
interval. We use this margin when extending the curves and enlarging
the intervals in Section~\ref{sec:disjoint}.
We choose a
dyadic number $0<\beta=\beta_\nu\le1$ with $\beta\asymp b$ such that, on
a fixed enlargement of the arc,
\begin{equation}\label{eq:slope}
  \tfrac12\le\beta\gamma_2'\le 2,\qquad
  \tfrac12\le-\beta\gamma_3'\le3 .
\end{equation}
The second inequality follows from the first, since
$-\beta\gamma_3'=\beta+\beta\gamma_2'$ and $0<\beta\le1$. The first can
be achieved by choosing $\beta$ so that $\beta\gamma_2'$ at the center of
the arc lies in $[2^{-1/2},2^{1/2})$, provided the arcs are short
enough that $\gamma_2'$ varies by a factor at most $2^{1/2}$ on them.

On the remaining compact subarcs, away from the six exceptional points,
all three derivatives of the coordinate functions along the circle are
nonzero, and since they add up to zero, exactly two of them have the
same sign. Of these two coordinates we use as the parameter $u$ the one
whose derivative has smaller absolute value at the center of the arc,
and we call the other one $\xi_2$. Then $\gamma_2'\ge1$ at the center of
the arc. By choosing the arcs sufficiently short, \eqref{eq:slope}
holds with a suitable dyadic $\beta\le1$. Only
finitely many arcs are needed on these compact subarcs.

By subdividing further, a bounded number of times, we may also assume
that
\begin{equation}\label{eq:derivatives}
 |\partial_u^k(\beta\gamma_j)|\lesssim_k l_\nu^{1-k}\qquad(k\ge1,\ j=2,3).
\end{equation}
Near the exceptional points this follows from
\[
 \beta|\gamma_2^{(k)}|\lesssim b\cdot b^{1-2k}=b^{2(1-k)}\asymp
 l_\nu^{1-k},
\]
and the bound for $\gamma_3=-u-\gamma_2$ follows. To extend $\gamma_2$, choose two nested enlargements of the
arc on which the preceding estimates hold. Let $\chi$ be a smooth
cutoff supported in the larger one, equal to one on the smaller one,
with $0\le\chi\le1$ and $|\chi^{(k)}|\lesssim_k l_\nu^{-k}$. Extend
the derivative by $\chi\gamma_2'+(1-\chi)\gamma_2'(u_\nu)$, where
$u_\nu$ is the center of the arc, and integrate from $u_\nu$ with
the original value there. This agrees with $\gamma_2$ on the smaller
enlargement and preserves \eqref{eq:slope} and \eqref{eq:derivatives}
globally. We keep
$\gamma_3(u)=-u-\gamma_2(u)$ on the whole line. Then $\gamma_1,\gamma_2$
and $\gamma_3$ are diffeomorphisms of $\R$.
Indeed, the positive lower bound on $\gamma_2'$ gives surjectivity of
$\gamma_2$, and the negative upper bound on $\gamma_3'$ gives surjectivity
of $\gamma_3$. The product rule in the formula for the extended
derivative gives, for $k\ge2$, terms bounded by constants times
$l_\nu^{-i}l_\nu^{1-(k-i)}=l_\nu^{1-k}$ after multiplication by $\beta$;
this verifies \eqref{eq:derivatives} on the enlargement as well as on the
original arc.

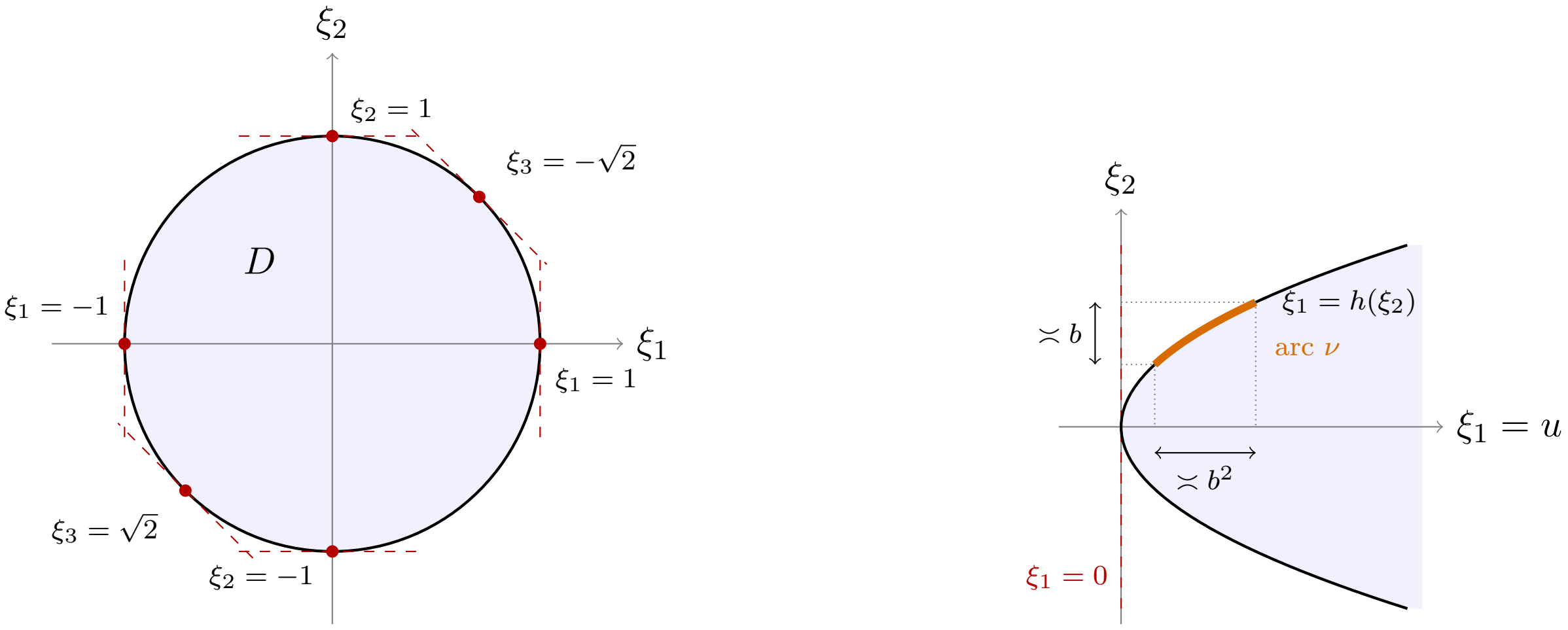
\begin{figure}[t]
\centering
\begin{tikzpicture}[scale=1.05]
 \fill[blue!6] (0,0) circle (2);
 \draw[->,gray] (-2.7,0)--(2.8,0) node[right,black]{$\xi_1$};
 \draw[->,gray] (0,-2.7)--(0,2.8) node[above,black]{$\xi_2$};
 \draw[thick] (0,0) circle (2);
 \begin{scope}[red!70!black,dashed]
  \draw (2,-0.9)--(2,0.9);  \draw (-2,-0.9)--(-2,0.9);
  \draw (-0.9,2)--(0.9,2);  \draw (-0.9,-2)--(0.9,-2);
  \draw (0.7642,2.0642)--(2.0642,0.7642);
  \draw (-0.7642,-2.0642)--(-2.0642,-0.7642);
 \end{scope}
 \foreach \p in {(2,0),(-2,0),(0,2),(0,-2),(1.4142,1.4142),(-1.4142,-1.4142)}
   \fill[red!70!black] \p circle (1.7pt);
 \node[font=\scriptsize,right] at (2.02,-0.35) {$\xi_1=1$};
 \node[font=\scriptsize,left] at (-2.02,0.35) {$\xi_1=-1$};
 \node[font=\scriptsize,above right] at (0.05,2.0) {$\xi_2=1$};
 \node[font=\scriptsize,below left] at (-0.05,-2.0) {$\xi_2=-1$};
 \node[font=\scriptsize,above right] at (1.55,1.5) {$\xi_3=-\sqrt2$};
 \node[font=\scriptsize,below left] at (-1.55,-1.5) {$\xi_3=\sqrt2$};
 \node at (-0.7,0.8) {$D$};
\end{tikzpicture}
\hfill
\begin{tikzpicture}[scale=1.05]
 \fill[blue!6] plot[domain=-1.75:1.75,samples=60] ({0.9*\x*\x},\x) -- (2.9,1.75) -- (2.9,-1.75) -- cycle;
 \draw[->,gray] (-0.6,0)--(3.1,0) node[right,black]{$\xi_1=u$};
 \draw[->,gray] (0,-1.9)--(0,2.1) node[above,black]{$\xi_2$};
 \draw[red!70!black,dashed] (0,-1.75)--(0,1.75);
 \node[red!70!black,font=\scriptsize,left] at (0,-1.45) {$\xi_1=0$};
 \draw[thick] plot[domain=-1.75:1.75,samples=60] ({0.9*\x*\x},\x);
 \draw[line width=2.2pt,orange!85!black] plot[domain=0.6:1.2,samples=20] ({0.9*\x*\x},\x);
 \draw[gray,densely dotted] (0,0.6)--(0.324,0.6); \draw[gray,densely dotted] (0,1.2)--(1.296,1.2);
 \draw[gray,densely dotted] (0.324,0.6)--(0.324,0); \draw[gray,densely dotted] (1.296,1.2)--(1.296,0);
 \draw[<->] (-0.25,0.6)--(-0.25,1.2) node[midway,left,font=\scriptsize]{$\asymp b$};
 \draw[<->] (0.324,-0.25)--(1.296,-0.25) node[midway,below,font=\scriptsize]{$\asymp b^2$};
 \node[font=\scriptsize] at (2.2,1.2) {$\xi_1=h(\xi_2)$};
 \node[font=\scriptsize,orange!85!black,right] at (1.35,0.75) {arc $\nu$};
\end{tikzpicture}
\caption{Left: the unit disc $D$ and its six exceptional points, where the
tangent line is one of the degenerate directions $\xi_1=\text{const}$,
$\xi_2=\text{const}$ or $\xi_3=-\xi_1-\xi_2=\text{const}$. Right: near an
exceptional point the circle is the graph $\xi_1=h(\xi_2)$. An arc $\nu$
on the annulus $|\xi_2|\asymp b$ has length $l_\nu\asymp b^2$ in the
parameter $u=\xi_1$ and length $\asymp b$ in $\xi_2$, so that
$\gamma_2'\asymp b^{-1}$ and $\beta\asymp b$ in \eqref{eq:slope}.}
\label{fig:circle}
\end{figure}

We set
\[
 \beta_1=1,\qquad \beta_2=\beta_3=\beta,\qquad S=\beta T,
\]
where $T$ is dyadic. The numbers $\beta_j$ depend on the arc. We label the functions after the permutation as $f_1,f_2,f_3$, with frequency coordinates $\xi_1,\xi_2,\xi_3$, respectively. The dyadic intervals for $f_1$ have length $T$ and those for $f_2,f_3$ have length $S=\beta T$. In the sequel, a tree in coordinate $j$ is a tree selected for the function $f_j$. By \eqref{eq:slope}, the frequency $\gamma_j(u)$ moves with speed $|\gamma_j'(u)|\asymp\beta_j^{-1}$ as $u$ varies.
In particular the mean value theorem gives
\[
 \tfrac12|u-u'|\le\beta_j|\gamma_j(u)-\gamma_j(u')|
 \le3|u-u'|\qquad(j=1,2,3).
\]
Consequently an interval of length $1/T$ in the parameter $u$ has image
of length comparable to $1/(\beta_jT)$ on the $j$th frequency axis.
This explains the two spatial lengths $T$ and $S$ used below; both are
dyadic since $\beta$ is dyadic. All spatial intervals $L$ below are dyadic intervals in $\D$. The
geometry is illustrated in Figure~\ref{fig:circle}.

\subsection{Separation of the smooth parts}
In the Banach range, a smooth compactly supported symbol is bounded
as a bilinear multiplier by Minkowski's and H\"older's inequalities,
since it has an integrable inverse Fourier transform. Thus it suffices to treat a finite number of smooth
localizations of the characteristic function of the disc near the
circle. Near an exceptional point we choose the localizing cutoff to be a
product of a function of $\xi_1$ and a function of $\xi_2$, equal to one
on a smaller rectangle. We first subtract the tangent half-plane in fixed
coordinates:
\[
 \chi_{\{\xi_1>h(\xi_2)\}}=\chi_{\{\xi_1>0\}}
   +\big(\chi_{\{\xi_1>h(\xi_2)\}}-\chi_{\{\xi_1>0\}}\big).
\]
This is the case in which the disc lies on the side $\xi_1>h(\xi_2)$;
the opposite case follows by passing to the complement. The first term,
multiplied by the product cutoff, is a product of one-dimensional
multipliers, one of which is a half-line projection; it is bounded on
$L^{p_1}\times L^{p_2}\times L^{p_3}$ by the boundedness of the Hilbert
transform and of smooth Fourier cutoffs.
For example, if $\Pi_1,\Pi_2$ are the cutoffs in the two independent
frequency coordinates and $P_+$ is the projection onto the positive
half-line, the form of the first term equals
\[
 \int_{\R}P_+(\Pi_1(f_1))(x)\,\Pi_2(f_2)(x)\,f_3(x)\,dx.
\]
H\"older's inequality with $\sum_{j=1}^{3}1/p_j=1$ and the $L^{p_j}$ bounds for
these one-dimensional multipliers give the claimed estimate. The
negative half-line is treated in the same way.

The difference is supported where $|\xi_1|\lesssim|\xi_2|^2$. There
$\xi_3=-\xi_1-\xi_2$ has the sign opposite to that of $\xi_2$, and
$|\xi_3|\asymp|\xi_2|$. We split the difference according to the sign of
$\xi_2$ and interchange the second and third coordinates on one of the two sides. In the
new coordinates the boundary is still a graph over the long coordinate,
the sense of the defining inequality is unchanged, since its derivative
with respect to the first variable stays positive, and the tangent line
is still $\xi_1=0$. We continue to denote the long coordinate by
$\xi_2$. In these coordinates the smooth localization need not be a
product.
In fact, before the interchange denote the second coordinate by $s$
and the graph function by $h$. Wherever the difference of the two
characteristic functions is nonzero, $|\xi_1|\le |h(s)|\lesssim s^2$,
so after shrinking the rectangle we have $|\xi_1|\le|s|/2$. Consequently
the new second coordinate $y=-\xi_1-s$ has the opposite sign and has
absolute value comparable to $|s|$. We can impose the branch restriction
on $y$ instead of $s$ provided we keep the two characteristic functions
together. In the new coordinates the expression defining the side of
the curve is
\[
 F(\xi_1,y)=\xi_1-h(-\xi_1-y),\qquad
 \partial_{\xi_1}F(\xi_1,y)=1+h'(-\xi_1-y)>1/2.
\]
With $\widetilde h$ as above, $F(\widetilde h(y),y)=0$, whence $F$ and
$\xi_1-\widetilde h(y)$ have the same sign in the chart. A product cutoff
$a_1(\xi_1)a_2(s)$ becomes $a_1(\xi_1)a_2(-\xi_1-y)$ and has the same
uniform rescaled derivative bounds. The two branches are still summed
separately, since the functions $f_2,f_3$ have been interchanged on one of
them.

On the annulus $|\xi_2|\asymp b$ we insert into the difference a smooth
cutoff which is supported in $|\xi_1|\le C b^2$ and equal to one on the
support of the difference. We separate an inner piece where
$|\xi_1|\le c_1 b^2$, with $c_1$ so small that the curved characteristic
function is constant there. This piece is a smooth symbol, possibly
composed with the fixed half-line projection in the first variable. The
rest is supported where $|\xi_1|\asymp b^2$, and there the flat
characteristic function $\chi_{\{\xi_1>0\}}$ is locally constant, so it
also produces a smooth piece. In either case \emph{smooth} means that all
derivatives of the symbol, rescaled to widths $b^2$ in $\xi_1$ and $b$
in $\xi_2$, are bounded uniformly in $b$.
For clarity, on the support of $\eta_\nu$ choose constants $0<c<C$
with $cb^2\le|h(\xi_2)|\le Cb^2$. We can take smooth functions
$\chi_1$ and $\chi_2$ of one variable, with sum equal to one on $[-C,C]$,
with $\chi_1$ supported in $(-c,c)$ and $\chi_2$ compactly supported away
from zero. Their sum at $\xi_1/b^2$ can be inserted into the difference,
which vanishes for $|\xi_1|>Cb^2$. The curved characteristic function is
constant on the support of the first of these cutoffs, whereas the flat
characteristic function is smooth on the support of the second. The fixed
localization, $\eta_\nu(\xi_2)$ and the cutoffs $\chi_i(\xi_1/b^2)$ have,
by the product rule, derivative bounds $O_{i,k}(b^{-2i-k})$. In the inner
piece the half-line projection is kept outside the smooth symbol, so these
bounds do not require differentiating a characteristic function.

Such smooth pieces are treated by the following lemma.

\begin{lemma}\label{lem:smooth}
Let $C_1\ge1$, and let $b$ run over a finite set $\mathcal B_0$ of dyadic numbers with
$0<b\le(2C_1^2)^{-1}$. For each $b$ let $m_b$ be a $C^4$ function on the plane
$\Gamma$, written in the coordinates $(\xi_1,\xi_2)$, which is supported
in the set $\{|\xi_1|\le C_1b^2,\ C_1^{-1}b\le|\xi_2|\le C_1b\}$ and
satisfies
\[
 \big|\partial_{\xi_1}^{i}\partial_{\xi_2}^{k}m_b(\xi_1,\xi_2)\big|
 \le b^{-2i-k},\qquad i,k\ge0,\quad i+k\le4 .
\]
Let $1<p_1,p_2,p_3<\infty$ and $1/p_1+1/p_2+1/p_3=1$. Then for all
Schwartz functions $f_1,f_2,f_3$,
\[
 \Big|\sum_{b\in\mathcal B_0}\int_{\R}\int_{\R} m_b(\xi_1,\xi_2)\,\widehat f_1(\xi_1)\,
 \widehat f_2(\xi_2)\,\widehat f_3(-\xi_1-\xi_2)\,d\xi_1\,d\xi_2\Big|
 \le C\prod_{j=1}^3\|f_j\|_{L^{p_j}},
\]
where $C$ depends only on $C_1$ and on the exponents.
\end{lemma}

\begin{proof}

On the support of $m_b$ we have $|\xi_1|\le C_1b^2\le b/(2C_1)$,
so $(2C_1)^{-1}b\le|\xi_3|\le2C_1b$. Let $Q_b$ be the Fourier multiplier with symbol $\phi(\xi/b)$,
where $\phi$ is a fixed smooth even function equal to one on the
annulus of rescaled frequencies containing the supports in both
long coordinates, and supported in a slightly larger annulus
away from zero. Write $K_b=\check m_b$ in the coordinates $(\xi_1,\xi_2)$. By rescaling followed
by integration by parts twice in each variable, using also the
bounds for derivatives of lower order,
\[
 |K_b(y,z)|\lesssim
 b^3(1+b^2|y|)^{-2}(1+b|z|)^{-2}.
\]
To justify this estimate, write $M_b(\eta_1,\eta_2)=m_b(b^2\eta_1,b\eta_2)$.
The functions $M_b$ have support in a fixed rectangle and bounded
derivatives through total order four. Their inverse Fourier transforms
satisfy
\[
 (1+u^2)(1+v^2)|\check M_b(u,v)|\lesssim1,
\]
by integrating by parts twice in $\eta_1$, twice in $\eta_2$, or twice
in both variables. The equality $K_b(y,z)=b^3\check M_b(b^2y,bz)$ then gives
the displayed estimate. In particular only derivatives of total order
at most four enter this proof.
Put $\kappa_s(x)=s(1+s|x|)^{-2}$ for $s>0$. Convolution with
$\kappa_s$ is pointwise bounded on nonnegative functions by a
constant times the Hardy--Littlewood maximal function $M$, uniformly in $s$.
The frequency integral in the lemma equals
\[
 \sum_{b\in\mathcal B_0}\int_{\R}T_{m_b}(f_1,Q_b(f_2))(x)\, Q_b(f_3)(x)\dx,
\]
where
\[
 T_{m_b}(f_1,Q_b(f_2))(x)=
 \iint_{\R^2}K_b(y,z)\, f_1(x-y)\,Q_b(f_2)(x-z)\,dy\,dz.
\]
The kernel bound implies
\[
 |T_{m_b}(f_1,Q_b(f_2))(x)|
 \lesssim M(f_1)(x)\,(\kappa_b*|Q_b(f_2)|)(x).
\]
Here we first integrate in $y$, obtaining a factor
$(\kappa_{b^2}*|f_1|)(x)\lesssim M(f_1)(x)$, and then integrate in $z$.
For the convolution bound  for a nonnegative function $h$,
split the integral into $|y|\le s^{-1}$ and
$2^{k-1}s^{-1}<|y|\le2^ks^{-1}$ for $k\ge1$; the latter integrals are
 bounded by $C2^{-k}M(h)(x)$ and are summable.
Since $\kappa_b*|Q_b(f_2)|\lesssim M(Q_b(f_2))$, Cauchy--Schwarz
in $b$ bounds the absolute value of the sum of the integrals by
\[
 C\int_{\R} M(f_1)(x)
 \Big(\sum_{b\in\mathcal B_0}|M(Q_b(f_2))(x)|^2\Big)^{1/2}
 \Big(\sum_{b\in\mathcal B_0}|Q_b(f_3)(x)|^2\Big)^{1/2}\,dx.
\]
H\"older's inequality, the Fefferman--Stein vector-valued maximal
inequality~\cite{FeSt} in $L^{p_2}(\ell^2)$, and the Littlewood--Paley inequality
for $Q_b(f_2)$ and $Q_b(f_3)$ prove the required estimate.
\end{proof}

The smooth symbols used here satisfy the required rescaled
derivative estimates in the coordinates chosen in this subsection. By density the estimate in the lemma extends to all functions in the stated $L^{p_j}$ spaces; in particular it applies when $f_1$ is replaced by a half-line projection of $f_1$, since this projection is bounded on $L^{p_1}$. For Schwartz $f_1$ the frequency integral for each finite sum is still valid: convolve the indicator of the half-line with smooth compactly supported approximate identities. These multipliers are averages of modulated half-line projections, so their application to $f_1$ converges in $L^{p_1}$ by continuity of modulation. Dominated convergence in frequency then gives the asserted integral. The lemma treats all smooth remainders that occur
below; the constant $C_1$ depends only on the fixed parameters in the
reduction, in particular on $C_0$ chosen below. The finitely many smooth remainders with $b>(2C_1^2)^{-1}$
are compactly supported smooth symbols and are bounded as explained at the beginning
of this subsection.

\subsection{The curved characteristic function}\label{sec:curved}
It remains to treat smooth localizations of
$\chi_{\{\sigma(\xi_1-u_*)>0\}}$, where $u_*=\gamma_2^{-1}(\xi_2)$ and
$\sigma\in\{-1,1\}$; note that the boundary $\xi_1=h(\xi_2)$ is the set
$\xi_1=\gamma_1(u_*)=u_*$. The symbols multiplying this function have bounded
derivatives in coordinates of widths $l_\nu$ and $l_\nu/\beta$ about
the arc.

We denote by $m_\nu$ the smooth symbol which multiplies this function near the arc $\nu$. It can be obtained explicitly as follows. Start with the fixed smooth localizations of Section~\ref{sec:model}
and the dyadic annular partition in the long coordinate $\xi_2$.
On each annulus, use a smooth partition in $\xi_2/b$ subordinate to
the finitely many short overlapping subarcs chosen in
Section~\ref{sec:model}. These functions can be obtained from fixed
smooth bumps by translation, rescaling, and division by their sum,
which is bounded below on the annulus. Multiply these functions by
the original cutoff and the smooth cutoffs restricting the curved
term to $|\xi_1|\asymp b^2$ and $|\xi_2|\asymp b$. Since
$l_\nu\asymp b^2$ and $\beta_\nu\asymp b$, the resulting factors are
supported in rectangles about the arcs of widths $C l_\nu$ and
$C l_\nu/\beta_\nu$. For all $i,k\ge0$,
\[
 |\partial_{\xi_1}^i\partial_{\xi_2}^k m_\nu(\xi_1,\xi_2)|
 \le C_{i,k}\,l_\nu^{-i}
       \left(\frac{\beta_\nu}{l_\nu}\right)^k .
\]
The product rule and the rescaled derivative bounds from the preceding
subsection prove this estimate, also after the interchange of the second and third coordinates. The same construction with finitely many
fixed cutoffs applies on the compact subarcs away from exceptional
points. The constants are uniform over the annuli and subarcs.
By the choice of $\eta_\nu$ in the preceding construction, for
$\xi_2$ in the projection of $\supp m_\nu$ onto the second axis the point
of the original boundary with this second coordinate lies on the arc
where the extension of $\gamma_2$ agrees with the original inverse graph
function. Thus $\gamma_2(h(\xi_2))=\xi_2$ there, and injectivity of the
extended $\gamma_2$ gives $u_*=h(\xi_2)$. The description of the side of
the curve is therefore unchanged by the extension.

We allow only dyadic scales $T\ge C_0/l_\nu$, where $C_0$
is a sufficiently large fixed constant. Let $\vartheta$ be a smooth function
supported very near $1$ and normalized by $\int_0^\infty\vartheta(s)\,ds/s=1$.
For $\sigma(\xi_1-u_*)>0$ the change of variables $s=\sigma t(\xi_1-u_*)$
gives
\[
 \int_0^\infty \vartheta(\sigma t(\xi_1-u_*))\,\frac{dt}{t}=1,
\]
while the integral vanishes for $\sigma(\xi_1-u_*)<0$. Let $T_{\min}=T_{\min}(\nu)$ be the smallest dyadic number at least $C_0/l_\nu$.
The part of the integral over $0<t<T_{\min}$, multiplied by $m_\nu$, is
\[
 m_\nu(\xi_1,\xi_2)\Phi(\sigma T_{\min}(\xi_1-u_*)),\qquad
 \Phi(w)=\int_0^1\vartheta(rw)\,\frac{dr}{r}.
\]
The function $\Phi$ is smooth, vanishes near zero and is constant on
both tails (zero on the negative tail and one on the positive tail).
By the bounds for the graph function, for $k\ge1$ we have
\[
 (l_\nu/\beta)^k|\partial_{\xi_2}^k u_*|\lesssim_k l_\nu
\]
on this rectangle. Near an exceptional point this follows from
$u_*=h(\xi_2)$, $h'(\xi_2)=O(b)$ and bounded higher derivatives, with
$l_\nu\asymp b^2$ and $\beta\asymp b$; away from the exceptional points
it follows from the finitely many smooth graph functions. Since
$C_0\le T_{\min}l_\nu<2C_0$, the chain rule and product rule give the
same rescaled derivative bounds for this symbol as for $m_\nu$, with
constants depending on $C_0$. It vanishes where
$|\xi_1-u_*|$ is sufficiently small compared to $l_\nu/C_0$. Near each exceptional point, summing these smooth remainders
over the boundedly many arcs of an annulus and normalizing by a
fixed constant gives the hypotheses of Lemma~\ref{lem:smooth} for
sufficiently small $b$. The remaining finitely many smooth symbols,
including those on the compact arcs, have integrable inverse Fourier
transforms.
The constant $C_0$ is fixed in Section~\ref{sec:disjoint} as an absolute constant, so these bounds are uniform in $\nu$ and $b$.

\begin{figure}[t]
\centering
\begin{tikzpicture}[scale=2.1]
 \fill[blue!6] plot[domain=0.7:2.4,samples=50] ({0.35*\x*\x},\x) -- (2.6,2.4) -- (2.6,0.7) -- cycle;
 \draw[->,gray] (-0.1,0.5)--(2.8,0.5) node[right,black]{$\xi_1$};
 \draw[->,gray] (0,0.4)--(0,2.6) node[above,black]{$\xi_2$};
 \draw[thick] plot[domain=0.7:2.4,samples=50] ({0.35*\x*\x},\x);
 \draw[dashed] plot[domain=0.7:2.4,samples=50] ({0.35*\x*\x+0.32},\x);
 \node[font=\scriptsize,above left] at (0.45,1.15) {$\xi_1=h(\xi_2)$};
 \node[font=\scriptsize,right] at (2.37,2.25) {$\xi_1=h(\xi_2)+\sigma/t$};
 \fill (1.0115,1.7) circle (0.9pt);
 \node[font=\scriptsize,left] at (0.97,1.7) {$(u,\gamma_2(u))$};
 \fill[orange!35,opacity=0.85] (1.2715,1.42) rectangle (1.3915,1.98);
 \draw[orange!85!black,thick] (1.2715,1.42) rectangle (1.3915,1.98);
 \draw[->,blue] (1.0115,1.7)--(1.3315,1.7);
 \node[font=\scriptsize,below,blue] at (1.17,1.69) {$\sigma/t$};
 \draw[<->] (1.2715,1.34)--(1.3915,1.34);
 \node[font=\scriptsize,below] at (1.3315,1.33) {$\asymp 1/t$};
 \draw[<->] (1.47,1.42)--(1.47,1.98);
 \node[font=\scriptsize,right] at (1.48,1.62) {$\asymp 1/(\beta t)$};
\end{tikzpicture}
\caption{The decomposition leading to \eqref{eq:model}, drawn for
$\sigma=1$. For a scale $t\in[T,2T)$ and a parameter $u$, the symbol
$\vartheta(\sigma t(\xi_1-u_*))\rho(t(u-u_*))$ is localized to a box of width
$\asymp1/t$ in $\xi_1$ and $\asymp1/(\beta t)$ in $\xi_2$, centered at
the point $(u+\sigma/t,\gamma_2(u))$, which lies at horizontal distance
$1/t$ from the boundary point $(u,\gamma_2(u))$. The three wave packets \eqref{eq:pack} are
adapted to the projections of this box to the frequency axes of
$\xi_1$, $\xi_2$ and $\xi_3=-\xi_1-\xi_2$.}
\label{fig:packet}
\end{figure}
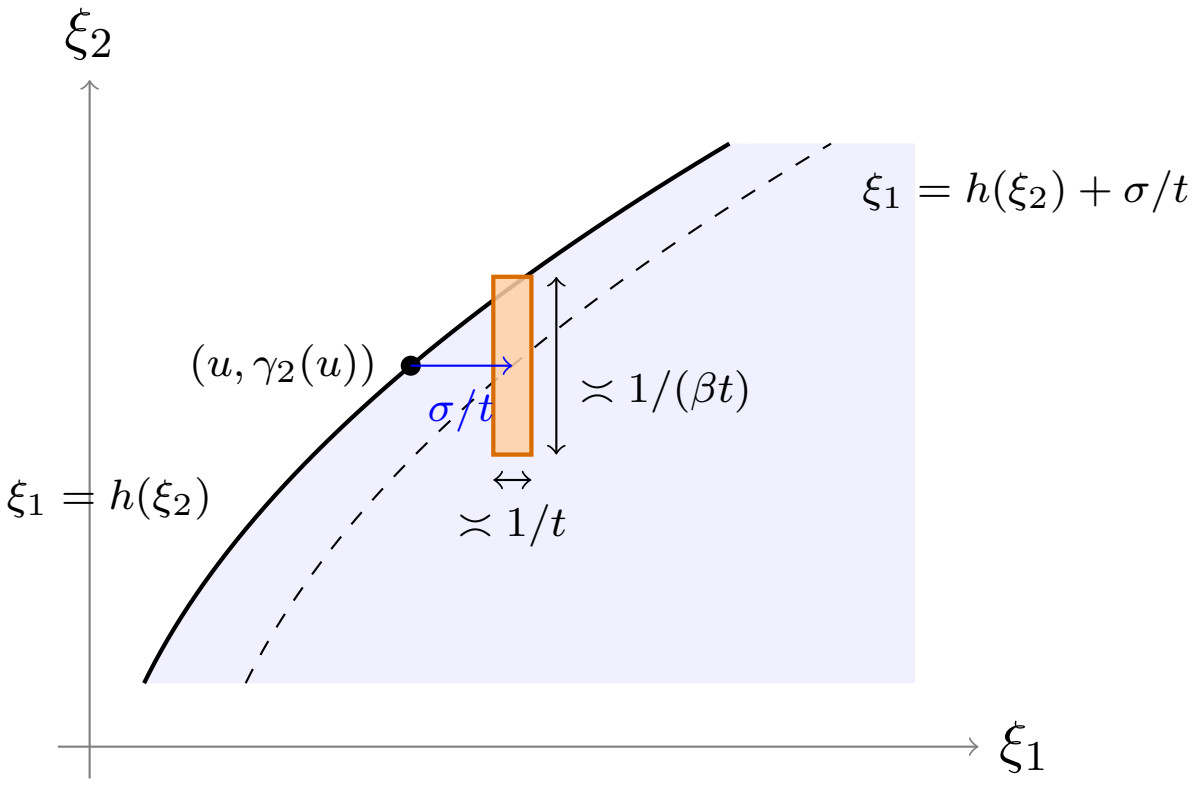

Let $\rho$ be a smooth bump with integral one supported very near zero,
and insert $1=\int_{\R} t\rho(t(u-u_*))\,du$. Since $\frac{dt}{t}\cdot t\,du=du\,dt$, the symbol to be integrated
against $du\,dt$ is $\vartheta(\sigma t(\xi_1-u_*))\,\rho(t(u-u_*))$. For
$T\le t<2T$ we expand it in the variables
\[
 z_1=t(\xi_1-u)-\sigma,\qquad
 z_2=\beta t(\xi_2-\gamma_2(u)).
\]
On the support we have $t|u-u_*|\ll1$ and $\sigma t(\xi_1-u_*)\approx1$, so
$z_1$ is small; moreover, since $\xi_2=\gamma_2(u_*)$,
the mean value theorem gives
\[
 z_2=\beta t\big(\gamma_2(u_*)-\gamma_2(u)\big)
     =\beta\gamma_2'(\widetilde u)\,t(u_*-u),
\]
where $\widetilde u$ lies between $u$ and $u_*$. Thus $z_2$ is small
by \eqref{eq:slope}.
Conversely, the quantities
\[
 t(u_*-u)=t\Big(\gamma_2^{-1}\Big(\gamma_2(u)+\frac{z_2}{\beta t}\Big)-u
 \Big),\qquad
 \sigma t(\xi_1-u_*)=\sigma\big(z_1+\sigma+t(u-u_*)\big)
\]
are smooth functions of $(z_1,z_2)$ with uniformly bounded derivatives, by \eqref{eq:slope},
\eqref{eq:derivatives} and the condition $T\ge C_0/l_\nu$.
In detail, put $g(w)=\beta t(\gamma_2(u+w/t)-\gamma_2(u))$. Then
$1/2\le g'\le2$, and
\[
 |g^{(k)}(w)|\lesssim_k (tl_\nu)^{1-k}\lesssim_k 1\qquad(k\ge2).
\]
Differentiating $g(g^{-1}(z))=z$ successively, the highest derivative
of $g^{-1}$ at each step has coefficient $g'(g^{-1}(z))\ge1/2$;
all remaining terms are products of lower derivatives. This proves
by induction that all derivatives of positive order of $g^{-1}$ are
bounded uniformly. Since $t(u_*-u)=g^{-1}(z_2)$, the asserted bounds
follow by the chain rule. Hence the
symbol is supported in an arbitrarily small fixed box in the
$(z_1,z_2)$ variables and is uniformly smooth there. Include the
smooth factor $m_\nu(\xi_1,\xi_2)$ localizing to the arc in this symbol
before expanding. Under the change of variables
$\xi_1=u+(z_1+\sigma)/t$ and
$\xi_2=\gamma_2(u)+z_2/(\beta t)$, its derivatives in $z_1,z_2$
are uniformly bounded to every fixed order by the rescaled bounds
in widths $l_\nu,l_\nu/\beta$ and $t l_\nu\ge C_0$.
Its Fourier coefficients are consequently rapidly decreasing
uniformly in $\nu,u,t$. The support in $u$ lies in a fixed enlargement
of the arc: $u_*$ lies in the projection of the support of this cutoff under $\gamma_2^{-1}$, and $|u-u_*|\lesssim1/t\le l_\nu/C_0$. Choose the supports of $\vartheta,\rho$ so small that the product, as a
function of $(z_1,z_2)$, is supported in $[-10^{-6},10^{-6}]^2$.
Indeed $|z_1|\le |\sigma t(\xi_1-u_*)-1|+t|u-u_*|$ and
$|z_2|\le 2t|u-u_*|$. Denote the product, including $m_\nu$, by
$B_{\nu,u,t}(z_1,z_2)$. Expand it on the square $[-1/2,1/2]^2$:
\[
 B_{\nu,u,t}(z_1,z_2)=
 \sum_{k,l\in\Z}c^\nu_{k,l}(u,t)e^{2\pi i(kz_1+lz_2)},\qquad
 |c^\nu_{k,l}(u,t)|\le C_N(1+|k|)^{-N}(1+|l|)^{-N}
\]
for every positive integer $N$. Integration by parts in each variable
proves the estimate, with no boundary terms since the product vanishes
near the boundary of the square. Take smooth functions $\psi_1,\psi_2$
equal to one on $[-10^{-6},10^{-6}]$ and supported in
$(-2\cdot10^{-6},2\cdot10^{-6})$. Multiplying the series by
$\psi_1(z_1)\psi_2(z_2)$ gives the original product on all of $\R^2$. On
the plane $\Gamma$ the third normalized coordinate satisfies
\[
 \beta t(\xi_3-\gamma_3(u))+\beta\sigma
 =-\beta t(\xi_1-u)-\beta t(\xi_2-\gamma_2(u))+\beta\sigma
 =-\beta z_1-z_2 ,
\]
and we insert a bump in this variable which is equal to one on its range.
On the supports of the first two cutoffs, $|\beta z_1+z_2|\le4\cdot10^{-6}$,
so we may take a smooth $\psi_3$ equal to one there and supported in
$(-2\cdot10^{-5},2\cdot10^{-5})$. For each pair $k,l$ use the functions
\[
 \varphi_1(z)=e^{2\pi ikz}\psi_1(z),\qquad
 \varphi_2(z)=e^{2\pi ilz}\psi_2(z),\qquad
 \varphi_3(z)=\psi_3(z).
\]
We factor out $C_N(1+|k|)^{-N}(1+|l|)^{-N}$ from the coefficient and
call the remaining bounded coefficient $c_\nu$. Each term is now the
product of three one-dimensional symbols. The frequency integration
is still in $\xi_1,\xi_2$; the variables $z_1,z_2$ were used only for the
Fourier series, so there is no additional Jacobian. For finitely many
arcs and scales the Schwartz Fourier factors and the absolute convergence
of the series justify integrating term by term. Fourier inversion on
$\Gamma$ can now be applied to each pair $k,l$.
Thus, for a finite nonempty subset $\mathcal A_0$ of arcs introduced in Subsection~\ref{nearrthecircle} and a dyadic upper truncation $T_{\max}\ge\max_{\nu\in\mathcal A_0}T_{\min}(\nu)$, 
matters reduce to estimating expressions of the form
\begin{equation}\label{eq:model}
 \sum_{\nu\in \mathcal A_0} \sum_{\substack{T\in2^{\Z}\\C_0/l_\nu\le T\le T_{\max}}}  \int_{\R}\int_T^{2T}\!\!\int_{\R}
 c_\nu(u,t)\prod_{j=1}^3 P_{j,u,t}(f_j)(x)\,du\,dt\,dx ,
\end{equation}
where, after taking out a rapidly decaying bound for each Fourier coefficient, $|c_\nu|\le1$, and the cutoff in $u$ has been incorporated into
$c_\nu$, and $P_{j,u,t}$ is the Fourier multiplier with symbol
\begin{equation}\label{eq:pack}
 \varphi_j\big(\beta_jt(\xi-\gamma_j(u))-b_j\big),\qquad
 (b_1,b_2,b_3)=(\sigma,0,-\beta\sigma).
\end{equation}
Here the $\varphi_j$ are smooth functions supported in
$[-2\cdot10^{-5},2\cdot10^{-5}]$; this is
achieved by choosing the supports of $\vartheta$ and $\rho$ sufficiently
small. One checks directly that the three wave packet centers
$u+\sigma/t$, $\gamma_2(u)$ and $\gamma_3(u)-\sigma/t$ add up to zero.
The modulating factors $e^{2\pi i(kz_1+lz_2)}$ coming from the Fourier
series correspond to spatial translations of the wave packets and have been
absorbed into the $\varphi_j$. Only finitely many seminorms of the
$\varphi_j$ are used below; they grow polynomially in $k$ and $l$, and this growth is absorbed by the rapid decay of the Fourier coefficients.
Theorem~\ref{th:model} below requires bounds for only three derivatives of the $\varphi_j$; higher derivatives of the
smooth localized disc symbols are available and are used here to
obtain sufficiently rapid decay of their Fourier coefficients.
See Figure~\ref{fig:packet}.

\subsection{Disjointness of the arcs}\label{sec:disjoint}
We work on a bounded interval $U_\nu$ containing the support of
$c_\nu$ in $u$, on a slightly larger interval $U_\nu^*$ for the possible
tree frequencies, and on a further enlargement $U_\nu^{**}$ for the auxiliary multipliers of Section~\ref{sec:transfer}.
These can be chosen with successive margins at least $2\cdot10^5/T_{\min}$,
where $T_{\min}$ is the first allowed scale. In particular, if
$\operatorname{dist}(a,U_\nu)\le10^4/T_{\min}$, the entire central
region $|u-a|\le 0.01/t$ is inside $U_\nu^*$. If a tree covers an index with $u\in U_\nu^*$, its top frequency is inside $U_\nu^{**}$.
All intervals $[u-10^4/t,u+10^4/t]$ with $u\in U_\nu^{**}$ lie in the
region of the extension of the curves on which \eqref{eq:slope}
holds. In each of the three
frequency axes, the images $\gamma_j(U_\nu^{**})$, enlarged by
$10^4 C/(\beta_jT_{\min})$ for any fixed constant $C$ needed below, have
bounded overlap. This follows from the fact that these images lie in
annuli of radii $b^2$, $b$, $b$ respectively, and from the bounded
number of subdivisions of each annulus. Since only a bounded number of
neighboring dyadic annuli can interact, by increasing $C_0$ and coloring
the arcs with a bounded number of colors we may assume that the
enlarged images are pairwise disjoint in each coordinate.
For example, within a fixed exceptional point and branch, number the
boundedly many arcs of each annulus. The mean value bound in the three
coordinates shows that adding the two margins and the frequency
intervals increases the images by at most $C/(\beta_jT_{\min})\le
Cl_\nu/(C_0\beta_j)$. Taking $C_0$ sufficiently large keeps the images
in annuli of radii comparable to $b^2,b,b$ respectively. There is a fixed
integer $M$ such that for dyadic $b,b'$ with $|\log_2(b/b')|\ge M$ these
annuli are disjoint in each frequency axis. Thus arcs having the same
number within their annulus and the same residue of $\log_2 b$ modulo
$M$ have disjoint enlarged images. This describes a choice of the
finitely many colors explicitly. We now fix $C_0$ to be an absolute constant which is large enough for this and for the estimates of Section~\ref{sec:curved}. The finitely
many arcs away from the exceptional points may be treated
individually. We group the choices of exceptional point, side and
permutation separately, so that each family uses fixed modulations of $f_1,f_2,f_3$
and a fixed permutation of the three coordinates.

It therefore suffices to prove bounds for \eqref{eq:model} which are
uniform over a finite subfamily $\mathcal A_0$ of arcs of one color and over a
finite interval of dyadic scales for each arc.

\begin{theorem}[Two-scale model estimate]\label{th:model}
Let $1<p_1,p_2,p_3<\infty$ with $\sum_{j=1}^{3}1/p_j=1$, and let $\varphi_1,\varphi_2,\varphi_3$ be smooth functions supported in
$[-2\cdot10^{-5},2\cdot10^{-5}]$.
Consider a finite family $\mathcal A_0$ of arcs $\nu$. Suppose that with each arc are
associated a dyadic number $0<\beta\le1$, a sign $\sigma\in\{-1,1\}$, a
finite nonempty set $\mathcal S_\nu$ of consecutive dyadic scales with smallest element
$T_{\min}$, three bounded intervals
$U_\nu\subset U_\nu^*\subset U_\nu^{**}$, a smooth function $\gamma_2$ on
$\R$, and a measurable function $c_\nu$, all depending on $\nu$, with the
following properties.
\begin{enumerate}
\item Put $\gamma_1(u)=u$, $\gamma_3(u)=-u-\gamma_2(u)$, $\beta_1=1$ and
$\beta_2=\beta_3=\beta$. Then \eqref{eq:slope} holds on $\R$, that is,
\[
 \tfrac12\le\beta\gamma_2'(u)\le2,\qquad
 \tfrac12\le-\beta\gamma_3'(u)\le3\qquad(u\in\R).
\]
\item The distance from $U_\nu$ to the complement of $U_\nu^*$ and the
distance from $U_\nu^*$ to the complement of $U_\nu^{**}$ are at least
$2\cdot10^5/T_{\min}$. For each coordinate $j$ the sets
\[
 \gamma_j(U_\nu^{**})+\Big[-\frac{100}{\beta_jT_{\min}},
 \frac{100}{\beta_jT_{\min}}\Big]
\]
belonging to different arcs are disjoint.
\item $|c_\nu(u,t)|\le1$, and $c_\nu(u,t)=0$ unless $u\in U_\nu$.
\end{enumerate}
For $T\le t<2T$ let $P_{j,u,t}$ be the Fourier multiplier operator with symbol
\[
 \varphi_j\big(\beta_jt(\xi-\gamma_j(u))-b_j\big),\qquad
 (b_1,b_2,b_3)=(\sigma,0,-\beta\sigma),
\]
as in \eqref{eq:pack}. Then for all Schwartz functions $f_1,f_2,f_3$,
\[
 \bigg|   \sum_{\nu\in \mathcal A_0} \sum_{T\in\mathcal S_\nu}   \int_{\R}\int_T^{2T}\!\!\int_{U_\nu}
 c_\nu(u,t)\prod_{j=1}^3 P_{j,u,t}(f_j)(x)\,du\,dt\,dx\bigg|
 \le C\prod_{j=1}^3\|f_j\|_{L^{p_j}(\R)} .
\]
The constant $C$ depends only on $p_1,p_2,p_3$ and on
$\max_{1\le j\le3}\max_{0\le k\le3}\|\varphi_j^{(k)}\|_{L^\infty}$, on which its dependence
is at most polynomial. In particular, it does not depend on the number of
arcs, on the number of scales, or on the numbers $\beta$.
\end{theorem}

The forms \eqref{eq:model} obtained above satisfy these hypotheses: (1) is
\eqref{eq:slope} for the extended curves, and (2) was arranged in this
subsection. The bounds \eqref{eq:derivatives} and the restriction
$T\ge C_0/l_\nu$ were needed only in the reduction to \eqref{eq:model} and are
not used in the proof of the theorem.

We prove this theorem in Sections~\ref{sec:packing}--\ref{sec:sum}.
The preceding reduction then establishes the positive assertion of Theorem~\ref{th:main};
the rapid decay of the Fourier coefficients absorbs the polynomial
dependence on the cutoff seminorms.

\section{Dyadic Carleson moments}\label{sec:packing}

We recall the moment bound needed for the selected tops and for the estimates on one tree.

\begin{lemma}[Dyadic Carleson moments]\label{lem:carlesonmoments}
Let $I$ be dyadic and let $a_J\ge0$ be coefficients indexed by
dyadic subintervals of $I$, with
$\sum_{J\in\D,\ J\subseteq K}a_J|J|\le B|K|$ for every dyadic $K\subseteq I$. The least such $B$ is called the \emph{Carleson constant}. If $N=\sum_{J\in\D,\ J\subseteq I}a_J\chi_J$, then
\[
 \int_I N(x)^v\,dx
 \le C_v B^{v-1}\sum_{\substack{J\in\D\\J\subseteq I}}a_J|J|,
 \qquad 1\le v<\infty.
\]
In particular, $\|N\|_{L^v(I)}\le C_v B|I|^{1/v}$.
\end{lemma}
\begin{proof}
First suppose that only finitely many coefficients $a_J$ are nonzero and expand $N^n$ for a positive integer $n$. The intervals in each
nonzero product form a chain, so
\[
 \int_I N^n\,dx\le n!\!
 \sum_{\substack{J_1,\ldots,J_n\in\D\\I\supseteq J_1\supseteq\cdots\supseteq J_n}}
 a_{J_1}\cdots a_{J_n}|J_n|
 \le n!B^{n-1}\sum_{\substack{J\in\D\\J\subseteq I}}a_J|J|.
\]
The second inequality follows by summing first in $J_n$, then in
$J_{n-1}$, and so on, using the Carleson condition each time.
For real $v\ge1$ interpolate between consecutive integral
moments by H\"older's inequality. Infinite sums follow by monotone
convergence from finite sums.
\end{proof}

For an interval $J$ put
\[
 \mu_J(x)=(1+|x-c(J)|/|J|)^{-2}.
\]
For nonnegative coefficients $a_J$ on dyadic intervals we have
\begin{equation}\label{eq:carleson-weight}
 \Big\|\sum_{J\in\D} a_J\mu_J\Big\|_{L^v(\R)}
 \lesssim_v \Big\|\sum_{J\in\D} a_J\chi_J\Big\|_{L^v(\R)},
 \qquad 1\le v<\infty.
\end{equation}
Indeed, for $g\ge0$, summing over concentric dilates of $J$ gives
$\int_{\R}\mu_J g\,dx\lesssim\int_J M(g)\,dx$.
For $v>1$, multiply by $a_J$, sum in $J$ and use duality and the
maximal theorem in $L^{v'}$. For $v=1$ integrate directly, using
$\int_{\R}\mu_J\,dx=2|J|$.

\section{Maximal partial sums on a tree}\label{sec:primitive}

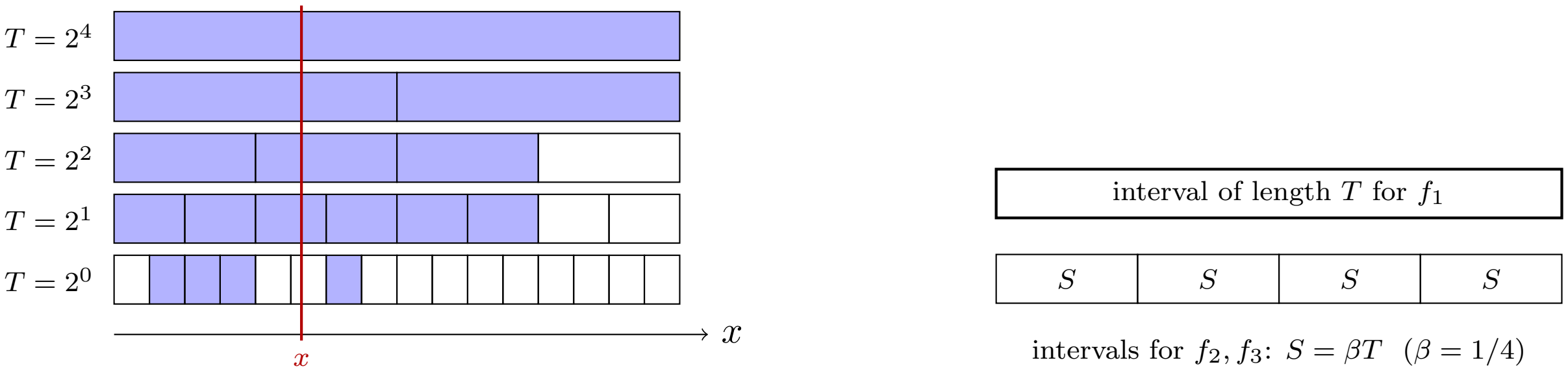
\begin{figure}[t]
\centering
\begin{tikzpicture}[x=0.36cm,y=0.62cm]
 \foreach \r/\a in {4/0, 3/0,3/8, 2/0,2/4,2/8, 1/0,1/2,1/4,1/6,1/8,1/10,
                    0/1,0/2,0/3,0/6}
   \fill[blue!30] (\a,\r) rectangle ({\a+2^\r},{\r+0.8});
 \foreach \r in {0,...,4}{
   \pgfmathtruncatemacro{\n}{16/2^\r-1}
   \foreach \i in {0,...,\n}
     \draw ({\i*2^\r},\r) rectangle ({(\i+1)*2^\r},{\r+0.8});
   \pgfmathtruncatemacro{\T}{2^\r}
   \node[font=\scriptsize,left] at (-0.2,\r+0.4) {$T=2^{\r}$};
 }
 \draw[->] (0,-0.5)--(16.8,-0.5) node[right]{$x$};
 \draw[red!70!black,thick] (5.3,-0.6)--(5.3,4.9);
 \node[red!70!black,font=\scriptsize,below] at (5.3,-0.6) {$x$};
\end{tikzpicture}
\hfill
\begin{tikzpicture}[x=0.36cm,y=0.62cm]
 \draw[thick] (0,2) rectangle (16,2.8);
 \node[font=\scriptsize] at (8,2.4) {interval of length $T$ for $f_1$};
 \foreach \i in {0,...,3}
   \draw (4*\i,0.6) rectangle (4*\i+4,1.4);
 \node[font=\scriptsize] at (2,1.0) {$S$};
 \node[font=\scriptsize] at (6,1.0) {$S$};
 \node[font=\scriptsize] at (10,1.0) {$S$};
 \node[font=\scriptsize] at (14,1.0) {$S$};
 \node[font=\scriptsize,align=center] at (8,-0.2) {intervals for $f_2,f_3$: $S=\beta T$ \ ($\beta=1/4$)};
\end{tikzpicture}
\caption{Left: sets $E_T\subseteq I$ that are unions of dyadic intervals of
length $T$ (row $T$, shaded), with the property that at every point $x$
the scales $T$ with $x\in E_T$ form an interval; at the marked point
these are $T=2,4,8,16$. Membership changes at most twice in each column. This
bounds the smoothing errors in Lemma~\ref{lem:primitive} and the
boundary terms in Lemma~\ref{lem:canonical}. Right: at a fixed scale,
the dyadic intervals of the first coordinate have length $T$ and those of the second and third coordinates have length $S=\beta T$.}
\label{fig:scales}
\end{figure}

The following lemma allows the endpoints of a sum over scales to depend
on the spatial point. The structure of these sets of scales is used
only to estimate the error introduced by smoothing their characteristic
functions; see Figure~\ref{fig:scales}.

\begin{boundarylemma}
Let $I$ be dyadic and let $\mathcal S$ be a finite interval of dyadic lengths not exceeding $|I|$. Suppose, for $s\in\mathcal S$, that $E_s\subseteq I$ is a union of dyadic
intervals of length $s$, and that at almost every $x$ the lengths
with $x\in E_s$ form an interval of consecutive dyadic lengths.
Put $e_s=\chi_{E_s}$ and set $e_s=0$ for all dyadic $s\notin\mathcal S$.
At each length $s\in\mathcal S$, call $J\subseteq I$ of length $s$ a boundary
interval if it is adjacent to an endpoint at which some $e_U$ with
$U\ge s$ changes; count $J$ once for each such endpoint. Let
$\mathcal M$ be the resulting collection, with multiplicities. Then
\begin{equation}\label{eq:primitive-boundary}
 \sum_{\substack{J\in\mathcal M\\J\subseteq Q}}|J|
 \le20|Q|\qquad(Q\subseteq I\text{ dyadic}).
\end{equation}

Moreover, let $\rho$
be a nonnegative Schwartz function of integral one,
$\rho_s(x)=s^{-1}\rho(x/s)$ and, on each dyadic interval of
length $s\in\mathcal S$ in $I$, let $c_s$ be the supremum there of
$|e_s-\rho_s*e_s|$, with $c_s=0$ off $I$. Then we have
\[
 \Big\|\sum_{s\in\mathcal S} c_s\Big\|_{L^p(I)}
 \lesssim_{\rho,p}|I|^{1/p},\qquad 1\le p<\infty.
\]
\end{boundarylemma}
\begin{proof}
Set $d_U=e_U-e_{2U}$ for all dyadic $U\le |I|$. The interval
property gives $\sum_{\substack{U\in2^\Z\\U\le |I|}}|d_U|\le2$ pointwise almost everywhere,
each $d_U$ is constant on intervals of length $U$, and
$e_s=\sum_{\substack{U\in2^\Z\\s\le U\le|I|}}d_U$ for $s\in\mathcal S$. If $J$ of length $s$ is a boundary interval
at endpoint $a$, some $d_U$ with $U\ge s$ changes across $a$,
so $a$ is an endpoint of an interval $K$ of length $U$ with
$|d_U|=1$ on $K$. Associate the occurrence of $J$ with one such
$K$. For $J\subseteq Q$, first consider occurrences for which $a$ is in
the interior of $Q$. Since $a$ is an endpoint of a dyadic interval
of length $U$, necessarily $U<|Q|$, and both intervals of length $U$
adjacent to $a$ lie in $Q$. Thus $K\subseteq Q$. A fixed $K$ accounts
for occurrences at its two endpoints, at most two adjacent intervals
at each endpoint and each length $s\le U$. Their total length is at
most $4\sum_{\substack{s\in2^\Z\\s\le U}}s\le8|K|$. Hence these occurrences contribute
at most $8\int_Q\sum_{\substack{U\in2^\Z\\U\le |I|}}|d_U|\,dx\le16|Q|$.
At the two endpoints of $Q$ there are at most two adjacent intervals
contained in $Q$ at each length $s\le|Q|$, with one occurrence per
endpoint. Their total contribution is at most
$2\sum_{\substack{s\in2^\Z\\s\le|Q|}}s\le4|Q|$. This proves
\eqref{eq:primitive-boundary}.

For $s\in\mathcal S$ and $x,x'$ in the same length-$s$ interval, the difference
$|e_s(x')-e_s(y)|$ is bounded by the number of jump endpoints
of $e_s$ between $x'$ and $y$. Integrating against $\rho_s(x'-y)$,
the contribution of an endpoint $a$ is
$O_\rho((1+|x'-a|/s)^{-4})$. Choose one adjacent interval
$J\subseteq I$ for each such endpoint; these are among the
boundary intervals of length $s$. Since $|x-x'|\le s$, we obtain
\[
 c_s(x)\lesssim_\rho
 \sum_{\substack{J\in\mathcal M\\|J|=s}}
     (1+|x-c(J)|/s)^{-4}.
\]
Summing in $s$ and using \eqref{eq:carleson-weight}, followed by
Lemma~\ref{lem:carlesonmoments} with \eqref{eq:primitive-boundary}, gives
\[
 \Big\|\sum_{s\in\mathcal S} c_s\Big\|_{L^p(I)}
 \lesssim_\rho \Big\|\sum_{J\in\mathcal M}\mu_J\Big\|_{L^p(\R)}
 \lesssim_{\rho,p}\Big\|\sum_{J\in\mathcal M}\chi_J\Big\|_{L^p(I)}
 \lesssim_{\rho,p}|I|^{1/p}.
\]
All constants are independent of the number of lengths.
\end{proof}

\begin{lemma}\label{lem:primitive}
Let $I$ be a dyadic interval and let $T$ run through a finite set $\mathcal S$ of
consecutive dyadic scales with $T\leq |I|$. For each $T$ let
$E_T\subseteq I$ be a union of dyadic intervals of length $T$. Suppose
that for almost every $x$ the set of scales $T$ with $x\in E_T$ is an
interval of consecutive dyadic scales, possibly empty. Let $F_T$ be
Schwartz functions with
\[
   \supp\widehat F_T
   \subseteq \{\xi: 3/10\leq T|\xi|\leq 2\}.
\]
Let $A_T=0$ off $E_T$, and on each dyadic interval
$J\subseteq E_T$ of length $T$ let
\[
 A_T|_J=\sup_{y\in J}\sup_{z\in\mathbb R}
       \frac{|F_T(z)|}{(1+|z-y|/T)^3}.
\]
If, for every dyadic $Q\subseteq I$,
\begin{equation}\label{eq:primitive-carleson}
 \sum_{\substack{T\in\mathcal S\\T\le |Q|}}\int_Q A_T(x)^2\,dx\leq B^2|Q|,
\end{equation}
then, for $2\leq p<\infty$,
\begin{equation}\label{eq:primitive-max}
 \Big\|\sup_{0<s\leq t}
   \Big|\sum_{\substack{T\in\mathcal S\\s\le T\le t}}\chi_{E_T}F_T\Big|
 \Big\|_{L^p(I)}
 \lesssim_p B\, |I|^{1/p}.
\end{equation}
The same conclusion holds if all the frequency supports are translated
by a common frequency.
\end{lemma}

\begin{proof}
Multiplication of all $F_T$ by a common character reduces the last
assertion to the case stated.

By Lemma~\ref{lem:carlesonmoments} applied with $a_J$ equal to
the constant value of $A_{|J|}^2$ on $J$ if $J\subseteq I$ and $|J|\in\mathcal S$, and zero otherwise, using
\eqref{eq:primitive-carleson}, we obtain the first bound below. The
second follows by taking $Q$ of length $T$ in
\eqref{eq:primitive-carleson}:
\begin{equation}\label{eq:AT}
 \Big\|\sum_{T\in\mathcal S} A_T^2\Big\|_{L^{p/2}(I)}
 \lesssim_p B^2 |I|^{2/p},\qquad \sup_{T\in\mathcal S}\|A_T\|_{L^\infty}\leq B.
\end{equation}

\emph{Step 1: smoothing.} Take a nonzero Schwartz function whose Fourier
transform is supported in $[-1/40,1/40]$, and let $\rho$ be its squared
modulus, normalized to have integral one. Thus $\rho\ge0$ and
$\widehat\rho$ is supported in $[-1/20,1/20]$. Let
$\rho_T(x)=T^{-1}\rho(x/T)$ and set
\[
 e_T=\chi_{E_T},\qquad m_T=\rho_T*e_T,\qquad G_T=m_T F_T.
\]
Then $\widehat G_T$ is supported in $\{1/4\leq T|\xi|\leq 41/20\}$.
Indeed, $\widehat m_T(\xi)=\widehat\rho(T\xi)\widehat e_T(\xi)$ is
supported in $|T\xi|\le1/20$. Since multiplication by $m_T$ in the
spatial variable gives convolution by $\widehat m_T$ in the frequency
variable, the lower and upper endpoints of the annulus for $F_T$ change
by at most $1/20$. For
$y\in E_T$ we have
$$
|F_T(x)|\le A_T(y)(1+|x-y|/T)^3 ,
$$
 and $A_T=0$ off
$E_T$. By the Cauchy--Schwarz inequality with respect to the probability
measure $\rho_T(x-y)\,dy$,
\[
 |G_T(x)|^2\leq
 \int_{\mathbb R}\rho_T(x-y)(1+|x-y|/T)^6 A_T(y)^2\,dy
 \leq C\,(\kappa_T*A_T^2)(x),
\]
where $\kappa_T(z)=T^{-1}(1+|z|/T)^{-3}$.
The rapid decrease of $\rho$ was used here to bound
$\rho_T(x-y)(1+|x-y|/T)^6$ by $C\kappa_T(x-y)$.
For $T\in\mathcal S$ and $|J|=T$ the coefficient $a_J$ is the value of $A_T^2$ on $J$, as above.
Since $\int_J\kappa_T(x-y)\,dy\lesssim\mu_J(x)$, we have
$\kappa_T*A_T^2\lesssim\sum_{\substack{J\in\D\\|J|=T}}a_J\mu_J$.
Thus \eqref{eq:carleson-weight} with $v=p/2$ and \eqref{eq:AT} give
\begin{equation}\label{eq:GT-square}
 \Big\|\sum_{T\in\mathcal S} |G_T|^2\Big\|_{L^{p/2}(\R)}
 \lesssim_p \Big\|\sum_{T\in\mathcal S} A_T^2\Big\|_{L^{p/2}(I)}
 \lesssim_p B^2 |I|^{2/p},\qquad 2\le p<\infty .
\end{equation}
\emph{Step 2: maximal partial sums of the smoothed terms.}

Let $G=\sum_{T\in\mathcal S} G_T$ and $V=(\sum_{T\in\mathcal S}|G_T|^2)^{1/2}$.
For any fixed annulus $c\le T|\xi|\le C$ containing the supports
of $\widehat G_T$, the Littlewood--Paley inequality and duality give
\begin{equation}\label{eq:annular-synthesis}
 \|G\|_{L^p(\R)}\lesssim_p\|V\|_{L^p(\R)}.
\end{equation}
Indeed, take a fixed real even smooth cutoff $\chi$ of compact support
away from zero, equal to one on $c\le|\xi|\le C$. If $R_T$ is the
multiplier with symbol $\chi(T\xi)$, then
$\langle G_T,h\rangle=\langle G_T,R_T(h)\rangle$. Cauchy--Schwarz in $T$,
H\"older's inequality and the Littlewood--Paley square function
estimate for $(R_T(h))_T$ in $L^{p'}$ give \eqref{eq:annular-synthesis}.
The implied constant may depend on the fixed annulus.
Let $\Psi$ be a Schwartz function with $\widehat\Psi$ smooth, equal to
one on $[-41/20,41/20]$ and vanishing outside $(-4,4)$, and write
$\Psi_U(x)=U^{-1}\Psi(x/U)$. For a dyadic $U$ we have
\[
 \Psi_U*G=\sum_{\substack{T\in\mathcal S\\T\ge U}}G_T+
 \sum_{\substack{T\in\mathcal S\\U/16<T<U}}\Psi_U*G_T .
\]
Indeed, $\widehat\Psi(U\xi)=1$ on the support of $\widehat G_T$ if $T\ge U$,
and it vanishes there if $T\le U/16$ since $U|\xi|\ge U/(4T)\ge4$.
There are at most three scales in the second sum. As $|G_T|\le V$,
the Schwartz decay of $\Psi$ bounds each of its summands by $C M(V)$,
and $|\Psi_U*G|\lesssim M(G)$. Hence
\[
 \sup_{U\ \mathrm{dyadic}}\Big|\sum_{\substack{T\in\mathcal S\\T\ge U}}G_T\Big|
 \lesssim M(G)+M(V).
\]
Any partial sum over a finite interval of dyadic scales is the
difference of two such sums. The maximal theorem,
\eqref{eq:annular-synthesis} and \eqref{eq:GT-square} therefore give
\begin{equation}\label{eq:primitive-smoothed}
 \Big\|\sup_{0<s\leq t}
       \Big|\sum_{\substack{T\in\mathcal S\\s\le T\le t}}G_T\Big|\Big\|_{L^p(\R)}
 \lesssim_p \|V\|_{L^p(\R)}
 \lesssim_p B|I|^{1/p}.
\end{equation}

\emph{Step 3: the smoothing error.}
Let $c_T$ be the supremum on each length-$T$ interval in $I$
of $|e_T-m_T|$, with $c_T=0$ outside $I$. By the second assertion of the
boundary lemma,
$\|\sum_{T\in\mathcal S} c_T\|_{L^p(I)}\lesssim_p |I|^{1/p}$.

\emph{Step 4: conclusion.} Fix $x\in I$ outside a null set, and let
$0<s\le t$. The scales $T\in[s,t]$ with $x\in E_T$ form an interval
$[s',t']$ of consecutive scales (if it is empty there is nothing to
prove). Then
\[
 \sum_{\substack{T\in\mathcal S\\s\le T\le t}}\chi_{E_T}(x)F_T(x)=\sum_{\substack{T\in\mathcal S\\s'\le T\le t'}}F_T(x)
 =\sum_{\substack{T\in\mathcal S\\s'\le T\le t'}}G_T(x)+\sum_{\substack{T\in\mathcal S\\s'\le T\le t'}}(F_T(x)-G_T(x)).
\]
For $T\in\mathcal S\cap[s',t']$ we have $x\in E_T$, so $|F_T(x)|\le A_T(x)\le B$ and
\[
 |F_T(x)-G_T(x)|=|F_T(x)|\,|e_T(x)-m_T(x)|\le B\,c_T(x).
\]
Consequently
the left side of \eqref{eq:primitive-max} is at most the left side of
\eqref{eq:primitive-smoothed} plus $B\|\sum_{T\in\mathcal S} c_T\|_{L^p(I)}$.
Both together are bounded by $C_p B|I|^{1/p}$, and the lemma follows.
\end{proof}

\section{The term with two low frequency factors}\label{sec:canonical}

We now treat the cancellation needed when the second and third factors are both low
frequency cutoffs. All dyadic intervals in this section belong to $\D$.
In this section an interval of length $s$ is always understood to be a dyadic interval of length $s$.

\begin{lemma}\label{lem:canonical}
Let $I$ be a dyadic interval and $0<\beta\leq 1$. Let $T$ run over a
finite set $\mathcal S$ of consecutive dyadic scales such that $S_T=\beta T$ is
dyadic and $S_T\leq |I|$. For each $T$ let $E_T\subseteq I$ be a union
of intervals of length $S_T$. Suppose that
\[
 \mathcal A(x)=\{T\in\mathcal S:\ x\in E_T\}
\]
is an interval of consecutive dyadic scales, possibly empty, for almost
every $x$. Let $E=\bigcup_{T\in\mathcal S} E_T$ and $E_T^\sharp=E_T\cap E_{2T}$, where missing
sets are understood to be empty.

Let $F_T,G_T,H_T$ be continuously differentiable functions on the line,
and suppose that the second and third factors satisfy
\[
 G_T-G_{2T}=S_T\,B_T',\qquad H_T-H_{2T}=S_T\,C_T'
\]
for some continuously differentiable functions $B_T,C_T$, whenever both
$T$ and $2T$ occur. For instance, if $G_T$ is the Fourier cutoff of a
function $g$ with multiplier $m(S_T\xi)$, where $m$ is smooth, compactly
supported and constant near zero, then we may take for $B_T$ the cutoff
of $g$ with multiplier
\[
 b(S_T\xi),\qquad b(\eta)=\frac{m(\eta)-m(2\eta)}{2\pi i \eta};
\]
note that $b$ is smooth and vanishes near zero. The same construction
applies to $H_T$.

For $x\in E$ let $W_1(x)$ be a common majorant of
\[
 \sup_{\substack{\emptyset\ne \mathcal J\subseteq\mathcal A(x)\\
                   \mathcal J\ \text{an interval}}}
 \ \sup_{|y-x|\leq S_{\min\mathcal J}}
       \Big|\sum_{U\in\mathcal J} F_U(y)\Big|
 \qquad\text{and}\qquad
 \Big(\sum_{T\in\mathcal A(x)}|T F_T'(x)|^2\Big)^{1/2}.
\]
For $(V_T,R_T,W)=(G_T,B_T,W_2)$ and for $(V_T,R_T,W)=(H_T,C_T,W_3)$ let
$W(x)$ be a common majorant of
\[
 \sup_{T\in\mathcal A(x)}\ \sup_{|y-x|\leq S_T}|V_T(y)|,\qquad
 \Big(\sum_{T\in\mathcal A(x)} |S_T V_T'(x)|^2\Big)^{1/2},\qquad
 \Big(\sum_{\substack{T\in\mathcal S\\x\in E_T^\sharp}}\ \sup_{|y-x|\leq S_T}|R_T(y)|^2\Big)^{1/2}.
\]
Then there is a nonnegative function $N$, a sum of characteristic
functions of dyadic subintervals of $I$ depending only on the sets $E_T$
and the scales, such that
\begin{equation}\label{eq:canonical-N}
 \|N\|_{L^q(I)}\leq C_q |I|^{1/q}\qquad (1\leq q<\infty)
\end{equation}
and
\begin{equation}\label{eq:canonical-bound}
 \Big|\sum_{T\in\mathcal S}\int_{E_T} F_T(x)\,G_T(x)\,H_T(x)\,dx\Big|
 \leq C\int_E W_1(x)\,W_2(x)\,W_3(x)\,(1+N(x))\,dx .
\end{equation}
The constants are independent of $\beta$ and of the number of scales.
\end{lemma}

\begin{proof}
To verify the formula for $B_T$, note that the multiplier of $S_TB_T'$
is $2\pi iS_T\xi\, b(S_T\xi)=m(S_T\xi)-m(2S_T\xi)$, which is the
multiplier of $G_T-G_{2T}$ since $S_{2T}=2S_T$.

Let $Y_T=G_T H_T$ for $T\in\mathcal S$ and $P_T(x)=\sum_{\substack{U\in\mathcal S\\U\ge T}}\chi_{E_U}(x)F_U(x)$ for every dyadic $T>0$, so
that $\chi_{E_T}F_T=P_T-P_{2T}$ for $T\in\mathcal S$. Fix $x\in E$, and let
$T_-(x)=\min\mathcal A(x)$ and $T_+(x)=\max\mathcal A(x)$; thus $P_T(x)=0$
for $T>T_+(x)$. Summation by parts gives
\[
 \sum_{T\in\mathcal A(x)}(P_T-P_{2T})Y_T
 =P_{T_-(x)}Y_{T_-(x)}+\sum_{\substack{T\in\mathcal A(x)\\T<T_+(x)}}P_{2T}(Y_{2T}-Y_T).
\]
For $T\in\mathcal A(x)$, the condition $T<T_+(x)$ is equivalent to $x\in E_T^\sharp$. Hence
\[
 \sum_{T\in\mathcal S}\chi_{E_T}F_TY_T
 =\chi_E\, P_{T_-(x)}Y_{T_-(x)}
       +\sum_{\substack{T\in\mathcal S\\2T\in\mathcal S}} \chi_{E_T^\sharp}P_{2T}(Y_{2T}-Y_T),
\]
where the first term on the right is understood to be zero off $E$. At
$x\in E$, $P_{T_-(x)}(x)$ is the sum of $F_U(x)$ over the interval
$\mathcal A(x)$, so $|P_{T_-(x)}(x)|\le W_1(x)$, while
$|G_{T_-(x)}(x)|\le W_2(x)$ and $|H_{T_-(x)}(x)|\le W_3(x)$. Thus the
integral of the first term is bounded by $\int_E W_1 W_2 W_3\,dx$.

For the other terms we use
\[
 Y_{2T}-Y_T=G_{2T}(H_{2T}-H_T)+(G_{2T}-G_T)H_T
 =-S_T\big(B_T' H_T+G_{2T} C_T'\big).
\]
For $U\ge2T$ the set $E_U$ is a union of intervals of length $S_U\ge S_{2T}$,
which are unions of intervals of length $S_T$. Hence, on the interior of
every interval $J\subseteq E_T^\sharp$ of length $S_T$, all characteristic functions
appearing in $P_{2T}$ are constant, and $P_{2T}$ is continuously
differentiable there. We integrate by parts on each such $J$, moving the
derivative from $B_T$ and $C_T$, and we use the one-sided limits of
$P_{2T}$ at the endpoints of $J$.
More precisely, the expression to be estimated on $J$ is
\begin{align*}
  -S_T\int_J P_{2T}(B_T'H_T+G_{2T}C_T')\,dx 
 &=S_T\int_J P_{2T}'(B_TH_T+G_{2T}C_T)\,dx\\
 &\quad+S_T\int_J P_{2T}(B_TH_T'+G_{2T}'C_T)\,dx\\
 &\quad-S_T\big[P_{2T}(B_TH_T+G_{2T}C_T)\big]_{\partial J}.
\end{align*}
The bracket denotes the value at the right endpoint minus the value at
the left endpoint, using the limits from inside $J$. Summing the first
two integrals over the intervals $J\subseteq E_T^\sharp$ gives the
interior terms below; the last line gives the boundary terms.

\emph{Interior terms.} At points of $E_T^\sharp$ away from all grid endpoints,
\[
 S_T|P_{2T}'(x)|
 \leq\sum_{\substack{U\ge2T\\U\in\mathcal A(x)}}\beta T|F_U'(x)|
 =\beta\sum_{\substack{j\in\Z,\ j\ge1\\2^jT\in\mathcal A(x)}}
        2^{-j}\big|(2^jT) F_{2^jT}'(x)\big|.
\]
By Minkowski's inequality in $\ell^2$ and $\sum_{j=1}^{\infty}2^{-j}=1$,
\[
 \Big(\sum_{\substack{T\in\mathcal S\\x\in E_T^\sharp}}|S_T P_{2T}'(x)|^2\Big)^{1/2}
 \leq\beta\Big(\sum_{U\in\mathcal A(x)}|UF_U'(x)|^2\Big)^{1/2}
 \le\beta W_1(x).
\]
Hence, by the Cauchy--Schwarz inequality in $T$, the terms in which the
derivative falls on $P_{2T}$ have total integrand bounded by
(using $|H_T|\le W_3$ and $|G_{2T}|\le W_2$ on $E_T^\sharp$)
\[
 \Big(\sum_{\substack{T\in\mathcal S\\x\in E_T^\sharp}}|S_TP_{2T}'|^2\Big)^{1/2}
 \Big[W_3\Big(\sum_{\substack{T\in\mathcal S\\x\in E_T^\sharp}}|B_T|^2\Big)^{1/2}
 +W_2\Big(\sum_{\substack{T\in\mathcal S\\x\in E_T^\sharp}}|C_T|^2\Big)^{1/2}\Big]
 \le 2\beta W_1W_2W_3 .
\]
When the derivative falls on $H_T$, we use $|P_{2T}(x)|\leq W_1(x)$ for
$x\in E_T^\sharp$ (the sum defining $P_{2T}(x)$ runs over the scales $U\in\mathcal A(x)$ from $2T$ to $T_+(x)$), the Cauchy--Schwarz inequality, and
\[
 \sum_{\substack{T\in\mathcal S\\x\in E_T^\sharp}}|B_T(x)||S_TH_T'(x)|\le W_2(x)W_3(x).
\]
When the derivative falls on $G_{2T}$, we argue in the same way, using
$S_T=S_{2T}/2$ and $2T\in\mathcal A(x)$ for $x\in E_T^\sharp$. This proves the
desired estimate for the interior terms.

\emph{Boundary terms.} Let $e$ be an endpoint of the grid of length
$S_T$. If every $E_U$ with $U\geq T$ has the same membership on both
sides of $e$, then $\chi_{E_T^\sharp}$ and the list of summands defining
$P_{2T}$ agree on the two sides; since the functions $F_U,B_T,C_T,G_{2T},
H_T$ are continuous, the two boundary contributions at $e$ cancel. For every remaining endpoint $e$, each interval $J$ of the grid of length $S_T$ which is adjacent to $e$ and contained in $E_T^\sharp$ is called a \emph{boundary interval}; it is counted once for each such endpoint and each such scale. For almost
every $x\in J$ the one-sided value $P_{2T}(e;J)$ from $J$ is the sum of
$F_U(e)$ over an interval of scales in $\mathcal A(x)$ with smallest element $2T$. Since $|x-e|\leq S_T\le S_{2T}$, the absolute value of the
boundary term from this side is at most
\[
 S_T |P_{2T}(e;J)|
       \big(|B_T(e)H_T(e)|+|G_{2T}(e)C_T(e)|\big)
 \leq 2 S_T W_1(x)W_2(x)W_3(x).
\]
Averaging this estimate over $x\in J$ and using $|J|=S_T$, we bound the
boundary term by $2\int_JW_1W_2W_3\,dx$. This proves
\eqref{eq:canonical-bound} with $N=2\sum_{J\in\mathcal M}\chi_J$, where
$\mathcal M$ is the collection of boundary intervals, counted with
multiplicity.

\emph{The bound for $N$.}
Relabel the sets $E_T$ by the dyadic lengths $s=S_T=\beta T$.
The collection of boundary intervals used in this proof is a
subcollection, with multiplicities, of the collection in
\eqref{eq:primitive-boundary}: an endpoint is counted only if
some $E_U$ with $U\ge T$ changes there and the adjacent interval
is contained in $E_T^\sharp$. Thus its Carleson constant is
at most $20$. Applying Lemma~\ref{lem:carlesonmoments} with
weights twice the multiplicities gives \eqref{eq:canonical-N}
for $N$, with Carleson constant at most $40$.

\end{proof}

\section{Direct selection of trees}\label{sec:transfer}

In this section we select, for a fixed function $f=f_j$, trees whose
removal makes the remaining wave packets small, and we bound the total length
of their tops. Two features of the selection have antecedents. The
choice of trees according to the position of their top frequencies, carried
out separately on the two sides of the top frequency, goes back to Lacey and
Thiele~\cite{LT1,LT2}. Carleson bounds which are localized to intervals on
which $M_r(f)$ is controlled, and which hold for exponents $r<2$, are at the
center of the embedding theorem of Di~Plinio and Ou~\cite{DO}. See also the
comparison at the end of Section~\ref{sec:halfplane}.

\subsection{Indices, trees and multipliers}\label{sec:indices}
Fix $j\in\{1,2,3\}$ in the finitely truncated model. Write $\gamma=\gamma_j$
and set $s=\beta_j T$ within an arc $\nu$. The properties of the model
used here are as follows. The scales $T$ and $s$ are dyadic,
and $\gamma$ is a monotone diffeomorphism of $\R$ satisfying
\[
 \frac1{2\beta_j}\le |\gamma'|\le\frac3{\beta_j}
\]
on the enlarged arc, including $[u-10^4/t,u+10^4/t]$ whenever
$u\in U_\nu^{**}$ and $T\le t<2T$. The intervals
$\gamma_j(U_\nu^{**})+[-100/(\beta_jT_{\min}),100/(\beta_jT_{\min})]$
are disjoint across arcs in this coordinate. Here $T_{\min}$ is the first
allowed scale of the arc. All $U_\nu^{**}$ are bounded. The derivative may be negative.

Use half-open dyadic intervals in one grid and write $c(L)$ for the center
of $L$. Fix a dyadic initial interval $Q$, a Schwartz function $f$, $1<r<\infty$
and $B_0>0$.
Let $M$ be the uncentered maximal operator and $M_r(f)=(M(|f|^r))^{1/r}$.
Suppose that a collection of dyadic subintervals $L$ of $Q$ with $\inf_L M_r(f)\le B_0$ is given; we call them \emph{admissible}. For each $\nu\in\mathcal A_0$ let $\mathcal L_\nu$ be the collection of admissible intervals with $|L|/\beta_j\in\mathcal S_\nu$. An \emph{index} is a quintuple $\ell=(\nu,T,t,u,L)$, where $\nu\in\mathcal A_0$, $T\in\mathcal S_\nu$, $T\le t<2T$, $u\in U_\nu^{**}$ and $L\in\mathcal L_\nu$ has length $s=\beta_jT$. We say that $\ell$ is an index on $L$. A tree with data $(\nu,J,a)$,
$J\subseteq Q$ dyadic, covers exactly the indices in its arc satisfying
\begin{equation}\label{eq:tree}
 L\subseteq J,\qquad t|u-a|\le10^4 .
\end{equation}
Let $L_j(x,T)$ be the dyadic interval of length $\beta_jT$ containing $x$. The
\emph{covering function} of a tree in the coordinate $j$ is the function of $(\nu,T,x,u,t)$ which
equals one if $(\nu,T,t,u,L_j(x,T))$ is an index covered by the tree, and zero
otherwise. The covering function of a family of trees is the maximum of the covering functions of its
members. Thus to restrict the form \eqref{eq:model} to the indices covered,
or not covered, by a family means to multiply the integrand by its covering function, or
by one minus its covering function.
The \emph{Peetre maximal function} on $L$ (a number for each $L$) of a multiplier operator $\Pi$ is
\[
 \mathcal E_L(\Pi)=\sup_{y\in L,\ z\in\R}
       (1+|z-y|/s)^{-3}|\Pi(f)(z)|.
\]
A \emph{normalized multiplier} about $\xi_0$ is one with smooth symbol $m(s(\xi-\xi_0))$,
where $\|m^{(k)}\|_\infty\le1$ for $0\le k\le3$. For normalized multipliers about $\gamma(a)$ write
$\omega=s(\xi-\gamma(a))$. In coordinate $j$ the multiplier operator $P_{j,u,t}$
has symbol $\varphi_j(\beta_jt(\xi-\gamma(u))-b_j)$, with
$|b_j|\le1$ and $\supp\varphi_j\subseteq[-2\cdot10^{-5},2\cdot10^{-5}]$.
Write $V_L(u,t)=\mathcal E_L(P_{j,u,t})$ and put
\[
 C_\varphi=\max_{1\le j\le 3} C_{\varphi_j}\,,
\]
where $C_{\varphi_j}$ is given by
\begin{equation}\label{def-Dj}
    C_{\varphi_j} = \max\bigg\{1,\,2^3\max_{0\le k\le3}\|\varphi_j^{(k)}\|_\infty\bigg\}.
\end{equation}
Division by $C_\varphi$
normalizes these wave packets in the variable $s(\xi-\gamma(u))$.

\begin{lemma}\label{lem:transfer}
Suppose $1<d<\min(2,r)$ and $d'<q<\infty$, with $d'=d/(d-1)$.
For every $\lambda>0$ there is a finite family $\mathcal W$ of trees
(the union of the two families selected in the proof, one for each side of
the top frequency) with
\begin{equation}\label{eq:direct-cost}
 \sum_{\substack{\mathcal T\in\mathcal W\\ J_{\mathcal T}\subseteq H}}
 |J_{\mathcal T}|\ \lesssim_{d,q}\ (B_0/\lambda)^q |H|
 \qquad(H\subseteq Q\text{ dyadic}).
\end{equation}
Here and below the tops $J_{\mathcal T}$ are counted with multiplicity:
several trees may have the same top interval and different top
frequencies. Call the least constant bounding the left side divided by $|H|$,
uniformly in $H$, the Carleson constant. The indices which are not covered by any tree of $\mathcal W$, called \emph{uncovered}, have the following properties.
\begin{enumerate}
\item For each uncovered index the Peetre maximal functions on $L$ of all normalized multipliers supported in $s|\xi-\gamma(u)|\le100$ are $\lesssim\lambda$.
\item Fix $\nu\in\mathcal A_0$ and $a\in\R$.
For each $L\in\mathcal L_\nu$ with $s=|L|=\beta_jT$ let
$\mathcal D_L(a)$ be the supremum of the Peetre maximal functions
on $L$ of all normalized multipliers supported in
\[
 \{\xi:s|\xi-\gamma(u)|\le100,\quad
 10^{-4}\le s|\xi-\gamma(a)|\le 40000\}
\]
for some uncovered index $(\nu,T,t,u,L)$ with $t|u-a|\le10^4$,
and zero if there is no such index. For every dyadic $H\subseteq Q$,
\[
 \sum_{\substack{L\in\mathcal L_\nu\\L\subseteq H}}|L|\mathcal D_L(a)^2\lesssim\lambda^2|H|.
\]
In particular:
\begin{enumerate}
\item[(a)] Call $L$ \emph{near $a$} if there is an uncovered index
on $L$ with $|u-a|\le5/T$. Let $\mathcal S_L(a)$ be the supremum
of the Peetre maximal functions of normalized multipliers
about $\gamma(a)$ supported in $10^{-4}\le s|\xi-\gamma(a)|\le20$
when $L$ is near $a$, and zero otherwise.
Then $\mathcal S_L(a)\le\mathcal D_L(a)$.
\item[(b)] In the second and third coordinates,
\[
 \int_T^{2T}
 \int_{\substack{u\in U_\nu^{**}\\4<t|u-a|\le10^4\\(\nu,T,t,u,L)\ \mathrm{uncovered}}}
       V_L(u,t)^2\,du\,dt
 \le 2\cdot10^4(\log2) C_\varphi^2\mathcal D_L(a)^2 .
\]
\end{enumerate}
\end{enumerate}
All bounds are independent of the truncations, the number of arcs
and $\beta_j$.
\end{lemma}

\subsection{Saturated collections of wave packets}\label{sec:admissible}
The trees in Lemma~\ref{lem:transfer} are selected by means of the following
notion. Fix $\lambda>0$ and let $\mathfrak I$ be a set of indices; in the proof
it is the set of indices which are not yet covered. Let
$\epsilon\in\{1,-1\}$ and work in the signed frequency coordinate
$\eta=\epsilon\xi$. For an index $\ell$ set
\[
 p_\ell=\epsilon\gamma(u),\qquad
 I_\ell=\epsilon\gamma([u-10^4/t,u+10^4/t]).
\]
Here $I_\ell$ is the closed interval between the two image endpoints.
For a top with signed frequency $\zeta=\epsilon\gamma(a)$, its frequency
condition in \eqref{eq:tree} is exactly $\zeta\in I_\ell$. Moreover
\begin{equation}\label{eq:direct-margin}
 [p_\ell-2500/s,p_\ell+2500/s]\subseteq I_\ell ,
\end{equation}
since $10^4/(2\beta_j t)\ge10^4/(4s)$.

Consider an arc $\nu$, a dyadic interval $J\subseteq Q$ and a number $\tau$ in
the signed frequency coordinate. Take finitely many distinct admissible
intervals $L\subseteq J$. For each of them choose an index
$\ell\in\mathfrak I$ of this arc on $L$, a nonzero Schwartz wave packet $\psi_P$,
and a number $h_P>0$. The letter $P$ stands for these choices and $\mathcal P$ denotes their collection; we write
$L_P=L$, $s_P=|L|$. We require
\begin{align}
 &\tau\in I_\ell,\qquad
 \Omega_P:=\epsilon\,\supp\widehat{\psi_P}\subseteq
 [p_\ell-100/s_P,p_\ell+100/s_P]\cap
 [\tau+10^{-4}/s_P,\tau+40000/s_P], \label{eq:direct-band}\\
 &|\psi_P(x)|\le (1+|x-c(L_P)|/s_P)^{-3},\qquad
 \operatorname{Re}\langle f,\psi_P\rangle\ge h_P s_P ,
 \label{eq:direct-test}
\end{align}
where $\langle f,g\rangle=\int_{\R} f\overline g\,dx$. We call these data a
\emph{saturated collection} at $(\nu,J,\tau)$ if in addition
\begin{equation}\label{eq:direct-charge}
 \sum_{P\in\mathcal P} h_P^2s_P=\lambda^2|J|,\qquad
 \sum_{\substack{P\in\mathcal P\\L_P\subseteq H}}h_P^2s_P\le\lambda^2|H|
 \quad(H\subseteq J\text{ dyadic}).
\end{equation}
In particular $h_P\le\lambda$. The first condition in
\eqref{eq:direct-charge} measures the contribution of a selected tree.
The second controls its spatial concentration.
Thus the Carleson condition with constant $\lambda^2$ holds on every dyadic $H\subseteq J$, and it is saturated, that is, it holds with equality, for $H=J$.

\begin{lemma}\label{lem:stop}
Suppose that a finite collection $\mathcal P$ of wave packets with distinct intervals $L_P\subseteq J$
and with indices in $\mathfrak I$ satisfy \eqref{eq:direct-band} and
\eqref{eq:direct-test} for some $\nu$ and $\tau$, and that
\[
 \sum_{P\in\mathcal P} h_P^2s_P>\lambda^2|J| .
\]
Then there are a dyadic interval $J'\subseteq J$ and a number
$0<\kappa<1$ such that the wave packets with $L_P\subseteq J'$, with $\kappa h_P$
in place of $h_P$, form a saturated collection at $(\nu,J',\tau)$.
\end{lemma}

\begin{proof}
Since there are finitely many wave packets, there is an inclusion-minimal dyadic interval
$J'\subseteq J$ with
\[
 \sum_{\substack{P\in\mathcal P\\L_P\subseteq J'}}h_P^2s_P>\lambda^2|J'| .
\]
Then every proper dyadic subinterval of $J'$ satisfies the second inequality in
\eqref{eq:direct-charge}. Choose $\kappa<1$ so that the first condition in
\eqref{eq:direct-charge} holds on $J'$ for the numbers $\kappa h_P$. The
inequalities on the proper subintervals and the lower bound in
\eqref{eq:direct-test} are preserved when the $h_P$ decrease, and
\eqref{eq:direct-band} does not involve $J$ or $h_P$.
\end{proof}

\begin{proof}[Proof of Lemma~\ref{lem:transfer}]
\emph{Outline.} With each selected tree $\mathcal T$ we associate finitely many wave packets $\psi_P$ and coefficients $h_P>0$, indexed by the finite collection $\mathcal P(\mathcal T)$, for which $\sum_{P\in\mathcal P(\mathcal T)}h_P^2|L_P|$ equals
$\lambda^2$ times the length of the top. Step~1 shows that, as long as one of the two assertions fails, a further tree with such wave packets can be selected. In Step~2 the selection is ordered by the top frequency, separately
on its two sides, and in Step~3 this order is used to separate in space the
wave packets whose frequency supports intersect. To bound the tops, let $X$ be the
largest value, over dyadic intervals $K\subseteq Q$, of the total length of
the tops contained in $K$ divided by $|K|$, and fix a maximizing $K$. Let $G$
be the sum of the wave packets $h_P\psi_P$ of the trees with tops in $K$,
multiplied by a weight adapted to $K$. The pairing of $G$ with $f$
divided by the complex conjugate of that weight is at least $\lambda^2X|K|$. On the other hand, Step~4 gives
$\|G\|_{L^2}\lesssim\lambda X^{1/2}|K|^{1/2}$, Step~5 gives
$\|G\|_{L^w}\lesssim_w\lambda X|K|^{1/w}$ for $2<w<\infty$.
Interpolating with $w=d'(q-2)/(q-d')$ and using the weighted $L^d$ estimate
for $f$ in Step~4 gives $X^{1/q}\lesssim_{d,q}B_0/\lambda$,
which proves \eqref{eq:direct-cost} as shown in Step~6.

\medskip\noindent
\textit{1. How the two assertions lead to saturated collections.}
For a normalized multiplier with symbol $m(s(\xi-\xi_0))$, a pair
$y\in L,z\in\R$ gives a wave packet $\psi$ by setting
\[
 \widehat\psi(\xi)
  =s(1+|z-y|/s)^{-3}\overline{m(s(\xi-\xi_0))}
       e^{-2\pi i z\xi}.
\]
By Plancherel's identity and the definition of the pairing in
\eqref{eq:direct-test},
\[
 \frac{\langle f,\psi\rangle}{s}
 =(1+|z-y|/s)^{-3}\int_{\R}\widehat f(\xi)\,
 m(s(\xi-\xi_0))e^{2\pi i z\xi}\,d\xi
 =(1+|z-y|/s)^{-3}\Pi(f)(z).
\]
Taking the supremum of the absolute value over $y\in L$ and $z\in\R$
gives precisely $\mathcal E_L(\Pi)$. The support of $\widehat\psi$ does
not depend on $y,z$, so the frequency condition is preserved when we
choose a pair approaching the supremum. The symbol in each use below has support of
normalized length at most $200$.
Integrating by parts up to three times gives
\[
 |\psi(x)|\lesssim
 (1+|x-z|/s)^{-3}(1+|z-y|/s)^{-3}
 \lesssim (1+|x-c(L)|/s)^{-3}.
\]
Let $C_1\ge1$ be the constant in the last bound. After dividing $\psi$ by
$C_1$ and multiplying it by a constant of modulus one we obtain
\eqref{eq:direct-test}, with $h_P$ equal to $C_1^{-1}$ times that value. Whenever a supremum of such values is positive, we choose a multiplier and a pair
$(y,z)$ whose value is at least half of it. Thus a positive supremum
$\mathcal V$ on an interval $L$ gives a wave packet for which \eqref{eq:direct-test}
holds with
\begin{equation}\label{eq:direct-hP}
 h_P=\frac{\mathcal V}{2C_1}.
\end{equation}
The constant $C_1$ is absolute.

Suppose that for neither sign is there a saturated collection of wave packets with uncovered indices. We verify the two assertions of the lemma.
\begin{enumerate}
\item For a normalized multiplier supported in $s|\xi-\gamma(u)|\le100$ take $\epsilon=1$ and
$\tau=p_\ell-200/s$. By \eqref{eq:direct-margin} the number $\tau$
is in $I_\ell$, and the whole support has signed distance between
$100/s$ and $300/s$ to its right. Thus \eqref{eq:direct-band} holds.
If the supremum $\mathcal V$ of the Peetre maximal functions on $L$ were larger than
$2C_1\lambda$, then \eqref{eq:direct-hP} would give $h_P^2s_P>\lambda^2|L|$, and Lemma~\ref{lem:stop} with $J=L$ would give a saturated collection consisting of one wave packet. Hence $\mathcal V\le2C_1\lambda$.

\item For fixed $\nu,a$, split the multipliers in the definition of
$\mathcal D_L(a)$ into their two sides about $\gamma(a)$. This
preserves the derivative bounds because the multipliers vanish
near the center. Fix the sign $\epsilon$ and put
$\tau=\epsilon\gamma(a)$. By definition, each multiplier on this
side is associated with an uncovered index $\ell$ for which $\tau\in I_\ell$ and the support condition \eqref{eq:direct-band} holds.
Let $\mathcal V_L$ be the supremum on this side and select on
each $L\in\mathcal L_\nu$ with $\mathcal V_L>0$ a multiplier, an associated index and a wave packet as in \eqref{eq:direct-hP}. Denote the collection of these wave packets by $\mathcal P$.
If
\[
 \sum_{\substack{L\in\mathcal L_\nu\\L\subseteq H}}|L|\mathcal V_L^2>4C_1^2\lambda^2|H|
\]
for some dyadic $H\subseteq Q$, then
$\sum_{P\in\mathcal P,\ L_P\subseteq H}h_P^2s_P>\lambda^2|H|$; Lemma~\ref{lem:stop} with $J=H$
gives a saturated collection. Thus each side has square sum at
most $4C_1^2\lambda^2|H|$ and combining both sides gives the
annular estimate with constant $16C_1^2$.
The same signed value $\tau=\epsilon\gamma(a)$ is used for every interval
in the sum. The uncovered index and the multiplier may vary with the
interval. This is precisely what is permitted in the saturated collection
of Section~\ref{sec:admissible}: the frequency $\tau$ and the arc are fixed,
but there is only one wave packet to choose on each of the distinct
intervals. The two signed suprema add to an upper bound for
$\mathcal D_L(a)$, and their squared sum with factor two gives the
stated constant.

For consequence (a), choose an uncovered index with $|u-a|\le5/T$. Then it satisfies $t|u-a|\le10<10^4$ and
$s|\gamma(u)-\gamma(a)|\le15$. The support of each multiplier
defining $\mathcal S_L(a)$ therefore lies within normalized
distance $35$ of $\gamma(u)$, and its annulus lies in
$[10^{-4},40000]$ in absolute normalized distance from $\gamma(a)$.
For (b), on the Fourier support of the wave packet of a participating
exterior index,
\[
 \frac{2-1-2\cdot10^{-5}}{\beta_j t}
 \le |\xi-\gamma(a)|
 \le \frac{3\cdot10^4+1+2\cdot10^{-5}}{\beta_j t}.
\]
The lower bound uses $t|u-a|>4$. Since $T\le t<2T$ and
$s=\beta_jT$, the normalized support lies in the annulus
$[10^{-4},40000]$, and is within normalized distance $2$ of
$\gamma(u)$. Thus $V_L/C_\varphi\le\mathcal D_L(a)$ there.
The exterior parameter set has $du\,dt$ measure at most
$2\cdot10^4\log2$, proving (b).
In fact, for each $t$ the two intervals in $\{u:4<t|u-a|\le10^4\}$
have total length $2(10^4-4)/t$. Integrating this length over $[T,2T)$
gives $2(10^4-4)\log2$, independently of $T$; restricting to uncovered
indices can only decrease the measure.
\end{enumerate}
It remains to select trees satisfying \eqref{eq:direct-cost} in such a way that afterwards there is no saturated collection of wave packets with uncovered indices.

\medskip\noindent
\textit{2. Ordering the trees.}
First fix $\epsilon=1$. At each step, if there is a saturated collection of wave packets with uncovered indices, let
$\zeta$ be the supremum of all its possible values of $\tau$, over
all arcs and tops. This is finite since the intervals $U_\nu^{**}$ are bounded and
the number of arcs and scales is finite. Choose a saturated collection with
\[
 0\le\zeta-\tau<10^{-4}/(2|Q|).
\]
For its arc $\nu$ and interval $J$ select the tree $\mathcal T$
with these data and $a_{\mathcal T}=\gamma^{-1}(\epsilon\zeta)$.
The wave packets of this saturated collection are called the wave packets \emph{associated} with $\mathcal T$. Write
$\zeta_{\mathcal T}=\zeta$ and $J_{\mathcal T}=J$. For every wave packet $P$ associated with $\mathcal T$ we have
\begin{equation}\label{eq:direct-selected}
 \zeta_{\mathcal T}\in I_\ell,\qquad
 \Omega_P\subseteq
 [\zeta_{\mathcal T}+10^{-4}/(2s_P),\ \zeta_{\mathcal T}+40000/s_P].
\end{equation}
Indeed, since $s_P\le|Q|$ we have $0\le\zeta-\tau<10^{-4}/(2s_P)$. Hence
\[
 \zeta+\frac{10^{-4}}{2s_P}\le\tau+\frac{10^{-4}}{s_P}\qquad\text{and}\qquad
 \tau+\frac{40000}{s_P}\le\zeta+\frac{40000}{s_P},
\]
and the inclusion for $\Omega_P$ follows from \eqref{eq:direct-band}. In
particular $\zeta$ lies between $\tau$ and every point of $\Omega_P$. Now
$\tau\in I_\ell$, the points of $\Omega_P$ belong to $I_\ell$ by
\eqref{eq:direct-margin}, and $I_\ell$ is an interval; therefore
$\zeta\in I_\ell$. This is why the supremum may be used even when it is not
attained.
Since $\zeta\ge\tau$, passing from $\tau$ to $\zeta$ moves the top frequency in the direction of the sets $\Omega_P$.

Remove every index covered by this tree according to \eqref{eq:tree}.
Existence of a saturated collection at any given $\tau$ is monotone under inclusion of the set $\mathfrak I$ of uncovered indices. This set only decreases during the procedure, so the
supremum $\zeta$ cannot increase: the selected $\zeta_{\mathcal T}$
are nonincreasing in the order of selection. After this procedure stops, repeat for $\epsilon=-1$ with the indices that are still uncovered. Covering more indices cannot create a saturated collection of the first sign. We prove a bound for every finite
initial segment of either procedure, which will also imply termination.

\medskip\noindent
\textit{3. Separation for wave packets meeting a common frequency set.}
Work with a single sign. For the $L^2$ estimate separate the
wave packets into $32$ classes by $\log_2 s_P$ modulo $32$. This separation
is made after the trees have been chosen. It does not change the
trees or their covering functions, defined after \eqref{eq:tree}. If two frequency sets meet, their arcs are
the same by the disjointness assumption and \eqref{eq:direct-band}.

Fix a wave packet $P$ associated with a tree $\mathcal T$ in one class. Consider all associated wave packets $R$ of the class such that
\begin{equation}\label{eq:direct-neighbor}
 s_R\le s_P,\qquad \Omega_R\cap\Omega_P\ne\varnothing .
\end{equation}
This includes $P$ itself. We claim the following.
\begin{enumerate}
\item[(i)] The intervals $L_R$ in \eqref{eq:direct-neighbor} are
pairwise disjoint.
\item[(ii)] If $s_R<s_P$, then $L_R\cap J_{\mathcal T}=\varnothing$.
\end{enumerate}
Choose $\eta_R\in\Omega_R\cap\Omega_P$ for each $R$. By \eqref{eq:direct-band}
the set $\Omega_P$ has diameter at most $200/s_P$, so any two of these points
differ by at most $200/s_P$. Let $R_1\ne R_2$ be two wave packets as in
\eqref{eq:direct-neighbor}, coming from trees $\mathcal T_1,\mathcal T_2$ with
signed frequencies $\zeta_1,\zeta_2$ and tops $J_1,J_2$. Write
$s_i=s_{R_i}$, and let $\ell_2$ be the index of $R_2$. We may assume
$s_1\ge s_2$.

\emph{Different lengths.} Suppose that $s_1>s_2$. By
\eqref{eq:direct-selected},
\[
 \zeta_1\ge\eta_{R_1}-\frac{40000}{s_1},\qquad
 \zeta_2\le\eta_{R_2}-\frac{10^{-4}}{2s_2},
\]
and therefore, since $s_1\le s_P$ and $s_1/s_2\ge2^{32}$,
\[
 \zeta_1-\zeta_2\ge\frac{10^{-4}}{2s_2}-\frac{40000}{s_1}-\frac{200}{s_P}
 \ge\frac1{s_1}\big(2^{31}\cdot10^{-4}-40000-200\big)>0,
\]
because $2^{31}\cdot10^{-4}>2\cdot10^5$ and $40000+200=40200$. The inequality is strict,
so $\mathcal T_1\ne\mathcal T_2$: two wave packets of the same tree and the same
class, both satisfying \eqref{eq:direct-neighbor}, cannot have different
lengths. Since the frequencies $\zeta_{\mathcal T}$ are nonincreasing in the
order of selection, $\mathcal T_1$ was selected before $\mathcal T_2$.

\emph{Equal lengths.} Suppose that $s_1=s_2$. If
$\mathcal T_1=\mathcal T_2$, then $L_{R_1}$ and $L_{R_2}$ are distinct dyadic intervals of the same length, because a saturated collection contains at most one wave packet on each interval; hence they are disjoint. If $\mathcal T_1\ne\mathcal T_2$, we
number the wave packets so that $\mathcal T_1$ was selected first; then
$\zeta_1\ge\zeta_2$.

\emph{Disjointness from the earlier top.} In the cases that remain,
$\mathcal T_1$ was selected before $\mathcal T_2$, $\zeta_1\ge\zeta_2$ and
$s_2\le s_1\le s_P$. By \eqref{eq:direct-selected} and \eqref{eq:direct-band},
\[
 \zeta_2\le\zeta_1\le\eta_{R_1}
 \le\eta_{R_2}+\frac{200}{s_P}
 \le p_{\ell_2}+\frac{100}{s_2}+\frac{200}{s_P}
 \le p_{\ell_2}+\frac{300}{s_2} .
\]
Both $\zeta_2$ and $p_{\ell_2}+300/s_2$ belong to the interval
$I_{\ell_2}$, by \eqref{eq:direct-selected} and \eqref{eq:direct-margin}.
Hence $\zeta_1\in I_{\ell_2}$, which means that $\ell_2$ satisfies the
frequency condition in \eqref{eq:tree} for the tree $\mathcal T_1$. The two
trees belong to the same arc, since $\Omega_{R_1}$ and $\Omega_{R_2}$ both
meet $\Omega_P$. If $L_{R_2}$ were contained in $J_1$, then $\ell_2$ would be
covered by $\mathcal T_1$ and would have been removed before $\mathcal T_2$
was selected, a contradiction. Since $|L_{R_2}|=s_2\le s_1\le|J_1|$ and the
intervals are dyadic, it follows that $L_{R_2}\cap J_1=\varnothing$. In
particular $L_{R_2}\cap L_{R_1}=\varnothing$, which completes the proof of (i).

For (ii), take $R_1=P$ and $R_2=R$ with $s_R<s_P$. This is the case of
different lengths, and we have just shown that $L_R$ is disjoint from the
whole top $J_{\mathcal T}$ of the tree containing $P$. We did not
assume that $\Omega_{R_1}$ and $\Omega_{R_2}$ intersect each other; it suffices
that both meet $\Omega_P$.

\medskip\noindent
\textit{4. Localization and the square estimate.}
Take any nonempty finite initial segment $\mathcal F$ for this sign
and set
\begin{equation}\label{eq:direct-X}
 X=\max_{K\subseteq Q\ \mathrm{dyadic}}
 \frac1{|K|}\sum_{\substack{\mathcal T\in\mathcal F\\
                             J_{\mathcal T}\subseteq K}}|J_{\mathcal T}|.
\end{equation}
This maximum is attained, since only the tops and their ancestors up
to $Q$ can have a nonzero sum. We have $X\ge1$, as one sees by taking for
$K$ the top of a tree in $\mathcal F$. Fix a maximizing $K$
and let $\mathcal F_K$ consist of the trees with $J_{\mathcal T}
\subseteq K$. Let $\mathcal P_K$ be the union of $\mathcal P(\mathcal T)$ for $\mathcal T\in\mathcal F_K$, with the wave packets indexed by their trees. Only these wave packets occur below.
Their separation properties persist.
Write
\[
 w_K(x)=1+i\,\frac{x-c(K)}{|K|},\qquad
 \phi_P=w_K\psi_P,\qquad
 G_{\mathcal T}=\sum_{P\in\mathcal P(\mathcal T)}h_P\phi_P,\qquad
 G=\sum_{\mathcal T\in\mathcal F_K}G_{\mathcal T}.
\]
Since $K$ contains the top of a tree of $\mathcal F$, and hence
an admissible interval, choose $x_0\in K$ with $M_r(f)(x_0)\le2B_0$.
Then $M_d(f)(x_0)\le2B_0$ since $d<r$. As $d>1$, integration
over concentric dilates $2^kK$ gives
\begin{equation}\label{eq:direct-local-norm}
 \|f/\overline{w_K}\|_d^d
 \lesssim\sum_{k=0}^{\infty}2^{-kd}\int_{2^kK}|f|^d\,dx
 \lesssim_d B_0^d|K|,
\end{equation}
since $\int_{2^kK}|f|^d\,dx\le (2B_0)^d2^k|K|$ and $d>1$.
Multiplication by $w_K$ differentiates the Fourier transform at
most once, so $\epsilon\,\supp\widehat{\phi_P}\subseteq\Omega_P$.
Since $L_P\subseteq K$, this multiplication reduces the spatial
decay by only one power:
\begin{equation}\label{eq:direct-decay}
 |\phi_P(x)|\lesssim\mu_{L_P}(x),
 \qquad \mu_{L_P}\text{ as in Section~\ref{sec:packing}}.
\end{equation}
Our convention for the pairing gives
$\langle f/\overline{w_K},\phi_P\rangle=\langle f,\psi_P\rangle$.
Using \eqref{eq:direct-test} and \eqref{eq:direct-charge} and
summing over the trees of $\mathcal F_K$, whose tops have total
length $X|K|$, we obtain
\begin{equation}\label{eq:direct-lower}
 \operatorname{Re}\langle f/\overline{w_K},G\rangle
 \ \ge\ \sum_{P\in\mathcal P_K} h_P^2s_P
 =\lambda^2 X|K|.
\end{equation}

We claim
\begin{equation}\label{eq:direct-L2}
 \|G\|_2^2\lesssim\lambda^2 X|K|.
\end{equation}
It suffices to prove this for each of the $32$ classes in Step~3 and
use Cauchy--Schwarz. For a fixed class $\mathcal C\subseteq\mathcal P_K$, put $G_{\mathcal C}=\sum_{P\in\mathcal C}h_P\phi_P$. Expanding the square, we have
\[
 \|G_{\mathcal C}\|_2^2\le\sum_{P,R\in\mathcal C}h_Ph_R|\langle\phi_P,\phi_R\rangle| ,
\]
where both wave packets belong to the fixed class. By Plancherel's identity the
inner product vanishes unless $\Omega_P\cap\Omega_R\ne\varnothing$. By symmetry
it suffices to consider the pairs with $s_R\le s_P$, that is, the pairs in
\eqref{eq:direct-neighbor}.
For these pairs \eqref{eq:direct-decay} gives
\begin{equation}\label{eq:direct-gram}
 |\langle\phi_P,\phi_R\rangle|
 \lesssim s_R(1+|c(L_P)-c(L_R)|/s_P)^{-2}.
\end{equation}
Indeed, for center distance at most $s_P$ use
$\int_{\R}\mu_{L_R}\,dx\lesssim s_R$. For larger distance $b$,
on the part where $|x-c(L_P)|\ge b/2$ use
$\mu_{L_P}\lesssim(s_P/b)^2$, and on its complement use
$\mu_{L_R}\lesssim(s_R/b)^2$ and
$s_P(s_R/b)^2\le s_R(s_P/b)^2$.

For equal lengths, (i) shows that the sum of the right side of
\eqref{eq:direct-gram} over $R$ is $O(s_P)$. The relation is symmetric,
so $2h_Ph_R\le h_P^2+h_R^2$ bounds these terms by
$C\sum_{P\in\mathcal C} h_P^2s_P$.
Indeed for fixed $P$, disjointness of the intervals of equal length in
\eqref{eq:direct-neighbor} and \eqref{eq:direct-gram} yield
\[
 \sum_{\substack{R\in\mathcal C\\R\ \mathrm{as\ in}\ \eqref{eq:direct-neighbor}\\s_R=s_P}}
 |\langle\phi_P,\phi_R\rangle|
 \lesssim\int_{\R}\mu_{L_P}(x)\,dx\lesssim s_P.
\]
The same bound with $P,R$ interchanged estimates the term with $h_R^2$;
the term with $h_P^2$ is estimated directly by this displayed inequality. For strictly shorter $R$, write $J=J_{\mathcal T}$
for the top of $P$. By (i), (ii), and $h_R\le\lambda$,
\begin{align*}
 \sum_{\substack{R\in\mathcal C\\R\ \mathrm{as\ in}\ \eqref{eq:direct-neighbor}\\s_R<s_P}}
 h_R|\langle\phi_P,\phi_R\rangle|
 &\lesssim\lambda\int_{\R\setminus J}\mu_{L_P}(x)\,dx\\
 &\lesssim\lambda s_P
 \left(1+\frac{\operatorname{dist}(c(L_P),J^c)}{s_P}\right)^{-1}.
\end{align*}
For the first inequality, $\mu_{L_P}$ on $L_R$ is comparable to
its value at $c(L_R)$, and the intervals $L_R$ are disjoint and
outside $J$ by (i), (ii). The second inequality follows by
integrating the decay of $\mu_{L_P}$. For each length $s\le|J|$,
the sum of the parenthesized factor to power $-1$ over the
dyadic intervals of length $s$ in $J$ is bounded by
$C\log(2+|J|/s)$, by the harmonic sum from either endpoint.
For example, if $|J|=2^k s$, the centers at length $s$ have distances
$(j+1/2)s$, $0\le j<2^{k-1}$, from the nearer endpoint, with at most
two centers for each such distance. The relevant sum is at most
$2\sum_{j=0}^{2^k-1}(1+j)^{-1}\lesssim k+1$. This uses the decay
of order two in \eqref{eq:direct-decay}, not a stronger decay assumption
on the wave packets.
There is at most one wave packet per interval in the tree.
Multiplying by $h_P\le\lambda$ and summing in $P\in\mathcal P(\mathcal T)\cap\mathcal C$
gives at most
\[
 C\lambda^2\sum_{\substack{s\in2^\Z\\s\le|J|}}s\log(2+|J|/s)
 \lesssim\lambda^2|J|,
\]
since $s$ is dyadic and $\sum_{k=0}^{\infty}2^{-k}(k+1)<\infty$.

Summing in the trees of $\mathcal F_K$, and using
$\sum_{P\in\mathcal C}h_P^2s_P\le\lambda^2X|K|$ in the fixed class for the terms of equal length, proves \eqref{eq:direct-L2} after summing over the $32$ classes. The logarithmic factor at each scale is summable with weight $s$, using the disjointness of the shorter intervals from the entire top $J$.

\medskip\noindent
\textit{5. Higher moments.}
For a single tree $\mathcal T$ with top $J=J_{\mathcal T}$ we claim
\begin{equation}\label{eq:direct-tree}
 \|G_{\mathcal T}\|_{2w}\lesssim_w\lambda |J|^{1/(2w)},
 \qquad 1<w<\infty .
\end{equation}
Remove the common modulation $e^{2\pi i\epsilon\zeta_{\mathcal T}x}$
from $G_{\mathcal T}$ and write
\[
F_s(x)=e^{-2\pi i\epsilon\zeta_{\mathcal T}x}\sum_{\substack{P\in\mathcal P(\mathcal T)\\s_P=s}}h_P\phi_P(x),\qquad s\in2^\Z,\quad s\le|J| .
\]
In particular $F_s=0$ at absent lengths.
By \eqref{eq:direct-selected}, $\widehat F_s$ is supported in
$10^{-4}/(2s)\le|\xi|\le 40000/s$. Applying \eqref{eq:annular-synthesis} to these annuli, with
$c=10^{-4}/2$ and $C=40000$, gives
\[
 \|G_{\mathcal T}\|_{2w}^2
 \lesssim_w \Big\|\sum_{\substack{s\in2^\Z\\s\le |J|}} |F_s|^2\Big\|_w
 \lesssim_w \Big\|\sum_{P\in\mathcal P(\mathcal T)}h_P^2 \mu_{L_P}\Big\|_w .
\]
The second inequality follows from \eqref{eq:direct-decay} and
Cauchy--Schwarz, since there is at most one wave packet per interval and
$\sum_{\substack{L\in\D\\|L|=s}}\mu_L(x)\lesssim1$.

By \eqref{eq:carleson-weight} and Lemma~\ref{lem:carlesonmoments},
applied with $a_{L_P}=h_P^2$ and Carleson constant $\lambda^2$
by \eqref{eq:direct-charge},
\[
 \Big\|\sum_{P\in\mathcal P(\mathcal T)}h_P^2\mu_{L_P}\Big\|_w
 \lesssim_w\Big\|\sum_{P\in\mathcal P(\mathcal T)}h_P^2\chi_{L_P}\Big\|_{L^w(J)}
 \lesssim_w\lambda^2|J|^{1/w}.
\]
This gives \eqref{eq:direct-tree}.
We next prove for every $2<w<\infty$ that
\begin{equation}\label{eq:direct-high}
 \|G\|_w\lesssim_w\lambda X |K|^{1/w}.
\end{equation}
Let $g\in L^{w'}(\R)$ and set $b=(2w)'<w'$. By H\"older's inequality
and \eqref{eq:direct-tree},
\[
 \int_{3J}|G_{\mathcal T}g|\,dx
 \lesssim_w \lambda |J|^{1/(2w)}\|g\|_{L^b(3J)}
 \lesssim_w \lambda |J|\inf_J M_b(g) .
\]
Off $3J$ one has
\[
 |G_{\mathcal T}(x)|\lesssim
 \lambda\sum_{\substack{s\in2^\Z\\s\le|J|}}\frac{|J|}{s}
 \left(\frac{s}{|x-c(J)|}\right)^2
 \lesssim \lambda\left(\frac{|J|}{|x-c(J)|}\right)^2
\]
by \eqref{eq:direct-decay} and $h_P\le\lambda$. This gives the same
pairing bound there, by summing dilates of $J$. Put
$Z=\sum_{\mathcal T\in\mathcal F_K}\chi_{J_{\mathcal T}}$.
By Lemma~\ref{lem:carlesonmoments},
$\|Z\|_{L^w(K)}\lesssim_w X|K|^{1/w}$.
Since $b<w'$, the maximal theorem gives
$\|M_b(g)\|_{w'}\lesssim_w\|g\|_{w'}$. Thus
\[
 \begin{aligned}
 |\langle G,g\rangle|
 &\lesssim_w\lambda\sum_{\mathcal T\in\mathcal F_K}
 |J_{\mathcal T}|\inf_{J_{\mathcal T}} M_b(g)\\
 &\le\lambda\int_K Z(x)\,M_b(g)(x)\,dx
 \lesssim_w\lambda X |K|^{1/w}\|g\|_{w'}.
 \end{aligned}
\]
This proves \eqref{eq:direct-high}.

\medskip\noindent
\textit{6. The Carleson bound and termination.}
Choose $w=d'(q-2)/(q-d')>d'$, so that
\[
 \frac1{d'}=\frac{2/q}{2}+\frac{1-2/q}{w}.
\]
Interpolating \eqref{eq:direct-L2} and \eqref{eq:direct-high} gives
$\|G\|_{d'}\lesssim_{d,q}\lambda X^{1-1/q}|K|^{1/d'}$.
By \eqref{eq:direct-lower}, H\"older's inequality and
\eqref{eq:direct-local-norm},
\[
 \lambda^2 X|K|
 \le \operatorname{Re}\langle f/\overline{w_K},G\rangle
 \lesssim_{d,q} B_0\lambda X^{1-1/q}|K|.
\]
Therefore $X^{1/q}\lesssim_{d,q}B_0/\lambda$. By the definition of
$X$ in \eqref{eq:direct-X}, this gives the Carleson bound on every
dyadic subinterval of $Q$.

The same bound holds for every finite initial segment. Each selected top contains the interval of an associated wave packet and hence has length at least the smallest
interval length in the finite truncation. The bound on the total length in
$Q$ forces the procedure to stop. Applying it for the two signs in
succession doubles the Carleson bound at most, and $\mathcal W$ is the union of
the two families. No saturated collection of the first sign can appear during the second procedure, so at the end there is none for either sign. The covering functions are measurable
because each family is finite and the tree conditions are interval
inequalities. Step~1 now gives both conclusions.
\end{proof}

\section{Estimates uniform in the top frequency}\label{sec:paths}

For the rest of the model estimate we may normalize the cutoffs in
\eqref{eq:pack} by dividing each $\varphi_j$ by the corresponding constant $C_{\varphi_j}$ defined in \eqref{def-Dj}.
Since $1\le t/T<2$, each $P_{j,u,t}$ is then a normalized multiplier about
$\gamma_j(u)$ with support in $\beta_j T|\xi-\gamma_j(u)|\le2$.
Trilinearity restores the factor $C_{\varphi_1}C_{\varphi_2}C_{\varphi_3}$ at the end.

Fix $j$, the function $f=f_j$, and a dyadic initial interval $Q$. We assume
that along each chain of nested intervals the admissible intervals form an interval
of scales, in each arc. Write $q=q_j$ and choose a sufficiently large constant
$C_{\mathrm{init},j}$ depending on $d_j,q_j$. For integers $m\ge-1$ put
\[
 \lambda_m=C_{\mathrm{init},j}B_0\,2^{-m-1}.
\]
By \eqref{eq:direct-cost}, the Carleson constant of the cover selected
at threshold $\lambda_m$ is at most $2^{qm}(1-2^{-q})/2$ if
$C_{\mathrm{init},j}$ is sufficiently large. At $m=-1$ the cover
must be empty, since any single top would give Carleson constant at
least one. Denote by $\mathcal W_m$ the union of the covers selected
at levels $-1,0,\ldots,m$. Summing the geometric series shows that its
Carleson constant is at most $2^{qm}$. The indices of level $m\ge0$
are those covered by $\mathcal W_m$ but not by $\mathcal W_{m-1}$.
Since the indices outside $\mathcal W_{m-1}$ are a subset of those
left uncovered by the cover at threshold $\lambda_{m-1}$, the
conclusions of Lemma~\ref{lem:transfer} apply there with threshold
$\lambda_{m-1}=2\lambda_m$.

Every index which is not of any level $m\ge0$ remains uncovered by
$\mathcal W_m$ for all $m\ge0$. Assertion~1 of
Lemma~\ref{lem:transfer}, applied to its wave packet, then bounds the Peetre maximal function of this wave packet by $C\lambda_m$ for every $m$. Letting $m\to\infty$, we see
that this wave packet vanishes. Such indices contribute zero to the form, so we may decompose the form directly according to the levels $m\ge0$. For finitely many arcs and scales and Schwartz functions $f_1,f_2,f_3$
the model integral is absolutely convergent: the $u,t$ domains are
bounded with $t$ bounded away from zero, and the functions $P_{j,u,t}(f_j)$ are
rapidly decreasing in $x$, uniformly on these domains. Therefore the form is the sum over $m\ge0$ of the contributions of the indices of level $m$.

\subsection{The first factor on the central region}
Let $\psi_0$ be a smooth function equal to one on $[-1/8,1/8]$ and
supported in $(-1/4,1/4)$. On a tree with frequency $a$ we modulate each function $P_{j,u,t}(f_j)$ by $-\gamma_j(a)$; since
$\gamma_1(a)+\gamma_2(a)+\gamma_3(a)=0$, their product is unchanged. Let
\[
 k_j(a,u,t)=\varphi_j\big(\beta_j t(\gamma_j(a)-\gamma_j(u))-b_j\big)
 \qquad(j=2,3),
\]
the value at zero frequency of the multiplier symbol after shifting its center by $-\gamma_j(a)$. The first factor to be summed on the full central region is
\begin{equation}\label{eq:F}
 F_T(a,x)=e^{-2\pi i ax}\int_T^{2T}\int_{\{|u-a|\le 0.01/t\}}
 c_\nu(u,t)\, k_2(a,u,t)\,k_3(a,u,t)\, P_{1,u,t}(f_1)(x)\,du\,dt.
\end{equation}
After modulation by $-a$, the wave packet of $f_1$ has frequency center $(u-a)+\sigma/t$, with
$0.99/t\le|(u-a)+\sigma/t|\le1.01/t$, so $F_T(a,\cdot)$ is obtained by applying to $\mathcal M^{-a}(f_1)$ a smooth multiplier whose symbol is supported in $3/10\le T|\xi|\le2$. Its normalized symbol seminorms are bounded
uniformly; no derivatives of $c_\nu$ are needed.
In the original frequency coordinate, $e^{2\pi iax}F_T(a,x)$
is obtained by applying to $f_1$ the multiplier with symbol
\[
 \int_T^{2T}\int_{\{|u-a|\le0.01/t\}}
 c_\nu(u,t)\,k_2(a,u,t)\,k_3(a,u,t)\,
 \varphi_1(t(\xi-u)-\sigma)\,du\,dt .
\]
The parameter set has measure $0.02\log2$; a derivative in the variable
$T(\xi-a)$ acts on the first cutoff and produces a factor $t/T<2$.
Hence the normalized derivatives of orders zero through three are
bounded by absolute constants for the normalized cutoffs. The same
reasoning applies to the symbol for $T\partial_xF_T$ after multiplication
by $2\pi iT(\xi-a)$ in the original frequency coordinate. Moreover, if
$T|a-a'|\le 1/100$, then the difference of the two multipliers, both modulated back to their original frequencies, has
normalized seminorms $O(T|a-a'|)$ on a slightly wider annulus about $a'$.
Indeed, after modulating back, the symbol of $P_{1,u,t}$ is independent
of $a$ and $a'$. For each $t$ the symmetric difference of the two
$u$-intervals has length at most $2|a-a'|$. The integral there
contributes $O(T|a-a'|)$ to each normalized seminorm, since $t$ lies
in an interval of length $T$. On the intersection, \eqref{eq:slope} and the chain
rule give
\[
 |\partial_a k_j(a,u,t)|
 \le \|\varphi_j'\|_\infty\,\beta_j t|\gamma_j'(a)|
 \lesssim t,\qquad j=2,3.
\]
The mean value theorem bounds the difference of the products of the
two $k_j$ by $C t|a-a'|$. Integrating over an interval in $u$
of length at most $0.02/t$, and then over $T\le t<2T$, gives the
same $O(T|a-a'|)$ bound. Derivatives in the normalized frequency
variable act only on the common first wave packet, whose derivatives
through order three are uniformly bounded. No fourth derivative is needed: the functions $T\partial_xF_T(a,\cdot)$ and $T\partial_xF_T(a',\cdot)$ are each estimated by the annular bounds above, and their difference is not used.

\begin{lemma}\label{lem:paths}
Suppose that for each arc $\nu$ and each $x\in Q$, the set of scales $T\in\mathcal S_\nu$ for which $L_j(x,T)$ is admissible is an interval of consecutive dyadic scales, possibly empty. For each function $f_j$ and each level $m\in\mathbb N_0$ there is a nonnegative function $W$
on $Q$, independent of the arc and of the top frequency, such that for
every finite $v\ge2$
\begin{equation}\label{eq:path}
 \|W\|_{L^v(Q)}\le C_{j,v}\,\lambda_m(2^{qm}|Q|)^{1/v},
\end{equation}
where $C_{j,v}$ depends only on $v$ and the fixed numerical bounds, and such that the following quantities at $x$ are bounded by $CW(x)$ for
every arc $\nu$ and every $a$ at distance at most $10^4/T_{\min}$ from
$U_\nu$. In each case only indices of level $m$ with $u\in U_\nu^*$, on the intervals containing $x$, are used.
\begin{enumerate}
\item The supremum of the Peetre maximal functions in assertion~1 of
Lemma~\ref{lem:transfer}; in the second and third coordinates also the square root of the
sum over the scales of the exterior integrals in assertion~2(b) of
Lemma~\ref{lem:transfer} on the intervals containing $x$.
\item The square function, over the scales for which there is an index with $t|u-a|\le4$, of the Peetre maximal functions of arbitrary normalized smooth multipliers
supported in $10^{-3}\le |\omega|\le 14$; these two numbers are determined by the constants in \eqref{eq:slope}, see Section~\ref{sec:intermediate}.
For $j=1$, these estimates apply to $e^{2\pi iax}F_T(a,x)$ and $e^{2\pi iax}T\partial_x F_T(a,x)$, after division by a constant depending polynomially on the cutoff seminorms. For $F_T(a)$ we
also have the maximal absolute partial sum over any interval of such
consecutive scales, evaluated at any $y$ with $|y-x|\le\min T$, the
minimum being taken over the interval.
\item In the second and third coordinates, on any interval of consecutive scales for each of which there is an index with $t|u-a|\le 0.01$, the square function obtained by taking at each scale the supremum of the
Peetre maximal functions of all normalized smooth multipliers supported in $|\omega|\le3$ and
vanishing at $\omega=0$. In particular, the multipliers may vary arbitrarily
with $u,t$ and the scale; as before, three normalized derivative bounds
suffice.
\end{enumerate}
\end{lemma}

\begin{proof}
\emph{Construction of $W$.} For each tree $\mathcal T\in\mathcal W_m$ with top $(\nu,J,a')$
with $\operatorname{dist}(a',U_\nu^*)\le10^4/T_{\min}$ we construct a
function on $J$. These are the only tops that can cover an index in the
statement, and $a'\in U_\nu^{**}$ by the margins in
Section~\ref{sec:disjoint}. For each $L\in\mathcal L_\nu$ contained in $J$, with $T=|L|/\beta_j$, let $\mathcal R_L$ consist of all pairs
$(u,t)\in U_\nu^{**}\times[T,2T)$ for which the index
$(\nu,T,t,u,L)$ is outside $\mathcal W_{m-1}$. This includes indices
where $c_\nu$ vanishes. As in Lemma~\ref{lem:transfer}, we say that $L$ is near $a'$ if $\mathcal R_L$ contains a pair with $|u-a'|\le5/T$. We say that the scale $T$ is near $a'$ at $x$ if the interval $L$ of that scale containing $x$ is near $a'$.

We claim that, for each $x\in J$, the scales near $a'$ at $x$ form an interval.
Suppose that an index with $|u-a'|\le5/T$ on an interval $L\ni x$ of scale $T$
is not covered by $\mathcal W_{m-1}$, and that the interval $L'\supseteq L$
at the next allowed scale $2T$ is admissible and contained in $J$. We claim that the index at scale $2T$ on $L'$ with $u=a'$ and $t'=3T$ is not covered by $\mathcal W_{m-1}$.
Otherwise a tree $(\nu,J'',a'')$ of $\mathcal W_{m-1}$ would satisfy
$L'\subseteq J''$ and $|a'-a''|\le10^4/(3T)$, and then
\[
 |u-a''|\le\frac5T+\frac{10^4}{3T}<\frac{10^4}{2T}<\frac{10^4}t,
\]
since $10^4>30$; together with $L\subseteq L'\subseteq J''$ this shows that
the original index would be covered, a contradiction. Iterating, if the
scales $T_1<T_2$ are near $a'$ at $x$, then so are all admissible scales in between, and since the admissible scales form an interval, the scales near $a'$ at $x$ form an interval.

On $J$ we take the single square function
\[
 \mathcal D_{J,a'}(x)=
 \bigg(\sum_{\substack{L\in\mathcal L_\nu\\L\subseteq J}}\chi_L(x)\mathcal D_L(a')^2\bigg)^{1/2},
\]
where the sum is over the admissible intervals in $J$ corresponding to allowed scales of $\nu$ and
$\mathcal D_L(a')$ is computed using $\mathcal R_L$ as the
uncovered indices. Assertion~2 of Lemma~\ref{lem:transfer}
at threshold $\lambda_{m-1}=2\lambda_m$ gives the Carleson condition
for the coefficients $\mathcal D_L(a')^2$, with constant $C\lambda_m^2$,
where $C$ is absolute. Lemma~\ref{lem:carlesonmoments} then gives
$\|\mathcal D_{J,a'}\|_{L^v(J)}\lesssim_v\lambda_m|J|^{1/v}$.
This one square
function controls both the near annular tests and the exterior
integrals, by consequences (a) and (b) of that assertion.

When $j=1$ we add the maximal partial
sum of $F_T(a')$ over the intervals near $a'$. The support and symbol bounds
following \eqref{eq:F} show that $\mathcal S_L(a')$ controls the Peetre maximal function in
\eqref{eq:primitive-carleson}. Since these intervals have length $T$ and the scales near $a'$ at each point form an interval, Lemma~\ref{lem:primitive}
gives the bound $C_v\lambda_m|J|^{1/v}$ for the maximal partial sum.
Finally we add $\lambda_m\chi_J$. We denote the resulting function by
$W_{\mathcal T}$, extended by zero outside $J=J_{\mathcal T}$.
Thus $\|W_{\mathcal T}\|_{L^v(J)}\le C_{j,v}\lambda_m|J|^{1/v}$.
Let $\mathcal W_m^*$ be the subfamily of $\mathcal W_m$ used in this construction, with trees counted with multiplicity. Set $W=\sup_{\mathcal T\in\mathcal W_m^*}W_{\mathcal T}$, with $W=0$ if the subfamily is empty. Then
\[
 \int_QW^v\,dx\le\sum_{\mathcal T\in\mathcal W_m^*}\int_{J_{\mathcal T}}W_{\mathcal T}^v\,dx
 \le C_{j,v}^v\lambda_m^v\sum_{\mathcal T\in\mathcal W_m^*}|J_{\mathcal T}|
 \le C_{j,v}^v\lambda_m^v2^{qm}|Q|,
\]
which is \eqref{eq:path}.

\emph{Uniformity in the top frequency.} The supremum in assertion~1
follows directly from the conclusions of Lemma~\ref{lem:transfer}, since
a covering top lies over $x$ whenever there is an index of level $m$ on an interval containing $x$, and $W\ge\lambda_m$ on every top used in the construction. For the other bounds fix $x$, $\nu$ and
$a$, and consider the indices of level $m$ on the intervals containing $x$
with $u\in U_\nu^*$ and $|u-a|\le10^4/t$; if there are none, there is
nothing to prove. Let $T_0$ be the largest $T\in\mathcal S_\nu$ with such an index, let
$(u_0,t_0)$ be the parameters of one such index at scale $T_0$, and let
$\mathcal T\in\mathcal W_m$ be a tree with top $(\nu,J,a')$ covering it. We take the indices
with $u\in U_\nu^*$, even where the coefficient $c_\nu$ vanishes; then
$a'\in U_\nu^{**}$, and the function $W_{\mathcal T}$ has been formed. We note three facts.
\begin{enumerate}
\item[(F1)] The interval of scale $T_0$ containing $x$ is contained in $J$
by \eqref{eq:tree}. Hence $x\in J$, $\beta_jT_0\le|J|$, and for every
$T\in\mathcal S_\nu$ with $T\le T_0$ the interval of scale $T$ containing $x$ is contained in $J$,
since the intervals are nested.
\item[(F2)] Since $|u_0-a|\le10^4/t_0$ and $|u_0-a'|\le10^4/t_0$ with
$t_0\ge T_0$,
\[
 |a-a'|\le \frac{10^4}{T_0}+\frac{10^4}{T_0}= \frac{2\cdot10^4}{T_0} .
\]
\item[(F3)] Each index under consideration lies outside
$\mathcal W_{m-1}$. By (F1) its parameters belong to $\mathcal R_L$
on an interval $L\subseteq J$, whichever tree of $\mathcal W_m$ covers it.
If $|u-a'|\le5/T$, this interval is also near $a'$.
The bounds of Lemma~\ref{lem:transfer} apply on $\mathcal R_L$ at
threshold $\lambda_{m-1}=2\lambda_m$.
\end{enumerate}
First consider the scales $T\le10^{-8}T_0$. If an index of level $m$ at such a scale satisfies $t|u-a|\le4$, then by (F2)
\[
 |u-a'|\le\frac4t+\frac{2\cdot10^4}{T_0}\le\frac{4+2\cdot10^{-4}}T\le\frac5T,
\]
so by (F1) and (F3) its interval $L\subseteq J$ is near $a'$, and $\mathcal S_L(a')\le\mathcal D_L(a')\le W_{\mathcal T}(x)$. Moreover,
by the global slope bounds in Theorem~\ref{th:model} and (F2),
\[
 |L|\,|\gamma_j(a)-\gamma_j(a')|\le\beta_jT\cdot\frac3{\beta_j}\cdot
 \frac{2\cdot10^4}{T_0}\le6\cdot10^{-4}<8\cdot10^{-4},
\]
so a normalized multiplier supported in $10^{-3}\le|\omega|\le14$ relative to $a$ is,
relative to $a'$, one supported in
$2\cdot10^{-4}\le|\omega|\le14.001$, with the same derivative bounds;
its Peetre maximal function on $L$ is therefore at most $\mathcal S_L(a')$. Consequently the
square function in assertion~2, restricted to the scales
$T\le10^{-8}T_0$, is at most $W_{\mathcal T}(x)\le W(x)$. There are at most
$\log_2(10^8)+1$ scales between $10^{-8}T_0$ and $T_0$,
and no scales above $T_0$ occur. At each of them we use the supremum
bound of assertion~1 of Lemma~\ref{lem:transfer}, which applies because
for $t|u-a|\le4$ a normalized multiplier supported in $|\omega|\le14$ relative to $a$ is
supported in $|L|\,|\xi-\gamma_j(u)|\le14+12\le100$; this contributes at
most $C\lambda_m\le CW(x)$.

For the exterior integral in assertion~1, the sets
$\{4<t|u-a|\le10^4\}$ and $\{4<t|u-a'|\le10^4\}$ in the band $T\le t<2T$
differ, by (F2), by a set of $du\,dt$ measure at most $8\cdot10^4 T/T_0$.
For a fixed $t$, each of the two intervals in the first set is a
translate, by $a-a'$, of the corresponding interval in the second set.
The measure of the symmetric difference of two such intervals is at
most $2|a-a'|$. Thus the measure at fixed $t$ is at most $4|a-a'|$,
and integration over $[T,2T)$ gives $4T|a-a'|\le8\cdot10^4T/T_0$. On the
intersection, (F1) gives $L\subseteq J$ and the definition of the level gives
$(u,t)\in\mathcal R_L$. Thus, by assertion~2(b) of Lemma~\ref{lem:transfer}, the common
part summed over the scales is bounded, since the cutoffs have been normalized, by
$C\mathcal D_{J,a'}(x)^2$ without requiring that
$L$ be near $a'$.
On the difference we use the supremum bound
$V_L\le C\lambda_m$, and
$\sum_{\substack{T\in2^\Z\\T\le T_0}}8\cdot10^4 T/T_0\le16\cdot10^4$. Thus the exterior integral at $a$ is at
most $C(W_{\mathcal T}(x)^2+\lambda_m^2)\le CW(x)^2$.

For the partial sums of $F_T$ we modulate back and compare the summands
$e^{2\pi iay}F_T(a,y)$ and $e^{2\pi ia'y}F_T(a',y)$ using the estimate
after \eqref{eq:F}, which applies for $T\le10^{-8}T_0$ since then
$T|a-a'|\le2\cdot10^{-4}\le1/100$. Their difference is obtained by applying to $f_1$ an annular multiplier about $a'$ whose normalized derivatives are
$O(T|a-a'|)=O(T/T_0)$ on these scales. Its support is within normalized distance
$3+5<100$ of the frequency $\gamma_1(u)=u$ of the index, since $T|u-a'|\le5$.
Thus assertion~1 of Lemma~\ref{lem:transfer} bounds its absolute value
at $|y-x|\le T$ by $C\lambda_mT/T_0$. These errors are summable in $T$. Since a common
modulation does not change the absolute value of a sum, for an interval
$\mathcal J\subseteq\mathcal S_\nu$ of consecutive scales $T\le10^{-8}T_0$ for which there are indices of level $m$ with $t|u-a|\le4$ we obtain
\[
 \Big|\sum_{T\in\mathcal J}F_T(a,y)\Big|\le
 \Big|\sum_{T\in\mathcal J}F_T(a',y)\Big|+C\lambda_m .
\]
By (F1) and (F3) the scales in $\mathcal J$ are near $a'$ at $x$, so for $y=x$ the first term on the right is
one of the partial sums whose maximum is a term of $W_{\mathcal T}(x)$. For
$|y-x|\le\min_{\mathcal J}T$ the change of $\sum_{T\in\mathcal J} F_T(a',\cdot)$ between
$x$ and $y$ is bounded by the sum over $T\in\mathcal J$ of
$|y-x|/T$ times the Peetre maximal function of $T\partial_xF_T(a')$, which is at most
$C\lambda_m\sum_{T\in\mathcal J}(\min_{\mathcal J}T)/T\le2C\lambda_m$.
The scales between $10^{-8}T_0$ and $T_0$ are bounded in number and
each contributes at most $C\lambda_m$. This proves the first two
assertions. The bounds are uniform in $\beta$, the arc and the
number of scales. The dependence on the cutoff seminorms is polynomial.

\emph{Assertion 3.} Consider in the second or third coordinate a normalized multiplier $m_T(\omega)$ with $m_T(0)=0$, on an
nonempty interval of consecutive allowed scales $\mathcal J\subseteq\mathcal S_\nu$ with $T_1=\max\mathcal J$. For each $T\in\mathcal J$ write $T_1=2^n T$ ($n\in\mathbb N_0$).
Choose a smooth cutoff $\chi$ equal to one on $[-3,3]$ and supported in
$[-4,4]$. As $m_T\chi=m_T$, we can write exactly
\[
 m_T(\omega)=\sum_{k=0}^{n-1}m_T(\omega)
 \big(\chi(2^k\omega)-\chi(2^{k+1}\omega)\big)
 +m_T(\omega)\chi(2^n\omega).
\]
Denote the summands by $m_T^{(k)}$, $0\le k<n$, and the last term by
$m_T^{(n)}$. In the variable $s=2^k\omega$ the difference of the cutoffs
is supported in $3/2\le|s|\le4$, and the last term is supported in
$|2^n\omega|\le4$. This formula also covers the case $n=0$, when the
sum of differences is empty. In the variable $s=2^k\omega$,
a piece is the product of $m_T(2^{-k}s)$ and a fixed smooth cutoff
(with $|s|\le4$). The mean value theorem and $m_T(0)=0$ give
$|m_T(2^{-k}s)|\lesssim 2^{-k}$ on this support. For $1\le \ell \le3$,
\[
 \big|\partial_s^\ell  \big[ m_T(2^{-k}s) \big] \big|
 =2^{-k\ell }| (\partial^\ell m_T) (2^{-k}s)|\lesssim 2^{-k}.
\]
The product rule thus bounds all three normalized derivatives and the
supremum norm of this piece by $C2^{-k}$. The same argument applies
to the last piece with $k=n$. The piece $m_T^{(k)}$
is an annular multiplier at the scale $2^kT$, which belongs to the interval of
scales; its Peetre maximal function on the interval at scale $T$ containing $x$ is bounded
by its Peetre maximal function on the interval at scale $2^kT$ containing $x$, since the
intervals are nested and the Peetre weight at the finer scale is smaller.
The interval hypothesis ensures that there is an index of the same level at the larger scale, so assertion~2 applies there.
The last piece is controlled by the supremum bound at scale $T_1$ and is
$O((T/T_1)\lambda_m)$.
Indeed at scale $T_1$ choose an index with $t_1|u_1-a|\le0.01$.
Writing $s_{T_1}=\beta_jT_1$, its frequency differs from $\gamma_j(a)$ by
at most $0.03/s_{T_1}$. The multiplier of the last term, normalized by
$C2^{-n}$, is therefore supported in
$s_{T_1}|\xi-\gamma_j(u_1)|\le4+0.03<100$. The first assertion gives the
bound at this scale, and the Peetre maximal function on the smaller
interval can only be smaller. Since convolution with the sequence
$(2^{-k})_{k\ge0}$ in the scale index is bounded on $\ell^2$, and
$\sum_{\substack{T\in2^\Z\\T\le T_1}}(T/T_1)^2\le2$, assertion~3 follows from assertion~2. The bound is uniform in the choice of $m_T$ at each scale. Equivalently,
we may take the supremum over the multipliers separately at each scale: each
piece is bounded by $O(2^{-k})$ times the supremum of the annular
Peetre maximal functions at $2^kT$, and the last piece has the uniform bound just
given. The same convolution estimate therefore controls the square
function of these suprema.
\end{proof}

\begin{remark}\label{rem:price}
The function $W$ does not depend on the top frequency $a$, and in the
next sections the function $W$ associated with $f_j$ is used on trees selected for another function $f_i$, $i\ne j$. Because of this independence the factor $2^{qm/v}$ appears in \eqref{eq:path}: the functions $W_{\mathcal T}$ attached to the
individual tops satisfy $\|W_{\mathcal T}\|_{L^v(J)}\le C_{j,v}\lambda_m|J|^{1/v}$ for $\mathcal T\in\mathcal W_m^*$ and $J=J_{\mathcal T}$,
and their supremum is estimated by the $\ell^v$ sum over the
tops, whose total length is at most $2^{qm}|Q|$. No information about
the positions of the tops selected for $f_i$ relative to those selected for $f_j$, $i\ne j$
is used. Since $v$ can be taken arbitrarily large, the loss is an
arbitrarily small power of the normalized Carleson bound $2^{qm}$; see
\eqref{eq:finallevel}.
\end{remark}

\section{The form on one tree}\label{sec:one}

We apply the preceding construction separately to $f_1,f_2,f_3$. For each $f_j$ we allow several disjoint initial intervals and add the corresponding functions $W$ over them. We fix one level $m_j$ for each $f_j$. Recall that the dyadic intervals for $f_1$ have length $T$ and those for $f_2,f_3$ have length $S=\beta T$. We also allow a common spatial
restriction, provided that membership in it is constant on intervals of
length $S$ and that the allowed scales at each $x$ form an interval. When several initial intervals are used for $f_j$, the admissible intervals along a chain lie in only one of them.

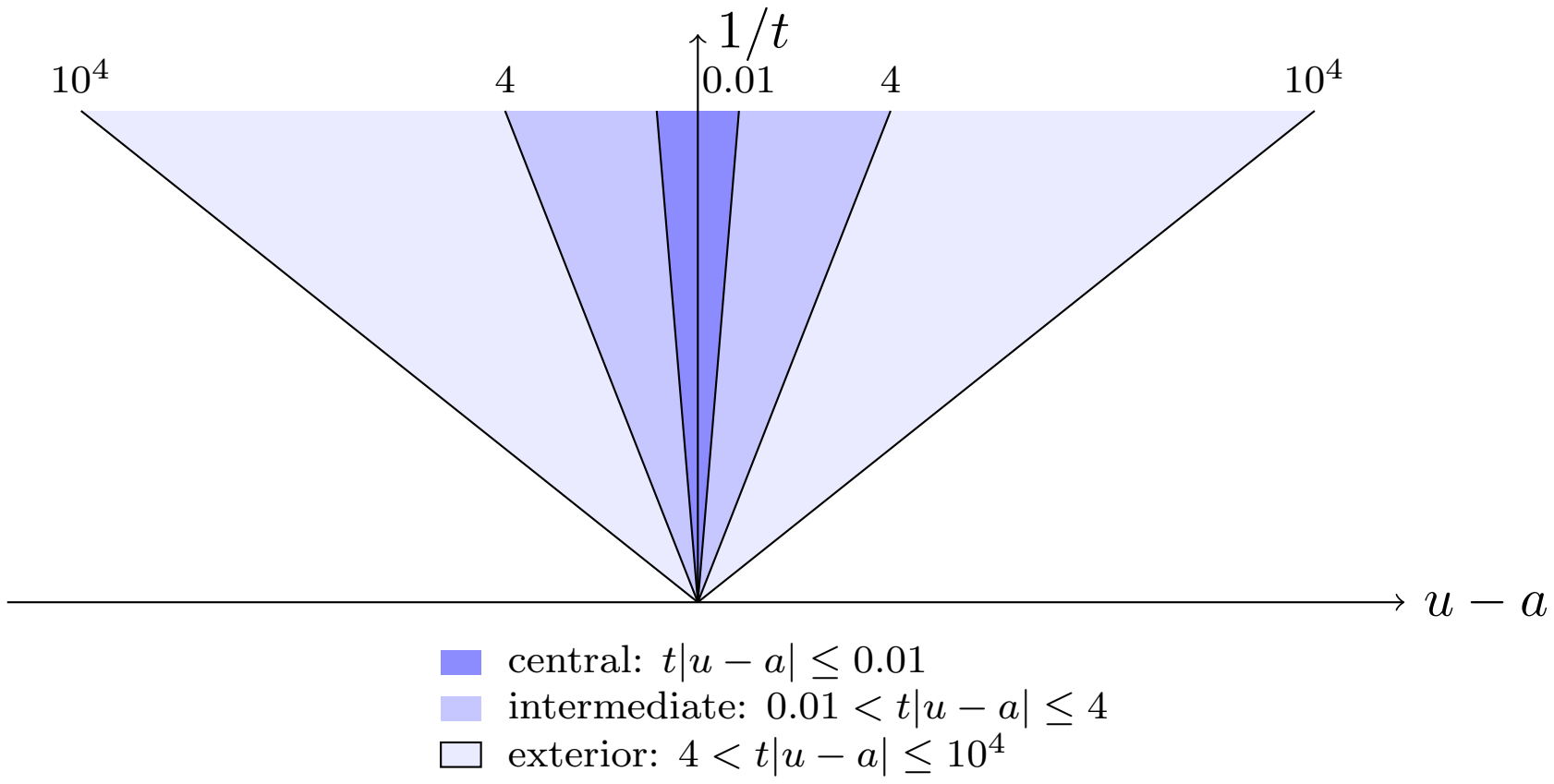
\begin{figure}[t]
\centering
\begin{tikzpicture}[x=1.15cm,y=2.2cm]
 \def\H{1.6}
 \fill[blue!8]  (0,0)--(-2.4*\H,\H)--(2.4*\H,\H)--cycle;
 \fill[blue!22] (0,0)--(-0.75*\H,\H)--(0.75*\H,\H)--cycle;
 \fill[blue!45] (0,0)--(-0.16*\H,\H)--(0.16*\H,\H)--cycle;
 \foreach \k in {0.16,0.75,2.4}{\draw (0,0)--(-\k*\H,\H); \draw (0,0)--(\k*\H,\H);}
 \draw[->] (-4.3,0)--(4.4,0) node[right]{$u-a$};
 \draw[->] (0,0)--(0,1.85) node[right]{$1/t$};
 \node[font=\scriptsize,above] at (0.16*\H,\H) {$0.01$};
 \node[font=\scriptsize,above] at (0.75*\H,\H) {$4$};
 \node[font=\scriptsize,above] at (2.4*\H,\H) {$10^4$};
 \node[font=\scriptsize,above] at (-0.75*\H,\H) {$4$};
 \node[font=\scriptsize,above] at (-2.4*\H,\H) {$10^4$};
 \begin{scope}[yshift=-0.3cm]
  \fill[blue!45] (-1.6,-0.10) rectangle (-1.35,-0.02);
  \node[font=\scriptsize,right] at (-1.3,-0.06) {central: $t|u-a|\le 0.01$};
  \fill[blue!22] (-1.6,-0.25) rectangle (-1.35,-0.17);
  \node[font=\scriptsize,right] at (-1.3,-0.21) {intermediate: $0.01<t|u-a|\le4$};
  \fill[blue!8] (-1.6,-0.40) rectangle (-1.35,-0.32);
  \draw (-1.6,-0.40) rectangle (-1.35,-0.32);
  \node[font=\scriptsize,right] at (-1.3,-0.36) {exterior: $4<t|u-a|\le10^4$};
 \end{scope}
\end{tikzpicture}
\caption{The indices covered by a tree with top frequency $a$, in the
variables $u-a$ and $1/t$ (not to scale). In the exterior region
$4<t|u-a|\le10^4$ both wave packets of the second and third coordinates are lacunary with respect to the top
frequencies and are controlled by the square functions of
Lemma~\ref{lem:transfer}(2)(b). In the intermediate region
$0.01<t|u-a|\le4$ the second wave packet and one other wave packet are lacunary. In
the central region $|u-a|\le 0.01/t$ the wave packets of the second and third coordinates are essentially low
frequency cutoffs, and the summation by parts of
Lemma~\ref{lem:canonical} is used.}
\label{fig:tree}
\end{figure}

Take a tree with top $(\nu,I,a)$ from the cover in coordinate $i\in\{1,2,3\}$. Its allowed scales belong to the consecutive set $\mathcal S_{\nu,I}=\{T\in\mathcal S_\nu:\beta_iT\le|I|\}$.
Restrict \eqref{eq:model} to the indices which have the three fixed levels and are covered by this tree, and to the complement of the trees of the same
cover that precede it in a fixed enumeration. In terms of the covering functions of
Section~\ref{sec:indices}, this means that $c_\nu$ is multiplied by the covering function
of the given tree, by one minus the covering function of the family of trees preceding
it, and by the covering functions of the three levels; the covering function of the level $m$
is the covering function of $\mathcal W_m$ times one minus the covering function of
$\mathcal W_{m-1}$. We only need trees that
meet $u\in U_\nu$. We call this restricted form the part of \eqref{eq:model} assigned to the tree. Let $E$ be its spatial projection,
where all $u\in U_\nu^*$ are allowed in the covering functions; we may enlarge $E$ to
any measurable subset of $I$ containing this projection. We split the indices of the tree into three regions, shown in
Figure~\ref{fig:tree}. We claim that the
restricted form is bounded by
\begin{equation}\label{eq:one}
 C\int_E W_1(x) W_2(x) W_3(x)(1+N_I(x))\,dx,\quad\text{where}\quad
 \|N_I\|_{L^v(I)}\lesssim_v |I|^{1/v}\quad(1\le v<\infty).
\end{equation}

\subsection{The exterior region}
For $4<t|u-a|\le10^4$ we use, in the second and third coordinates, the square functions
from assertion~2(b) of Lemma~\ref{lem:transfer} in the form given by
assertion~1 of Lemma~\ref{lem:paths}, and in the first coordinate the supremum of the Peetre maximal functions of the wave packets. More explicitly, for fixed $x$ and $T\in\mathcal S_{\nu,I}$ let $\mathcal R_T(x)$
be the set of $(u,t)\in U_\nu\times[T,2T)$ satisfying $4<t|u-a|\le10^4$ and the conditions defining the part assigned to the tree. It is empty if there are no such pairs. By Cauchy--Schwarz
in $(u,t)$ and then in $T$, the absolute contribution at $x$ is at most
\[
 C W_1(x)\prod_{j=2}^3
 \Big(\sum_{T\in\mathcal S_{\nu,I}}\int_{\mathcal R_T(x)}
 |P_{j,u,t}(f_j)(x)|^2\,du\,dt\Big)^{1/2}
 \lesssim W_1(x)\,W_2(x)\,W_3(x).
\]
Indeed each $\mathcal R_T(x)$ is contained in the set of indices in coordinate $j$ at that scale which are not covered by $\mathcal W_{m_j-1}$, and lies in the exterior region. Integrating
over $E$ proves the desired estimate.

\subsection{The intermediate region}\label{sec:intermediate}
For $0.01<t|u-a|\le4$ let
\[
 z_1=t(u-a)+\sigma,\qquad z_2=\beta t(\gamma_2(u)-\gamma_2(a)),
 \qquad z_3=-\beta z_1-z_2 .
\]
These are the offsets of the wave packet centers from the respective top
frequencies in units of $1/(\beta_jt)$. Indeed, the center of the wave packet in the first coordinate is
$u+\sigma/t$, and the center of the wave packet in the third coordinate is $\gamma_3(u)-\sigma/t$, so that
\[
 \beta t\Big(\gamma_3(u)-\frac\sigma t-\gamma_3(a)\Big)
 =-\beta\big(t(u-a)+\sigma\big)-\beta t(\gamma_2(u)-\gamma_2(a))=z_3 .
\]
By \eqref{eq:slope} we have $|z_2|\ge t|u-a|/2> 0.005$. If
$|z_1|<0.0025$, then $|z_3|\ge|z_2|-\beta|z_1|\ge 0.0025$; hence
$\max(|z_1|,|z_3|)\ge 0.0025$. Moreover $|z_1|\le5$, and by \eqref{eq:slope}, whose constants $2$ and
$3$ enter here, $|z_2|\le2\cdot4=8$ and $|z_3|\le\beta|z_1|+|z_2|\le13$. Since $T\le t<2T$, in the units $1/|L_j|=1/(\beta_jT)$ the
lower bound becomes $1.25\cdot10^{-3}$ and the upper bound remains
at most $13$. We use annular normalized multipliers in the second coordinate and in one other coordinate
in which the offset is at least $0.0025$; since the wave packets have
sufficiently small support, these multipliers are supported in
$10^{-3}\le|\omega|\le14$. The $du\,dt$ measure of the region at each scale is
at most $8$, so two square functions from assertion~2 of
Lemma~\ref{lem:paths} and the remaining supremum give \eqref{eq:one} for
this region.
To see the summation in detail, at fixed $x,T$ let $A_{j,T}(x)$ denote
the supremum of the annular Peetre maximal functions in assertion~2 of
Lemma~\ref{lem:paths}, taken to be zero if no index at this scale has
$t|u-a|\le4$. Split the region into the part where $|z_1|\ge0.0025$
and its complement; in the complement $|z_3|\ge0.0025$. The integrals
in $u,t$ at this scale are bounded, respectively, by
$C A_{1,T}A_{2,T}W_3$ and $C W_1A_{2,T}A_{3,T}$.
Cauchy--Schwarz in $T$ gives
\[
 \sum_{T\in\mathcal S_{\nu,I}}\big(A_{1,T}A_{2,T}W_3+W_1A_{2,T}A_{3,T}\big)
 \lesssim W_1W_2W_3,
\]
since each of the three annular square functions is bounded by the
corresponding $W_j$. Integration over $E$ yields the desired bound.

\subsection{The central region}
It remains to treat $|u-a|\le 0.01/t$. For fixed $x$ and $T$ we call the
set $\{(u,t):T\le t<2T,\ |u-a|\le 0.01/t\}$ the central region at scale
$T$.

For $j\in\{1,2,3\}$, a point $x$ and a scale $T$ let $L_j(x,T)$ be the dyadic interval of length $\beta_jT$ containing $x$. Let $\mathcal U$ be a family of
trees selected for $f_j$ in the arc $\nu$. In this paragraph we extend the covering condition \eqref{eq:tree}
purely geometrically to every dyadic scale $T$, every real $u$ and
$t\in[T,2T)$: a tree $(\nu,J,a')$ covers the corresponding point over
$x$ if and only if
\[
 L_j(x,T)\subseteq J,\qquad t|u-a'|\le10^4 .
\]
We do not require that $L_j(x,T)$ is admissible or that $(\nu,T,t,u,L_j(x,T))$ is an index.
We say that $\mathcal U$ \emph{contains} the central region at scale $T$
over $x$ if every $(u,t)$ in this region is geometrically covered by some
tree of $\mathcal U$, and that $\mathcal U$ \emph{meets} it if at least one
such point is geometrically covered. Admissibility, the cutoffs in $u$ and
$T$, the common spatial restriction, and the coefficient $c_\nu$ play
no role in these two notions. The characteristic function of the set of
points $(x,u,t)$ geometrically covered by a tree, or by some tree of a
family, is called its geometric covering function; on indices it agrees with the
covering function of Section~\ref{sec:indices}. We will impose the admissible scales
separately after applying the geometric lemma below.

\begin{lemma}\label{lem:interval}
Let $x$, $a$ and $\mathcal U$ be as above, and let $T'<T$ be scales.
\begin{enumerate}
\item[(i)] If $\mathcal U$ contains the central region at scale $T$ over
$x$, then it contains the central region at scale $T'$ over $x$.
\item[(ii)] If $\mathcal U$ meets the central region at scale $T$ over
$x$, then it meets the central region at scale $T'$ over $x$, and it
contains the central region at scale $T'$ over $x$ if $T'\le T/4$.
\end{enumerate}
Consequently, for finite families $\mathcal U_1,\dots,\mathcal U_k$ and
$\mathcal V_1,\dots,\mathcal V_l$ of trees, each consisting of trees of
a single coordinate, and for a set $\mathcal I(x)$ of consecutive scales, the
set of scales
\[
 \begin{aligned}
 \big\{T\in\mathcal I(x):\ &\text{each of $\mathcal U_1,\dots,\mathcal U_k$ contains, and none of
 $\mathcal V_1,\dots,\mathcal V_l$ meets,}\\
 &\text{the central region at scale $T$ over $x$}\big\}
 \end{aligned}
\]
consists of consecutive scales. Moreover, among the scales in
$\mathcal I(x)$ there are at most four for which some but not all
points of the central region are covered by every $\mathcal U_i$ and
by none of the $\mathcal V_i$.
\end{lemma}

\begin{proof}
We describe a point of the central region at scale $T$ by the pair
$(s,t)$ with $s=t(u-a)\in[-0.01,0.01]$ and
$t\in[T,2T)$. Let $(s,t')$ be a point of the central region at
scale $T'$, and let $t=t'T/T'\in[T,2T)$. If the point
$(s,t)$, that is $u=a+s/t$, is covered at scale $T$
by a tree $(\nu,J,a')$ of $\mathcal U$, then $L_j(x,T)\subseteq J$ and
$|s+t(a-a')|=t|u-a'|\le10^4$. Since $t'/t\in(0,1)$ and
$|s|\le0.01$, the number
\[
 s+t'(a-a')=\Big(1-\frac{t'}t\Big)s
 +\frac{t'}t\big(s+t(a-a')\big)
\]
is a convex combination of two points of $[-10^4,10^4]$. Hence the point
$u'=a+s/t'$ satisfies $t'|u'-a'|\le10^4$, and since
$L_j(x,T')\subseteq L_j(x,T)\subseteq J$, the same tree geometrically covers the point
at scale $T'$. Applying this to every point of the central region at
scale $T'$ proves (i), and applying it to one point proves the first part
of (ii). For the second part, suppose that a tree $(\nu,J,a')$ covers a
point $(u,t)$ of the central region at scale $T$. Then
$|a'-a|\le|a'-u|+|u-a|\le(10^4+0.01)/T$. If $T'\le T/4$, $t'\in[T',2T')$ and
$|u'-a|\le 0.01/t'$, then $t'<T/2$ and
\[
 t'|u'-a'|\le 0.01+t'|a'-a|<0.01+\frac{10^4+0.01}2<10^4,
\]
so this single tree covers the whole central region at scale $T'$.

By (i) and (ii), for each family the set of scales at which it contains
the central region over $x$ and the set of scales at which it meets it
are both closed under passing to smaller scales, and the second exceeds
the first by at most two scales. The set in the statement is the
intersection of $\mathcal I(x)$ with $k$ sets closed under passing to
smaller scales and with $l$ sets closed under passing to larger scales;
it therefore consists of consecutive scales.

For a family $\mathcal F$ meeting the central region at some scale,
write $T_{\mathcal F}$ and $T'_{\mathcal F}$ for the largest scales
at which it contains and meets that region, respectively. These exist
by finiteness of the families, and (i) and (ii) give
$T_{\mathcal F}\le T'_{\mathcal F}\le4T_{\mathcal F}$.
If a family $\mathcal U_i$ never meets the region, there are no
partially covered scales; families $\mathcal V_i$ that never meet it
may be discarded; relabel the remaining families, denoting their number again by $l$.

At a partially covered scale each $\mathcal U_i$ must meet the
central region and no $\mathcal V_i$ can contain it. If some
$\mathcal U_i$ does not contain it, then
\[
 \min_{1\le i\le k} T_{\mathcal U_i}<T\le\min_{1\le i\le k} T'_{\mathcal U_i}
 \le4\min_{1\le i\le k} T_{\mathcal U_i}.
\]
There are at most two such dyadic scales. If some $\mathcal V_i$
meets the central region, then
\[
 \max_{1\le i\le l} T_{\mathcal V_i}<T\le\max_{1\le i\le l} T'_{\mathcal V_i}
 \le4\max_{1\le i\le l} T_{\mathcal V_i},
\]
again giving at most two dyadic scales. If either list of families
is empty, the corresponding case is absent. Every partially covered
scale falls into at least one of these two cases, which proves the
bound of four.
\end{proof}

Lemma~\ref{lem:interval} uses the fact that all trees in all three coordinates
have the same frequency width in the variable $u$. We apply it over
each point $x$ to the following families and scales. The indices of the part assigned to our tree are those covered by the given tree, which forms the family
$\mathcal U_0$, and not covered by the trees of the same cover that
precede it in the enumeration, which form the family $\mathcal V_0$;
moreover, in each coordinate $j\in\{1,2,3\}$ they are covered by the family
$\mathcal U_j=\mathcal W^{(j)}_{m_j}$ and not covered by the family
$\mathcal V_j=\mathcal W^{(j)}_{m_j-1}$ of that coordinate, where
$\mathcal W^{(j)}_m$ denotes the family $\mathcal W_m$ of
Section~\ref{sec:paths} constructed for the coordinate $j$. Finally, the intervals
of the three coordinates containing $x$ must be admissible, the scale must belong to $\mathcal S_{\nu,I}$, and the common spatial restriction must hold. We
intersect the geometric covering functions with this set $\mathcal I(x)$, which is an
interval of consecutive scales by assumption.
In the variables $s=t(u-a)$ and $t/T$ the central region is the same
rectangle $[-0.01,0.01]\times[1,2)$ for all $T$. In that rectangle the
permitted set is the intersection of the sets covered by the required
families $\mathcal U_j$, with the union of the sets covered by the
excluded families $\mathcal V_j$ removed. Coverage by the assigned tree
already implies coverage by the family at level $m_i$ of the coordinate
for which that tree was selected. This gives exactly the hypotheses of
Lemma~\ref{lem:interval}, independently of how many trees there are. By
Lemma~\ref{lem:interval} at each $x$ at most four scales are partially
covered, in the sense that some but not all indices of the central region belong to the part assigned to the tree. Their absolute
contribution is controlled by the three suprema, since
\[
 \int_T^{2T}\int_{\{|u-a|\le 0.01/t\}}\,du\,dt=0.02\log2 .
\]
Here the
coefficient $c_\nu$ is extended by zero as necessary, and the support of
$c_\nu$ is not counted as a tree covering function. Because the selected tree meets $U_\nu$, its frequency $a$ satisfies $\operatorname{dist}(a,U_\nu)\le10^4/T_{\min}$. The margins in Section~\ref{sec:disjoint} therefore ensure that the entire central region is in $U_\nu^*$, even where the coefficient vanishes. This ensures
that every scale used in the summation by parts below has an index of the prescribed level in every coordinate.

For $T\in\mathcal S_{\nu,I}$ let $E_T$ be the set of $x$ for which the whole central region at scale $T$ belongs to the part assigned to the tree. Put $E_T=\varnothing$ at all other dyadic scales. This means that the unions of trees whose indices are
included must contain the whole region, and those whose indices are
excluded must miss it. By Lemma~\ref{lem:interval}, these sets have the
interval property in Lemma~\ref{lem:canonical}. For $E_T\ne\varnothing$ the selected tree contains the interval in
the coordinate for which it was selected, so $S\le|I|$. Since the three intervals have length $S$ or
$T$ in the same grid, $E_T$ is a union of intervals of length $S$ in $I$.

On these sets we modulate the three factors by the respective frequencies $-\gamma_j(a)$.
Write $g_j=\mathcal M^{-\gamma_j(a)}(f_j)$ and
$\widetilde P_j=\mathcal M^{-\gamma_j(a)}(P_{j,u,t}(f_j))$; the product of the
three $\widetilde P_j$ is unchanged since the three modulation frequencies
sum to zero. Let $G_T,H_T$ be the cutoffs of $g_2,g_3$ with multiplier
$\psi_0(S_T\xi)$, respectively, and write $k_j=k_j(a,u,t)$.
With $R_2=\widetilde P_2-k_2G_T$ and $R_3=\widetilde P_3-k_3H_T$, we have
\[
 \widetilde P_2\widetilde P_3
 =R_2\widetilde P_3+k_2G_TR_3+k_2k_3G_TH_T.
\]
In the variable $\eta=S_T\xi$ the symbol of the remainder on $g_j$ is
\[
 \varphi_j\big((t/T)\eta+\beta t(\gamma_j(a)-\gamma_j(u))-b_j\big)
 -k_j\psi_0(\eta).
\]
It is zero at $\eta=0$ by the definition of $k_j$; the bounds for three
normalized derivatives follow from $t/T<2$. The support lies in
$|\eta|\le3$, since $\beta_jt|\gamma_j(u)-\gamma_j(a)|\le0.03$
and $|b_j|\le1$. Let $Z_{j,T}(x)$ denote
the supremum of the Peetre maximal functions of the multipliers in
assertion~3 of Lemma~\ref{lem:paths} at scale $T$. Translating back to the
original frequency coordinate and normalizing the symbol shows that
$|R_j(x)|\lesssim Z_{j,T}(x)$ on $E_T$. The other factors in the first two
terms have the bounds $|\widetilde P_3(x)|\lesssim W_3(x)$ and
$|G_T(x)|\lesssim W_2(x)$, the latter because its cutoff lies within
normalized distance $1/4+0.03<100$ of $\gamma_2(u)$.
On the support of the first wave packet,
$|t(\xi-a)-\sigma|\le0.01+2\cdot10^{-5}$ in the original frequency
coordinate, so $3/10\le T|\xi-a|\le2$. With the notation of the preceding
subsection, $|\widetilde P_1(x)|\lesssim A_{1,T}(x)$. Integrating over the
central region and summing in $T$, the first two terms are bounded by
\[
 C\sum_{\substack{T\in\mathcal S_{\nu,I}\\x\in E_T}} A_{1,T}(x)
 \big(Z_{2,T}(x)W_3(x)+W_2(x)Z_{3,T}(x)\big)
 \lesssim W_1(x)W_2(x)W_3(x).
\]
Here Cauchy--Schwarz and assertions~2 and~3 of Lemma~\ref{lem:paths}
apply because for each $x$ the scales with $x\in E_T$ form an interval,
and every such scale has central indices of the prescribed level in
all three coordinates. Thus only the last term of the product identity
remains to be estimated.

For the term with two low frequency cutoffs, the full central region is used on $E_T$. Thus the integral in $du\,dt$ gives exactly
$F_T(a,x)G_T(x)H_T(x)$, where $F_T$ is given by \eqref{eq:F} and
$G_T,H_T$ are as defined above. We verify the hypotheses of Lemma~\ref{lem:canonical}
with $m=\psi_0$ and $\mathcal S=\mathcal S_{\nu,I}$. All these scales satisfy $S_T=\beta T\le |I|$. When the tree is selected for $f_2$ or $f_3$, $T$ itself may exceed $|I|$.

Fix $x\in\bigcup_{T\in\mathcal S_{\nu,I}} E_T$. For each scale $T$ with $x\in E_T$ there is an index of the prescribed level in the central region in every coordinate. For $f_1$, assertion~2 of
Lemma~\ref{lem:paths} controls both the square function of $T\partial_x F_T$
and the partial sums of $F_T$ at the required points $y$, since
$\min_{T\in\mathcal J}S_T\le\min_{T\in\mathcal J}T$. After modulation by $-a$, the derivative amounts to multiplying the
annular symbol by $2\pi i T\xi$, which preserves the bounds through
order three.

For $j=2,3$, write $\eta=S_T\xi$ in the frequency coordinate translated by $-\gamma_j(a)$.
The support of $\psi_0(\eta)$, translated back to the original
frequency variable, lies within normalized distance $1/4+0.03<100$
of $\gamma_j(u)$. Hence assertion~1 of Lemma~\ref{lem:paths} gives the
supremum bound for $G_T$ and $H_T$. The symbol
$2\pi i\eta\psi_0(\eta)$ vanishes at zero, so assertion~3 on the interval of scales $T$ with $x\in E_T$ gives the square bounds for $S_TG_T'$ and
$S_TH_T'$. Finally,
\[
 b(\eta)=\frac{\psi_0(\eta)-\psi_0(2\eta)}{2\pi i\eta}
\]
is smooth and supported in $1/16\le|\eta|\le1/4$. Thus assertion~2
controls the square functions of the primitives $B_T,C_T$ on
$E_T^\sharp=E_T\cap E_{2T}$.
The functions $B_T,C_T$ here are obtained by applying $b(S_T\xi)$ to
$g_2,g_3$, respectively. Since $S_{2T}=2S_T$, the identity
$2\pi i S_T\xi b(S_T\xi)=\psi_0(S_T\xi)-\psi_0(S_{2T}\xi)$ gives
\[
 G_T-G_{2T}=S_TB_T',\qquad H_T-H_{2T}=S_TC_T'.
\]
These are the identities required in Lemma~\ref{lem:canonical}. For both the cutoffs and the primitives, the
supremum over $|y-x|\le S_T$ is at most $2^3$ times the Peetre maximal function
on the interval containing $x$. Lemma~\ref{lem:canonical} now gives
\eqref{eq:one} since $\bigcup_{T\in\mathcal S_{\nu,I}} E_T\subseteq E$.

\section{Spatial decomposition and summation}\label{sec:sum}

\subsection{Choice of exponents}\label{sec:choice-exponents}
Since $\sum_{j=1}^{3}1/p_j=1$ and $1<p_j<\infty$, we have
$\sum_{j=1}^{3}\min(1/2,1-1/p_j)>1$, as observed after \eqref{eq:intro-sum}.
Choose $1<r_j<p_j$ sufficiently close to $p_j$ that
\[
 \frac1{r_2}+\frac1{r_3}<1,\qquad
 \sum_{j=1}^3\min(1/2,1-1/r_j)>1.
\]
Next choose $1<d_j<\min(2,r_j)$ sufficiently close to $\min(2,r_j)$
and $q_j>d_j'$ sufficiently close to $d_j'$ that
$\sum_{j=1}^{3} 1/q_j>1$. These exponents satisfy the hypotheses of
Lemma~\ref{lem:transfer}. Finally take $v>4$ sufficiently large that
\begin{equation}\label{eq:slack}
 \frac1{q_j}-\frac1v>0,\qquad
 \sum_{j=1}^3\Big(\frac1{q_j}-\frac1v\Big)>1,\qquad
 1-\frac2v>\frac1{r_2}+\frac1{r_3}.
\end{equation}
All these choices depend only on $p_1,p_2,p_3$.

\subsection{The stopping intervals}
We begin with a dyadic interval $Q$ and consider the scales $T\le |Q|$
and the points $x\in Q$. Let $A_j(Q)=\inf_Q M_{r_j}(f_j)$. Since the form vanishes if any $f_j=0$, we may assume all three functions are nonzero. Then $A_j(Q)>0$: a fixed interval containing $Q$ and a set on which $|f_j|>0$ gives a positive lower bound on $M_{r_j}(f_j)$ throughout $Q$. We use the following
local weak type estimate: if $H$ is an interval with
$\inf_H M_r(f)\le B$, $r\ge1$ and $B>0$, then for $C\ge4$ and $\tau\ge1$
\begin{equation}\label{eq:weaklocal}
 |\{x\in H:\ M_r(f)(x)>CB\tau\}|
 \le 3C_1(2/C)^r\tau^{-r}|H|,
\end{equation}
where $C_1\ge1$ is an absolute weak type $(1,1)$ constant for $M$.
Indeed, choose $x_0\in H$ with $M_r(f)(x_0)\le2B$. An interval containing
$x\in H$ but not contained in $3H$ has length at least $|H|$ and can be
enlarged by a factor of at most two to contain $x_0$. The $r$th root
of its $|f|^r$-average is therefore at most $2^{1/r}2B\le4B$.
Thus only intervals contained in $3H$ need be considered in the
set on the left of \eqref{eq:weaklocal}. The weak type inequality applied
to $|f|^r\chi_{3H}$ and $\int_{3H}|f|^r\,dx\le3|H|(2B)^r$
give the asserted estimate.

We select the maximal dyadic subintervals of $Q$ on which some
$M_{r_j}(f_j)$ has infimum greater than $C A_j(Q)$, with
$C\ge36C_1$ fixed. By \eqref{eq:weaklocal} with $\tau=1$,
each set $\{x\in Q:\,M_{r_j}(f_j)(x)>CA_j(Q)\}$ has measure at most
$|Q|/6$, so the total length of the selected intervals is at most $|Q|/2$. We iterate this construction on the selected intervals. To $Q$
we associate the intervals of the first coordinate contained in $Q$ but in no selected subinterval of $Q$; we call them the intervals associated with $Q$. All such intervals
satisfy $\inf_L M_{r_j}(f_j)\le C A_j(Q)$ for every $j$, and along each
chain they form an interval of scales.
To make the decomposition precise, start with the partition of the line
into dyadic intervals of the largest allowed length. Each dyadic interval
$L$ of the first coordinate is assigned to the smallest stopping interval
$Q$ containing it, which exists because only finitely many ancestors of
$L$ have length at most that largest length. Dyadicity gives uniqueness.
In particular we retain the entire interval $L$, even if it contains some
selected subintervals of $Q$: we discard it at $Q$ only when $L$ itself is
contained in one of those subintervals. Along a chain of nested intervals
all intervals assigned to $Q$ consequently occur consecutively. This
also shows that the pieces of the original form associated with the
stopping intervals partition all its indices.

\subsection{\texorpdfstring{Levels for $f_2$ and $f_3$}{Levels for f2 and f3}}
Write $A_j=A_j(Q)$. We apply Lemma~\ref{lem:transfer} in the first coordinate with $B_0=C A_1$ to the intervals associated with $Q$. For the intervals $L$ of the second and third coordinates
(which have the same length $S=\beta T$ at scale $T$) define
\[
 D(L)=\max_{j=2,3}
 \left(\frac{\inf_L M_{r_j}(f_j)}{C A_j}\right)^{r_j}.
\]
We assign level zero to $L$ if $D(L)\le1$ and the integer level $n\ge1$ if
$2^{n-1}<D(L)\le2^n$. In either case
$\inf_L M_{r_j}(f_j)\le C A_j\,2^{n/r_j}$ for $j=2,3$.
Since $D(L)$ is nondecreasing as the intervals shrink along a chain,
the intervals with a fixed level form an interval of scales.
Although the interval $L$ of length $S$ is contained in the interval of
length $T$ in the first coordinate, it may lie wholly in a selected
subinterval of $Q$ even when the longer interval is associated with $Q$.
This explains why the maximal function bounds for the first coordinate
cannot be used directly on the two shorter intervals. Both infima in the
definition of $D(L)$ are nondecreasing as $L$ shrinks; hence their maximum is
also, proving the interval assertion without introducing separate spatial
levels for the two shorter intervals.

For $n\ge1$ take as initial intervals the maximal dyadic subintervals
of $Q$ satisfying $D(L)>2^{n-1}$; for $n=0$ take $Q$ itself.
These intervals are disjoint and contain all intervals at level $n$.
For each interval of level $n\ge1$ the strict lower threshold holds on
it, so it is contained in a maximal such dyadic interval inside $Q$.
Existence follows by considering its finitely many ancestors up to $Q$;
maximal intervals are disjoint by dyadicity. For $n=0$ there is a single
initial interval. Restricting a chain of intervals of level $n$ to one
initial interval preserves the interval of scales; intersecting with the
intervals assigned to $Q$ in the first coordinate also preserves this
property. This verifies the hypothesis on the admissible scales in Lemma~\ref{lem:paths} and the spatial hypothesis used in Section~\ref{sec:one}.
Let $\Omega$ be their union. For $n\ge1$ each initial interval lies
in one of the two sets
\[
 \{x\in Q: M_{r_j}(f_j)(x)>C A_j\,2^{(n-1)/r_j}\},\qquad j=2,3 .
\]
By \eqref{eq:weaklocal} with $\tau=2^{(n-1)/r_j}$ and our
choice of $C$, each set has measure at most $2^{-(n-1)}|Q|/6$.
Consequently, also for $n=0$,
\begin{equation}\label{eq:density}
 |\Omega|\le 2^{-n}|Q|.
\end{equation}
On each initial interval apply Lemma~\ref{lem:transfer} to the intervals
of level $n$ with $B_0=C A_j\,2^{n/r_j}$ in coordinate $j=2,3$.
The restriction on the intervals of the first coordinate is imposed
only when the three families of indices are intersected.
Every point contributing to that intersection lies in $\Omega$.

\subsection{Summation over the levels}
Fix the level $n$ and levels $m_j\ge0$ in the three selections.
Use the separate constants $C_{\mathrm{init},j}$ for the three coordinates,
as in Section~\ref{sec:paths}, and write
\[
 \Xi_j=2^{q_j m_j},\qquad
 \lambda_1=\tfrac12 C_{\mathrm{init},1} C A_1\,2^{-m_1},\qquad
 \lambda_j=\tfrac12 C_{\mathrm{init},j} C A_j\,2^{n/r_j-m_j}
 \quad(j=2,3).
\]
By \eqref{eq:path}, the disjointness of the initial intervals, and
\eqref{eq:density},
\begin{equation}\label{eq:Wj}
 \begin{aligned}
 \|W_1\|_{L^v(Q)}&\lesssim_v\lambda_1(\Xi_1|Q|)^{1/v},\\
 \|W_j\|_{L^v(Q)}&\lesssim_v\lambda_j(\Xi_j\,2^{-n}|Q|)^{1/v},
 \qquad j=2,3 .
 \end{aligned}
\end{equation}
For the fixed levels $m_1,m_2,m_3$ we may use the trees of
any one of the three selected families, say the one selected for $f_i$, to cover the corresponding indices. We enumerate the trees of $\mathcal W_{m_i}$
and assign each index to the first tree covering it; the only additional
factor in the covering functions of Section~\ref{sec:one} is one minus the covering function of the
family of earlier trees. Let $\mathcal F_i$ be the collection of trees in this cover, including their multiplicities and, when $i=2,3$, those in all initial intervals at level $n$. For $\mathcal T\in\mathcal F_i$ write $N_{\mathcal T}$ for the function $N_I$ of \eqref{eq:one} for the part assigned to this tree, where $I=J_{\mathcal T}$. We define
\[
 Y_i=\sum_{\mathcal T\in\mathcal F_i}\chi_{J_{\mathcal T}}(1+N_{\mathcal T}),
\]
We take $N_{\mathcal T}\ge0$, extended by zero off $J_{\mathcal T}$. Trees to which nothing
is assigned can be omitted. The tops satisfy the Carleson condition
on subintervals of $Q$ with constant at most $\Xi_i$. For the second and
third coordinates, a dyadic subinterval of $Q$ either lies in one
initial interval, where the local bound applies, or contains disjoint
initial intervals, over which the local bounds can be summed.
More explicitly, if $H\subseteq Q$ is dyadic, either $H$ lies in a
single initial interval of the selection, in which case the sum of the
lengths of the tops contained in $H$ is at most $\Xi_i|H|$, or every
initial interval meeting $H$ is contained in $H$. In the latter case
sum the bounds $\Xi_i|J|$ over these disjoint initial intervals $J$ to
obtain the same estimate. The collection $\mathcal F_i$ is finite: every selected top contains an admissible interval whose length is at least the smallest spatial length of the finitely truncated model, and the total length of the tops in $Q$ is finite. There is no need for a bound on the relative
measure of $\Omega$ in each individual top.

For $v\ge2$ let $g\in L^{v'}$ be nonnegative and supported in $Q$.
Put $b=(2v)'<v'$ and $Z_i=\sum_{\mathcal T\in\mathcal F_i}\chi_{J_{\mathcal T}}$.
For $\mathcal T\in\mathcal F_i$ and $I=J_{\mathcal T}$, by \eqref{eq:canonical-N} and H\"older's inequality,
\[
 \int_I(1+N_{\mathcal T})\,g\,dx
 \lesssim_v |I|^{1/(2v)}\|g\|_{L^b(I)}
 \le C_v|I|\inf_I M_b(g).
\]
Summing over the tops gives
$\int_Q Y_i g\,dx\lesssim_v\int_Q Z_i\,M_b(g)\,dx$.
Lemma~\ref{lem:carlesonmoments} gives
$\|Z_i\|_{L^v(Q)}\lesssim_v\Xi_i|Q|^{1/v}$.
By H\"older's inequality, the maximal theorem in $L^{v'}$ and duality,
\begin{equation}\label{eq:Y}
 \|Y_i\|_{L^v(Q)}\lesssim_v\Xi_i|Q|^{1/v}.
\end{equation}

For every tree of the chosen cover the
spatial projection of the part assigned to it is contained in $\Omega\cap I$,
by the admissibility of the intervals of the second and third coordinates. Hence \eqref{eq:one} bounds the
contribution of the fixed levels by
\[
 C\int_\Omega W_1(x)W_2(x)W_3(x)Y_i(x)\,dx
 \le C|\Omega|^{1-4/v}\|Y_i\|_{L^v(Q)}
 \prod_{j=1}^3\|W_j\|_{L^v(Q)} .
\]
Using \eqref{eq:density}, \eqref{eq:Wj} and \eqref{eq:Y}, and taking the
best of the three covers, we obtain
\begin{equation}\label{eq:finallevel}
 C_v|Q|\,2^{-n(1-2/v)}
 \Big(\prod_{j=1}^3\lambda_j\Xi_j^{1/v}\Big)
 \min_{1\le i\le3}\Xi_i .
\end{equation}
Inserting the thresholds into \eqref{eq:finallevel}, the sum over
the three selection levels reduces to \eqref{eq:intro-sum}. Put
$\alpha_j=1/q_j-1/v>0$ and $A=\sum_{j=1}^{3}\alpha_j>1$ by \eqref{eq:slack}.
Since the positive numbers $\alpha_j/A$ add up to one,
\[
 \min_{1\le i\le3}\Xi_i\le \prod_{j=1}^3\Xi_j^{\alpha_j/A}.
\]
Consequently
\[
 \sum_{(m_1,m_2,m_3)\in\mathbb N_0^3}\min_{1\le i\le3}\Xi_i\prod_{j=1}^{3}\Xi_j^{-\alpha_j}
 \le\prod_{j=1}^3\Big(\sum_{m_j=0}^{\infty}
 2^{-q_jm_j\alpha_j(1-1/A)}\Big)<\infty.
\]
After summing in the $m_j$, the estimate for the contribution of
level $n$ is
\[
 C\,|Q|\,A_1A_2A_3\,2^{-n(1-2/v-1/r_2-1/r_3)}.
\]
By \eqref{eq:slack}, the sum over $n\ge0$ is geometric and
converges. Thus the contribution of the intervals associated with
$Q$ is at most $C\,|Q|\prod_{j=1}^{3} A_j(Q)$, where $C$ depends only on the
exponents.

\subsection{Conclusion of the proof}
\begin{proof}[Completion of the proofs of Theorems~\ref{th:model} and~\ref{th:main}]
Finally we sum over the collection $\mathcal Q$ of stopping intervals. For each stopping interval
$Q$ the set of points of $Q$ not contained in any selected subinterval
has measure at least $|Q|/2$, and these sets are pairwise disjoint.
Indeed, any two stopping intervals are disjoint or one is contained in
a selected subinterval of the other. In the second case the points left
over in the larger stopping interval do not meet the smaller one. Thus,
if $G_Q$ denotes these remaining points, we have
\[
 |Q|\prod_{j=1}^{3} A_j(Q)\le2\int_{G_Q}\prod_{j=1}^3M_{r_j}(f_j)(x)\,dx.
\]
The disjointness of the sets $G_Q$ justifies the estimate of the sum even
if there are infinitely many initial stopping intervals along the line.
Summing over $Q$ and using H\"older's inequality and the maximal theorem
(since $p_j>r_j$), we obtain
\[
 C\sum_{Q\in\mathcal Q}|Q|\prod_{j=1}^{3} A_j(Q)
 \le 2C\int_{\R}\prod_{j=1}^3 M_{r_j}(f_j)(x)\,dx
 \lesssim\prod_{j=1}^3\|f_j\|_{p_j}.
\]
Restoring the
factor $C_{\varphi_1}C_{\varphi_2}C_{\varphi_3}$ from
Section~\ref{sec:paths} gives the asserted polynomial dependence
on the cutoff seminorms.
The construction starts with the partition of the line
into dyadic intervals at the largest scale under consideration. This completes the proof of Theorem~\ref{th:model} for finitely truncated
models; the constant is uniform in the truncations.

To pass from the model to the disc, first sum the Fourier series of the
localized symbols for finitely many arcs and scales, using the rapid
decay of their coefficients and the polynomial dependence on the wave packet
seminorms. To remove the upper scale truncation, at each frequency put
$u_*=\gamma_2^{-1}(\xi_2)$ as in Section~\ref{sec:curved}. For a frequency
away from the graph one has
\[
 \int_0^\infty\int_{\R}
 |\vartheta(\sigma t(\xi_1-u_*))\,\rho(t(u-u_*))|\,du\,dt
 \le \|\rho\|_1\int_0^\infty|\vartheta(s)|\,\frac{ds}{s}.
\]
Indeed the integral in $u$ is $\|\rho\|_1/t$, and the change of variable
$s=|\xi_1-u_*|t$ either gives the integral on the right or the integrand
vanishes, according to the sign of $\sigma(\xi_1-u_*)$. On the graph the
integrand is zero because $\vartheta(0)=0$. After the Fourier series have
been summed, this estimate gives a uniform bound for the scale-truncated
symbols, and the scale integral converges pointwise off the graph.
Next remove the truncation in the number of arcs. The annular partition
and its finitely many subdivisions have bounded overlap, so the
recombined frequency symbols remain uniformly bounded and converge
almost everywhere, away from the exceptional boundary points. The
Schwartz Fourier factors have integrable product on $\Gamma$;
dominated convergence therefore applies to both limits. Together with the smooth parts of
Section~\ref{sec:model}, this proves \eqref{eq:form-bound} on Schwartz
functions. Duality and density give \eqref{boundless-disc} in the asserted
positive range, completing the proof of Theorem~\ref{th:main}.
\end{proof}

\subsection{The case of a half-plane and uniform bounds for the bilinear
Hilbert transforms}\label{sec:halfplane}
We first prove Corollary~\ref{cor:bht}, and then describe how the proof
of the positive assertion of Theorem~\ref{th:main} specializes to a half-plane.

\begin{proof}[Proof of Corollary~\ref{cor:bht}]
Let $\theta=(\theta_1,\theta_2)$ be a unit vector. Apply
Lemma~\ref{lem:tangent} with $\Omega=D$, $z=\theta$, and outward
normal $\theta$. The modulated operators for the disc of radius $R$
converge uniformly for every pair of Schwartz functions $f,g$ to the multiplier with symbol
$\chi_{\{\theta\cdot\xi<0\}}$. The dilated operators have the same
bound as $\mathcal B$ by \eqref{eq:dilation}, and modulation
preserves the norms. Fatou's lemma gives the asserted bound $C$ for
the half-plane multiplier, first for Schwartz functions and then
by density. The normalized kernel $\mathrm{p.v.}\,1/(\pi t)$ has
Fourier transform $-i\operatorname{sgn}$, so the symbol of
$H_{\alpha,\beta}$ is almost everywhere
\[
 -i\operatorname{sgn}(\alpha\xi_1+\beta\xi_2)
 =-i\big(1-2\chi_{\{\alpha\xi_1+\beta\xi_2<0\}}\big).
\]
The product term has norm at most one by H\"older's inequality.
Applying the first assertion with $\theta=(\alpha,\beta)/|(\alpha,\beta)|$
gives the bound $1+2C$.
\end{proof}

\emph{Direct specialization.} The proof of the positive assertion of Theorem~\ref{th:main} can be
run for a half-plane instead of the disc, and it then becomes shorter,
because most of Section~\ref{sec:model} is not needed. Consider a line through the
origin in the plane $\Gamma$ on which none of the three coordinates
vanishes identically. As in Section~\ref{sec:model}, two of the three
coordinates have derivatives of the same sign along the line; we call
$\xi_1$ the one whose derivative has smaller absolute value and $\xi_2$
the other. The line is then
\[
 (\xi_1,\xi_2,\xi_3)=(\gamma_1(u),\gamma_2(u),\gamma_3(u)),\qquad
 \gamma_1(u)=u,\quad\gamma_2(u)=\frac ub,\quad
 \gamma_3(u)=-\Big(1+\frac1b\Big)u,
\]
with some $0<b\le1$. Choose a dyadic $0<\beta\le1$ with
$1/2\le\beta/b\le1$. Then \eqref{eq:slope} and \eqref{eq:derivatives}
hold with the same bounds, since $\beta\gamma_2'=\beta/b$ and
$-\beta\gamma_3'=\beta+\beta/b$, and the derivatives of order at least
two vanish.
The spatial scale $S=\beta T$ of the second and third coordinates is dyadic.
The degenerate directions correspond to $b\to0$. The half-plane is
$\{\sigma(\xi_1-u_*)>0\}$ with $u_*=b\xi_2$, and the identity
\[
 \chi_{\{\sigma(\xi_1-u_*)>0\}}=\int_0^\infty\vartheta(\sigma t(\xi_1-u_*))\,
 \frac{dt}t
\]
of Section~\ref{sec:curved} now holds with all scales $t>0$, so no smooth
remainders arise: there is a single arc, namely the whole line, with $U_\nu=\R$,
$l_\nu=\infty$ and all dyadic scales $T$, the variables of
Section~\ref{sec:curved} are $z_1=t(\xi_1-u)-\sigma$ and
$z_2=(\beta/b)t(u_*-u)$, and one arrives at the model form \eqref{eq:model} with
constant coefficients $c_\nu$ after expansion in the two normalized variables. To apply Theorem~\ref{th:model},
we first restrict $u$ to a bounded interval $U_\nu$ and $T$ to
a finite nonempty interval $\mathcal S_\nu\subset2^\Z$ of consecutive dyadic scales. Choose $U_\nu^*$ and $U_\nu^{**}$
with the margins of Section~\ref{sec:disjoint}. With a single arc
the disjointness condition is vacuous. The model bound is uniform in
both truncations. After summing the Fourier series, we may remove the
truncations by dominated convergence against the Schwartz Fourier
factors, since
\[
 \int_0^\infty\!\int_{\R}
   |\vartheta(\sigma t(\xi_1-u_*))\rho(t(u-u_*))|\,du\,dt
 \le \|\rho\|_1\int_0^\infty |\vartheta(s)|\,\frac{ds}{s}.
\]
The degenerate lines are treated directly by the boundedness of the
ordinary Hilbert transform and H\"older's inequality in the Banach triangle.
This proves the half-plane estimate directly with a constant independent
of $\beta$. The tangent limit above gives the specific constant $C$ in
Corollary~\ref{cor:bht}. All
the features of the proof that are not present in the theory of a single
nondegenerate bilinear Hilbert transform are already needed in this
special case: the two spatial scales $T$ and $S=\beta T$, the term with
two low frequency factors (Lemma~\ref{lem:canonical}), and the control
functions which are independent of the top frequency
(Lemma~\ref{lem:paths}). For the disc one needs in addition only the decomposition into arcs in Section~\ref{sec:model}. Thus the half-plane case contains the main difficulties of the proof, and a reader who
wishes to verify the argument may read
Sections~\ref{sec:packing}--\ref{sec:sum} with a single arc and a
linear $\gamma_2$ in mind.

\emph{Comparison with other approaches.} Uniform bounds for the
bilinear Hilbert transforms were obtained in
\cite{Th,GL04,Li06,UW} in the ranges discussed in Section~1.
The selection of trees in Lemma~\ref{lem:transfer} follows the principle
of Lacey and Thiele~\cite{LT1,LT2}. Our Carleson estimate outside local
$L^2$ is of the same nature as the estimates of Di~Plinio and Ou~\cite{DO},
but is obtained by interpolation between a square estimate and higher
moment estimates. Whereas Do and Thiele~\cite{DT} use the outer H\"older
inequality for the nondegenerate transform in the local $L^2$ range,
here we select the trees separately for the three functions and use
the control functions independent of top frequency in
Lemma~\ref{lem:paths}. The summation in \eqref{eq:intro-sum}, proved in
Subsection~11.4, then gives the desired bound in the open Banach triangle.


\section*{Acknowledgments}
The research of Grafakos was supported by the Simons Foundation under Grant No.\ SFI-MPS-TSM-00012681. The research of Li was supported by NSF Grant 2350101.

\section*{AI Declaration} 
The authors take responsibility for the development of the proof and its correctness and acknowledge the use of AI assistance in the preparation of this manuscript. 


\end{document}